\documentclass[12pt]{amsart}
\usepackage[T1]{fontenc}\usepackage{lmodern}
\usepackage[utf8]{inputenc}
\usepackage[english]{babel}
\usepackage{amssymb}
\usepackage{mathtools}
\usepackage{enumitem}
\usepackage[a4paper,margin=2.5cm]{geometry}
\usepackage{hyperref}

\numberwithin{equation}{section}

\theoremstyle{plain}
\newtheorem{theorem}{Theorem}[section]
\newtheorem{lemma}[theorem]{Lemma}
\newtheorem{proposition}[theorem]{Proposition}
\newtheorem{corollary}[theorem]{Corollary}
\newtheorem*{theorem*}{Theorem}

\theoremstyle{definition}
\newtheorem{remark}[theorem]{Remark}
\newtheorem{definition}[theorem]{Definition}

\newcommand{\E}{\mathcal E}
\newcommand{\D}{\mathcal D}
\newcommand{\TT}{\mathbb T\times(0,T)}

\begin{document}

\title[Uniqueness for the thin-film equation]{Contact-Point Behaviour and Uniqueness of Weak Solutions to the Thin-Film Equation}

\author{Roman Taranets$^{1,2}$}
\address[1]{Institute of Applied Mathematics and Mechanics of the NAS of Ukraine,
G.~Batiuka Str.~19, 84116 Sloviansk, Ukraine}
\address[2]{Yuriy Fedkovych Chernivtsi National University,
Kotsiubynskoho Str.~2, 58002 Chernivtsi, Ukraine}
\email{taranets\_r@yahoo.com}

\author{Marina Chugunova$^3$}
\address[3]{Institute of Mathematical Sciences, Claremont Graduate University,
150 E.~10th Str., Claremont, CA 91711, USA}
\email{marina.chugunova@cgu.edu}



\begin{abstract}
We consider the thin-film equation \(u_t+(u^nu_{xxx})_x=0\), \(n>0\),
in one space dimension. Weak solutions of this equation are in general
not unique, since the behaviour of a solution at its free boundary is
not determined by the initial value. We describe a class of weak
solutions by the local structure of the solution at its contact points,
rather than by its global regularity, and prove that two solutions of
this class with the same initial value and the same data at the contact
points coincide. The conditions of the class exclude the known
mechanisms of nonuniqueness, the healing of a zero, the lifting of a
touchdown point and a change of the contact angle, and also a contact
point which waits for one solution and moves for the other. The class
admits moving contact points with zero contact angle, contact points
which wait and then start to move, and contact points with a nonzero
contact angle. It contains known explicit and self-similar solutions,
among them the source-type solutions for \(0<n<3\) and the stationary
droplets for \(n\neq3\); for \(n\ge3\) a stationary droplet is unique
under a growth bound near its contact points. For \(n\ge8\) a two-sided bound for the
curvature of the solution near the free boundary alone gives
uniqueness, also for initial values with zeros. The
proof is an \(L^2\) estimate for the difference of two solutions in
which, near the free boundary, the solutions are compared at equal
heights rather than at equal points.
\end{abstract}

\maketitle

\section{Introduction}
\label{sec:intro}

The one-dimensional thin-film equation
\begin{equation}\label{eq:TFE-intro}
u_t+\bigl(u^nu_{xxx}\bigr)_x=0,
\qquad u\ge0,
\end{equation}
describes the evolution of the height of a thin viscous film driven by
surface tension; the mobility exponent \(n>0\) reflects the slip
condition at the liquid--solid interface, and \(n=3\) corresponds to
the no-slip condition \cite{OronDavisBankoff1997,Myers1998}; with no
slip, the rate of work at a moving contact line is infinite
\cite[Section~2]{DussanDavis1986}. We
consider \eqref{eq:TFE-intro} on the torus \(\mathbb T\) for every
\(n>0\). The existence of nonnegative weak solutions goes back to
Bernis and Friedman \cite{BernisFriedman1990} and to Beretta, Bertsch
and Dal Passo \cite{BerettaBertschDalPasso}; finite speed of
propagation, continuity of the interface and the waiting time
phenomenon were established in
\cite{Bernis1996,Bernis1996CRAS,DalPassoGiacomelliGrun2001,DeNittiFischer2022}.

For strictly positive solutions uniqueness is not an issue: on a time
interval on which the solution is bounded away from zero, equation
\eqref{eq:TFE-intro} is uniformly parabolic, and the \(L^2\) norm of
the difference of two solutions satisfies a Gr\"onwall inequality. All
difficulties come from the free boundary. Beretta, Bertsch and Dal
Passo showed that for \(0<n<3\), and for \(3\le n<5\) under an
additional integrability condition, nonnegative initial values with a
zero can give two distinct solutions, both obtained as limits of
positive approximations \cite[Theorems~5.1 and~5.2]{BerettaBertschDalPasso}:
one of them becomes positive after a finite time, while the support of
the other one does not expand. They observed that the nonuniqueness
seems to be closely related to the fact that the positivity set is not
determined by the initial value, and asked whether the regularity
\(u(\cdot,t)\in C^1\) for almost every \(t>0\)
\cite[(0.9)]{BerettaBertschDalPasso}, which gives the zero contact
angle condition, selects a unique solution for \(0<n<3\); they noted
that the answer is unknown \cite[p.~178]{BerettaBertschDalPasso}.

Uniqueness results in this direction are scarce. For positive initial
values the solutions stay positive for \(n\ge4\)
\cite{BernisFriedman1990} and for \(n\ge7/2\)
\cite{BertozziBrennerDupontKadanoff1994}; hence they are classical and
unique among positive solutions. For \(n\ge4\) the entropy
\(\int u_0^{2-n}\,dx\) is finite only if \(u_0\) has no zeros. For
\(n=1\) and a Dirac mass as initial data uniqueness was proved by
Majdoub, Masmoudi and Tayachi \cite{MajdoubMasmoudiTayachi2018}. The
well-posedness results for perturbations of steady, travelling-wave or
self-similar profiles with zero contact angle
\cite{GiacomelliKnupferOtto2008,GKO2016Corrigendum,GiacomelliGnannKnupferOtto2014,Gnann2015,John2015,Seis2018,GnannWisse2025}
are perturbative: uniqueness holds in a small ball of a function space
adapted to the profile. For a prescribed nonzero contact angle, the
existence of weak solutions was proved by Otto for \(n=1\)
\cite{Otto1998} and by Bertsch, Giacomelli and Karali for \(0<n<3\)
\cite{BertschGiacomelliKarali2005}; the latter also showed that these
solutions in general differ from the solutions with zero contact angle
with the same initial value
\cite[Proposition~3.3]{BertschGiacomelliKarali2005}. Well-posedness
near a wedge and for short times was proved by Kn\"upfer for \(n=2\)
\cite{Knupfer2011} and for \(n\in(0,14/5)\setminus\{1,2\}\)
\cite{Knupfer2015}, and by Kn\"upfer and Masmoudi for the Darcy flow
with a prescribed contact angle and its lubrication limit, \(n=1\)
\cite{KnupferMasmoudi2015}; again, uniqueness holds in the function
spaces of the construction. Further mechanisms of nonuniqueness are
known: for \(2<n<4\) a touchdown point \(|x|\) may persist or be lifted
\cite{CuestaKnupferVelazquez2018}.

In \cite{CKT2012} we proved, for \(7/4<n<4\), the uniqueness of
waiting-time solutions whose touchdown points do not move. The argument
there is an \(L^2\) identity for the difference of two solutions,
combined with a control of their behaviour at the common contact point.
The present paper develops this idea for the general situation: the
contact points may move, the contact angle may be zero or nonzero, a
contact point may wait and then start to move, and \(n\) is any
positive number. The main difficulty is that two solutions with moving
contact points have, after the time at which they separate, different
contact points, so that at equal points their difference is not small
near the free boundary. Near the contact points we therefore compare
the two solutions at equal heights.

We describe the behaviour of a solution near a contact point by the
local exponent
\[
\beta:=\frac{uu_{xx}}{u_x^2}.
\]
It is the logarithmic derivative of the absolute slope with respect
to the height on a monotone part of the profile, and a two-sided bound for \(\beta\) is a
self-concordance condition, in the sense of convex optimization, for
the potential with second derivative \((u_x/u)^2\)
(Section~\ref{subsec:zones}). For \(u=Ad^a\), where \(d\) is the distance to the contact
point, \(\beta\) is the constant \((a-1)/a\): \(\beta=0\) for a linear
contact, \(\beta=1/2\) for a quadratic contact, and \(\beta=1-n/4\) for
the profile \(u\sim d^{4/n}\), which is the threshold of the waiting
time phenomenon for \(0<n<3\) \cite{DalPassoGiacomelliGrun2001,DeNittiFischer2022}.
We fix a level
\(y_0>0\) and require that below this level a solution consists of
finitely many monotone ramps, each of which joins a contact point to
the level \(y_0\), and that \(-b'\le\beta\le b\) there with numbers
\(b<1\) and \(b'\ge0\). Each ramp is a contact zone. At every time a
contact zone is either flat, which means that \(u\le Ad^{4/n}\) near the
contact point, or the local exponent lies near the contact point in a
band \([\underline\beta_j,\overline\beta_j]\) which is fixed for this
contact zone. The band is required to be admissible: an explicit
algebraic condition on a \(3\times3\) matrix at the two ends of the
band, which makes the dissipation of a weighted \(L^2\) norm of the
difference of two solutions at equal heights coercive. For \(0<n<3\), a nonzero contact angle is prescribed.
The precise definition of the class \(\mathcal C\) is given in
Section~\ref{sec:class}.

The class is not described by the global regularity of the solutions,
such as energy or entropy estimates, but by the structure of a solution
at its free boundary. Its conditions exclude the known mechanisms of
nonuniqueness. The absence of critical points below the level \(y_0\)
excludes the healing of a zero, as in the example of Beretta, Bertsch
and Dal Passo, the lifting of a touchdown point
\cite{CuestaKnupferVelazquez2018}, and every other change of the number
of contact zones. The prescribed angle excludes the nonuniqueness of the
contact angle \cite{BertschGiacomelliKarali2005}. A condition on
touchdown points excludes a flux through them. Whether a contact zone
is flat or not is decided by the common profile at the time at which
two solutions might separate, which excludes that one solution waits
while the other one moves. The admissibility of the band is a
condition of our method. The class contains strong solutions which have
this structure at their contact points, and also solutions with a
nonzero contact angle, which are not strong solutions in the sense of
\cite{BerettaBertschDalPasso}.

The main result, Theorem~\ref{thm:main}, states that two weak solutions
of the class \(\mathcal C\) with the same initial value and the same
data coincide, for every \(n>0\). No regularity of the initial value is
required beyond \(u_0\in H^1(\mathbb T)\), no bound for the derivatives
of the local exponent is assumed, and the conditions are imposed on
each solution separately. In particular, two solutions of the class
cannot separate by one of them waiting and the other one starting to
move. This bears on the question of Beretta, Bertsch and Dal Passo:
the zero contact angle condition, supplemented by conditions on the
local exponent near the free boundary, selects a unique weak solution.
Whether the zero contact angle condition alone suffices remains open.
The class contains the strictly positive solutions, the
stationary droplets for \(n\neq3\), the source-type solutions
\cite{SmythHill1988,BernisPeletierWilliams1992,GiacomelliGnannOtto2013}
for \(0<n<3\) on every time interval \([t_0,T]\) with \(t_0>0\), and the
droplets close to the source-type solution for \(n=1\) constructed in
\cite{Gnann2015,Seis2018} (Proposition~\ref{prop:gnann}); it admits contact points which wait and then
start to move. The solutions of
\cite{GiacomelliKnupferOtto2008,GiacomelliGnannKnupferOtto2014,GnannWisse2025}
with zero contact angle and of \cite{Knupfer2011,Knupfer2015} with a
nonzero contact angle, constructed on a half-line, have at their free
boundary the structure which the class requires. For \(n\ge3\) a
stationary droplet is unique among the weak solutions with the band
condition and with \(u\le Cd^{5/(n+2)}\) near the contact points, which
includes bounded slopes; for \(3<n<8\) and \(b'\le(n-3)/5\) the band
condition alone suffices (Proposition~\ref{prop:critical-drop}). For
\(n=3\) a contact point at which \(J(u)/u\to V\neq0\) and
\(u\le Cd|\log d|\), as the receding contact points of
\cite{KnupferVelazquez2025}, has an infinite dissipation
(Section~\ref{sec:open}).
For \(n\ge\min\{4(1+b'),8\}\) every contact zone is
flat, and uniqueness holds under the bound for the local exponent alone
(Corollary~\ref{cor:large-n}); this includes initial values with zeros,
to which the results of \cite{BernisFriedman1990,BertozziBrennerDupontKadanoff1994}
do not apply.

The proof is an \(L^2\) estimate for the difference of two solutions,
as in the positive case, in which near the free boundary the solutions
are compared at equal heights rather than at equal points. Near a
contact point we describe each solution by the position \(x=X(t,y)\) of
its level \(y\); the inverse functions of two solutions are defined on
the same interval of heights, wherever their contact points are. This
is the idea of the von Mises transformation for the porous medium
equation \cite{DaskalopoulosHamilton1998,Koch1999}; for the thin-film
equation, the free boundary has also been fixed by moving frames
\cite{GiacomelliKnupferOtto2008,Knupfer2011}, by volumetric coordinates
\cite{GiacomelliGnannKnupferOtto2014} and by a von Mises transformation
near the self-similar solutions \cite{Seis2018}; in these works the
transformation is used near a given profile. Lagrangian mass
coordinates were used for viscous sheets in
\cite{FontelosKitavtsevTaranets2018} to show that the thickness stays
positive. At equal heights we use a weighted \(L^2\) norm of the
difference of the masses below the level \(y\), and the admissibility of
the band is the condition under which its dissipation is coercive. The
two norms, at equal points and at equal heights, are matched on a fixed
range of heights, as the Eulerian and the Lagrangian energies near a
vacuum boundary in \cite{Jang2010}.

The paper is organized as follows. In Section~\ref{sec:class} we define
weak solutions, the contact zones, the admissible bands and the class
\(\mathcal C\), and state Theorem~\ref{thm:main}.
Section~\ref{sec:strategy} explains the strategy of the proof.
Section~\ref{sec:single} collects properties of one solution near its
contact points. Section~\ref{sec:bulk} contains the \(L^2\) estimate
away from the free boundary, Section~\ref{sec:contact} the estimate at
equal heights near the contact points, and Section~\ref{sec:matching} the
matching of the two estimates. Theorem~\ref{thm:main} is proved in
Section~\ref{sec:proof}. Section~\ref{sec:open} contains examples and
open problems. In Appendix~\ref{sec:data} we give admissible bands,
which are needed for the examples.

\section{Setting and main result}
\label{sec:class}

In this section we define weak solutions, describe a solution near
its contact points, introduce the functional with which two solutions
are compared there, and define the class \(\mathcal C\). The main
result, Theorem~\ref{thm:main}, is stated at the end of the section.

\subsection{Weak solutions}
\label{sec:definitions}

We work on the one-dimensional torus \(\mathbb T\). Consider
\begin{equation}\label{eq:tf}
u_t+(u^n u_{xxx})_x=0.
\end{equation}
Throughout the paper \(n>0\), and
for a nonnegative continuous function \(u\) on
\(\mathbb T\times[0,T]\) we write
\[
P:=\bigl\{(x,t)\in\mathbb T\times(0,T]:\ u(x,t)>0\bigr\}.
\]

\begin{definition}[Weak solutions]\label{def:weak}
A nonnegative function \(u\) is a weak solution of \eqref{eq:tf} on
\([0,T]\) with initial value \(u_0\in H^1(\mathbb T)\) if:
\begin{enumerate}[label=(\alph*)]
\item Regularity:
\[
u\in C(\mathbb T\times[0,T])\cap L^\infty(0,T;H^1(\mathbb T)),
\qquad
u_t\in L^2(0,T;(H^1(\mathbb T))^*),
\]
the derivatives \(u_t,u_x,u_{xx},u_{xxx},u_{xxxx}\) are continuous on
\(P\), and
\[
J(u):=
\begin{cases}
u^n u_{xxx} & \text{on }\{u>0\},\\
0 & \text{on }\{u=0\},
\end{cases}
\qquad
J(u)\in L^2(\TT).
\]
\item Equation: \(u\) satisfies \eqref{eq:tf} pointwise on \(P\), and
\[
\int_0^T\langle u_t,\phi\rangle\,dt
-
\int_0^T\int_{\mathbb T}J(u)\phi_x\,dxdt
=0
\]
for every \(\phi\in L^2(0,T;H^1(\mathbb T))\).
\item Initial value: \(u(\cdot,0)=u_0\).
\item Dissipation:
\[
\iint_{\{u>0\}}u^n u_{xxx}^2\,dx\,dt<\infty .
\]
\end{enumerate}
\end{definition}

Up to the form in which the initial value is attained, this is the
notion of weak solutions of Bernis and Friedman
\cite[Theorem~3.1, Definition~3.1]{BernisFriedman1990}; since \(u\) is
continuous on \(\mathbb T\times[0,T]\), we require only
\(u(\cdot,0)=u_0\). Weak solutions in this sense exist for every \(n>0\) and every nonnegative
\(u_0\in H^1(\mathbb T)\); they are obtained as limits of positive
solutions of regularized problems
\cite{BernisFriedman1990,BerettaBertschDalPasso}, and they satisfy the
energy inequality
\[
\frac12\int_{\mathbb T}u_x^2(t)\,dx
+
\iint_{\{u>0\}\cap\{t'<t\}}u^n u_{xxx}^2\,dx\,dt'
\le
\frac12\int_{\mathbb T}u_{0,x}^2\,dx ,
\qquad t\in(0,T],
\]
which gives (d). For solutions with a nonzero contact angle the energy
\(\frac12\int u_x^2\,dx\) need not be monotone, and we require only (d):
it gives the interior bounds of Lemma~\ref{lem:interior} and, at a
contact point with a nonzero contact angle, the rate at which the local
exponent tends to zero (Lemma~\ref{lem:small-band}). The regularity on
\(P\) in (a) and (b) allows us to work with \(u_x,\dots,u_{xxxx}\)
pointwise on \(P\).

Since \(u_t\in L^2(0,T;(H^1(\mathbb T))^*)\) and
\(u\in L^2(0,T;H^1(\mathbb T))\), the function \(t\mapsto u(t)\) is
continuous with values in \(L^2(\mathbb T)\), and (b) with the test
function \(\phi=\mathbf 1_{[0,t]}\) gives the conservation of mass,
\(\int_{\mathbb T}u(t)\,dx=\int_{\mathbb T}u_0\,dx\). For \(0<n<3\),
strong entropy solutions, with the additional regularity
\(G_\alpha(u)\in L^\infty(0,T;L^1(\mathbb T))\) and
\(u^{(\alpha+2)/2}\in L^2(0,T;H^2(\mathbb T))\), where
\(G_\alpha''(s)=s^{\alpha-n}\), for some \(\alpha\in(-\frac12,1)\), were
constructed in \cite{BerettaBertschDalPasso} for
\(G_\alpha(u_0)\in L^1(\mathbb T)\); they are weak solutions in the sense
of Definition~\ref{def:weak}, and they have a zero contact angle. Weak
solutions in the sense of Definition~\ref{def:weak} include also the
stationary functions \(A(x-x_1)_+(x_2-x)_+\), which have a nonzero
contact angle \cite{BernisFriedman1990}.


\subsection{Contact zones}
\label{subsec:zones}

Throughout, \(y_0>0\) is a fixed level. For \(t\in[0,T]\) we set
\[
\Omega_0(t):=\{x\in\mathbb T:\ 0<u(x,t)<y_0\}.
\]
This set is open, and its components are called the contact zones of
\(u(\cdot,t)\). When two solutions are considered, we write
\(\Omega_0^u(t)\) and \(\Omega_0^v(t)\). At every time the torus is the
disjoint union
\[
\mathbb T=\{u(\cdot,t)=0\}\cup\Omega_0(t)\cup\{u(\cdot,t)\ge y_0\}
\]
of the dry set, the contact zones and the bulk. All conditions of the
class concern the contact zones. On the dry set and on the bulk nothing
is assumed; in particular, the bulk may contain any number of local
maxima and minima with values at least \(y_0\). Away from the contact
points the two solutions are compared by the \(L^2\) norm of their
difference; see Section~\ref{sec:bulk}.

\begin{definition}[Band condition]
\label{def:band}
Let \(0\le b<1\) and \(b'\ge0\). A weak solution \(u\) satisfies the
band condition with \(b\) and \(b'\) if for a.e.\ \(t\in(0,T]\)
\begin{equation}\label{eq:band}
-b'u_x^2\le uu_{xx}\le b\,u_x^2
\qquad\text{on }\Omega_0(t).
\end{equation}
\end{definition}

Since the derivatives of \(u\) up to order
four are continuous on \(P\) (Definition~\ref{def:weak}(a)),
\eqref{eq:band} then holds for every \(t\in(0,T]\): if
\(0<u(x,t)<y_0\), then \((x,s)\in P\) and \(0<u(x,s)<y_0\) for \(s\)
close to \(t\), and \eqref{eq:band} at \((x,s)\) for a.e.\ such \(s\)
gives \eqref{eq:band} at \((x,t)\) by continuity. The same argument
applies to the bounds of Definition~\ref{def:class}(C2). We write
\begin{equation}\label{eq:H0}
H_0:=\operatorname*{ess\,sup}_{0<t<T}\|u(t)\|_{H^1(\mathbb T)} .
\end{equation}
The constant \(H_0\) is finite by Definition~\ref{def:weak}(a). Since
\(u\in C(\mathbb T\times[0,T])\), weak lower semicontinuity gives
\(\|u(t)\|_{H^1(\mathbb T)}\le H_0\) for every \(t\in[0,T]\).

\begin{lemma}[Contact zones at a fixed time]
\label{lem:zones-fixed}
Let \(u\) satisfy the band condition, and let \(t\in(0,T]\). If
\(\Omega_0(t)=\mathbb T\), then \(u(\cdot,t)\) is constant.
Otherwise every contact zone \(I\) of \(u(\cdot,t)\) is an open
interval, \(u_x(\cdot,t)\neq0\) on \(I\), and \(u(\cdot,t)\) is strictly
monotone on \(I\). One endpoint \(a_I\) of \(I\) satisfies
\(u(a_I,t)=0\), and the other endpoint \(z_I\) satisfies
\(u(z_I,t)=y_0\). Moreover
\[
|I|\ge\frac{y_0^2}{H_0^2},
\]
and the number of contact zones is at most \(|\mathbb T|H_0^2/y_0^2\).
\end{lemma}

\begin{proof}
Let \(B:=\max\{b,b'\}\). By \eqref{eq:band},
\(|uu_{xx}|\le B\,u_x^2\) on \(\Omega_0(t)\). If
\(\Omega_0(t)=\mathbb T\), then \(u(\cdot,t)\ge m>0\) on \(\mathbb T\)
for some \(m\), and \(u(\cdot,t)\) has a critical point \(x_0\), since it
is periodic. On \(\mathbb T\) we have
\(|u_{xx}|\le B\,m^{-1}\sup_{\mathbb T}|u_x|\,|u_x|\), and Gr\"onwall's
inequality gives \(u_x=0\) on \(\mathbb T\).

Let now \(\Omega_0(t)\neq\mathbb T\). Then every contact zone \(I\) is
an open interval, and \(u=0\) or \(u=y_0\) at each of its endpoints. Let
\(Z:=\{x\in I:\ u_x(x,t)=0\}\). The set \(Z\) is closed in \(I\). Let
\(x_0\in Z\), and let \(K\subset I\) be a compact interval containing
\(x_0\) in its interior. On \(K\) we have \(u\ge m>0\), and
\eqref{eq:band} gives
\[
|u_{xx}|\le\frac{B\,u_x^2}{u}
\le\frac{B\,\sup_K|u_x|}{m}\,|u_x|
\qquad\text{on }K.
\]
Since \(u_x(x_0,t)=0\), Gr\"onwall's inequality gives \(u_x=0\) on
\(K\). Hence \(Z\) is also open in \(I\). If \(Z\neq\emptyset\), then
\(Z=I\), and \(u\) is constant on \(I\) with a value in \((0,y_0)\),
which contradicts the values at the endpoints. Thus \(u_x\neq0\) on
\(I\), and \(u(\cdot,t)\) is strictly monotone on \(I\). A strictly
monotone function cannot take the same value at both endpoints of
\(I\), hence one endpoint has \(u=0\) and the other one \(u=y_0\).
Finally,
\[
y_0=\Bigl|\int_Iu_x\,dx\Bigr|\le|I|^{1/2}\|u_x(t)\|_{L^2}\le|I|^{1/2}H_0,
\]
and the contact zones are disjoint subsets of \(\mathbb T\).
\end{proof}

Lemma~\ref{lem:zones-fixed} says that below the level \(y_0\) a
solution which satisfies the band condition looks like the edge of a
droplet: every contact zone is a monotone ramp which joins a zero of
\(u\) to the level \(y_0\). Thin necks, that is, local minima with values
in \((0,y_0)\), plateaus and oscillations below \(y_0\) do not occur,
while edges of droplets and touchdown points, at which two ramps meet
at a common zero, are allowed. A positive film with \(\min u\ge y_0\)
has no contact zones.

By Lemma~\ref{lem:zones-fixed}, \(u_x\neq0\) on \(\Omega_0(t)\) for
\(t\in(0,T]\), and on \(\Omega_0(t)\) we set
\begin{equation}\label{eq:h}
h:=\frac u{u_x},
\qquad
\beta:=\frac{uu_{xx}}{u_x^2}=1-h_x .
\end{equation}
Outside \(\Omega_0(t)\) these functions are not used. On \(\Omega_0(t)\)
condition \eqref{eq:band} reads \(-b'\le\beta\le b\), or
\(1-b\le h_x\le1+b'\). The upper bound \(b<1\) excludes contacts of
infinite order; the lower bound may be any number. The function \(h\)
is the distance at which the tangent to the profile meets the level
zero, and \(h_x=1-\beta\); for a wedge all tangents meet the level zero
at the same point.

The point \(a_I\) is called the contact point of \(I\). A point \(a\)
with \(u(a,t)=0\) which is the contact point of two contact zones is
called a touchdown point. The equation, Definition~\ref{def:weak}, the
band condition and the class \(\mathcal C\) below are invariant under
the reflection \(u(x,t)\mapsto u(-x,t)\), which reverses the orientation
of every contact zone. All statements below concern one contact zone at
a time, and for two solutions the contact zones with the same index have
the same orientation (Lemma~\ref{lem:zones-time}). Hence we may assume
that \(u_x>0\) on the contact zone under consideration, so that
\(I=(a_I,z_I)\). For \(t\in(0,T]\) let
\[
X_I(t,\cdot):(0,y_0)\to I
\]
be the inverse of \(u(\cdot,t)|_I\), so that \(u(X_I(t,y),t)=y\). We
call \(y\) the level variable and set
\[
g_I(t,y):=u_x\bigl(X_I(t,y),t\bigr),
\qquad
F_I(t,y):=\partial_yX_I(t,y)=\frac1{g_I(t,y)} .
\]
We also use the logarithmic level
\[
\xi:=\log y,
\qquad
D:=y\partial_y=\partial_\xi .
\]
When no confusion is possible we suppress the index, and we write
\(\beta(t,y):=\beta(X(t,y),t)\). Since \(\partial_x=g\,\partial_y\), one
has \(u_{xx}=gg_y\) and \(u_{xxx}=g\,(gg_y)_y\). Hence
\begin{equation}\label{eq:beta-level}
\beta(t,y)=\frac{yg_y}{g}=D\log g(t,y),
\qquad
DF=-\beta F .
\end{equation}
Thus \(\beta\) is the logarithmic derivative of the slope with respect
to the height, which may vary with the height; if \(\beta\) is a
constant \(s\), then \(g=cy^s\) and \(u=Ad^{1/(1-s)}\). Since the
pressure is \(-u_{xx}\), the band condition is a two-sided bound for
the pressure in the natural scale \(u_x^2/u\).

\emph{Self-concordance.} The band condition has a natural meaning in
convex optimization. Let \(\beta_-\le\beta\le\beta_+<1\) on a contact
zone \(I=(a_I,z_I)\) with \(u_x>0\), and let \(\Phi\) be a function of
\(x\) with \(\Phi''=(u_x/u)^2=h^{-2}\). Then \((\Phi'')^{-1/2}=h\), and
\begin{equation}\label{eq:sc}
1-\beta_+\le h_x=-\frac{\Phi'''}{2(\Phi'')^{3/2}}\le1-\beta_- .
\end{equation}
Thus the function \((1-\beta_-)^2\Phi\) is self-concordant in the sense
of Nesterov and Nemirovskii \cite[Chapter~2]{NesterovNemirovskii1994}:
the absolute value of its third derivative is at most twice the power
\(3/2\) of its second derivative. The band gives in addition a sign and
a positive lower bound. Since \(h\) increases, it
has a limit at \(a_I\), and this limit is zero: otherwise
\((\log u)_x=1/h\) would be integrable at \(a_I\), while \(u(a_I)=0\).
Integration of \eqref{eq:sc} gives
\((1-\beta_+)(x-a_I)\le h(x)\le(1-\beta_-)(x-a_I)\) on \(I\). The arc
length of the Hessian metric of \(\Phi\) is
\((\Phi'')^{1/2}dx=dy/y=d\xi\): the logarithmic level is the natural
coordinate of \(\Phi\), and the distance between the levels \(y\) and
\(z\) in this metric is \(|\log(z/y)|\) for every profile. Since
\(D\log(X(t,y)-a_I)=yF/(X-a_I)=h/(X-a_I)\) at the level \(y\), the
bounds for \(h\) give
\begin{equation}\label{eq:dist}
\Bigl(\frac yz\Bigr)^{1-\beta_-}
\le\frac{X(t,y)-a_I}{X(t,z)-a_I}
\le\Bigl(\frac yz\Bigr)^{1-\beta_+},
\qquad 0<y\le z<y_0 .
\end{equation}
The constants are attained by the power profiles: for \(u=Ad^a\) one
has \(h=d/a\) and \((1-\beta_-)^2\Phi=-\log d\) up to an affine function.
The wedge, \(a=1\), gives the logarithmic barrier \(-\log d\) of the
half-line, for which the self-concordance inequality is an equality. At
a contact of infinite order, \(u=e^{-1/d}\), one has \(h=d^2\), and
\(h_x\) has no positive lower bound.

The band condition and the bands of the class below concern
only \(\beta\). They hold below a small level \(y_0\) in the following
cases.
\begin{enumerate}[label=(\roman*)]
\item Power profiles \(u=Ad^a\), \(a\ge1\), where \(d\) is the distance
to the contact point. Then \(\beta=(a-1)/a\), \(D\beta=0\) and \(h=d/a\). A nonzero contact angle \(a=1\) corresponds
to \(\beta=0\), the quadratic contact \(a=2\) to \(\beta=1/2\), the
contact \(a=3/n\), which occurs for travelling waves
\cite[Theorem~2]{KingTaranets2013} and source-type solutions
\cite{BernisPeletierWilliams1992,GiacomelliGnannOtto2013} with
\(3/2<n<3\), to
\(\beta=1-n/3\), and
the waiting-time threshold \(a=4/n\) to \(\beta=1-n/4\).
\item Finite expansions. Let \(u=A_0d^a(1+\varphi)\) with \(a\ge1\),
\(A_0>0\), where \(\varphi\) is a finite sum of terms
\(c_id^{\gamma_i}|\log d|^{m_i}\), \(\gamma_i>0\), and of a remainder
\(r\) with \(d^j\partial_x^jr\to0\) as \(d\to0\) for \(j\le2\). Then
\[
\beta=\frac{a-1}a+O\Bigl(\max_{j\le2}\bigl|d^j\partial_x^j\varphi\bigr|\Bigr),
\]
so that the band may be taken arbitrarily close to \((a-1)/a\). The
class requires this on time intervals, which holds if \(A_0(t)\) is
bounded from below, the coefficients \(c_i(t)\) are bounded and the
bounds for the remainder are uniform in \(t\). For a nonzero contact
angle, \(a=1\), \(u=\theta d(1+\varphi)\) with
\(d^j\partial_x^j\varphi=O(d^\gamma)\), \(j\le2\), one has
\(|\beta|\le Cu^{\gamma}\), and \(u_x\to\theta\) at the contact point.
\item Logarithmic corrections, \(u=Ad^a|\log d|^m\). Then
\(h=d/(a-m/|\log d|)\) for small \(d\), hence
\(\beta-(a-1)/a=O(|\log d|^{-1})\).
\item Profiles whose exponent has no limit at the contact point, such
as \(u=d^2(1+\varepsilon d^2\sin(1/d))\), for which \(\beta\) stays
within \(O(\varepsilon)\) of \(1/2\) while \(D\beta\) is unbounded; no
bound for \(D\beta\) is assumed.
\end{enumerate}

\begin{lemma}[Profile on a contact zone]
\label{lem:profile}
Let \(u\) satisfy the band condition, let \(t\in(0,T]\) with
\(\Omega_0(t)\neq\mathbb T\), and let \(I=(a_I,z_I)\) be a contact zone of
\(u(\cdot,t)\), with \(u_x>0\) on \(I\), and let \(\beta_-\le\beta_+<1\)
be such that \(\beta_-\le\beta\le\beta_+\) on \(I\); by
\eqref{eq:band} one may take \(\beta_-=-b'\) and \(\beta_+=b\). Then for
\(0<y\le y'<y_0\)
\[
\left(\frac y{y'}\right)^{\beta_+}
\le
\frac{g(t,y)}{g(t,y')}
\le
\left(\frac y{y'}\right)^{\beta_-},
\]
and there is a constant \(C\ge1\), depending only on
\(\beta_-,\beta_+,y_0,H_0,|\mathbb T|\), such that
\[
C^{-1}\left(\frac y{y_0}\right)^{\beta_+}
\le
g(t,y)
\le
C\left(\frac y{y_0}\right)^{\beta_-},
\qquad 0<y<y_0 .
\]
In particular, for \(x\in I\),
\[
C^{-1}(x-a_I)^{1/(1-\beta_+)}\le u(x,t),
\qquad
y_0-u(x,t)\ge C^{-1}(z_I-x).
\]
\end{lemma}

\begin{proof}
The first inequality follows from \(D\log g=\beta\in[\beta_-,\beta_+]\)
by integration in \(\xi=\log y\). By the paragraph on self-concordance,
\(h=y/g\) lies between \((1-\beta_+)(X-a_I)\) and
\((1-\beta_-)(X-a_I)\) at the level \(y\), and \(X(t,y)-a_I\to|I|\) as
\(y\to y_0\). Hence \(g(t,y_0-)\) lies between
\(y_0/((1-\beta_-)|I|)\) and \(y_0/((1-\beta_+)|I|)\), and
\(y_0^2/H_0^2\le|I|\le|\mathbb T|\) by Lemma~\ref{lem:zones-fixed}; the
bounds for \(g\) follow from the first inequality with \(y'\to y_0\).
Finally, \eqref{eq:dist} with \(z\to y_0\) gives, at \(y=u(x,t)\),
\(x-a_I\le|I|(y/y_0)^{1-\beta_+}\), which is the first spatial bound,
and
\[
z_I-x\le|I|\Bigl(1-\Bigl(\frac y{y_0}\Bigr)^{1-\beta_-}\Bigr)
\le|I|\max\{1,1-\beta_-\}\Bigl(1-\frac y{y_0}\Bigr).
\qedhere
\]
\end{proof}

\begin{lemma}[Contact zones in time]
\label{lem:zones-time}
Let \(u\) satisfy the band condition, and assume that
\(\Omega_0(0)\neq\mathbb T\). Then the number \(N\) of contact zones of
\(u(\cdot,t)\) does not depend on \(t\in[0,T]\), and the contact zones can be
labelled \(I_j(t)=(a_j(t),z_j(t))\), \(j=\overline{1,N}\), so that
\(a_j\) and \(z_j\) are continuous functions of \(t\in[0,T]\). The
function \(u(\cdot,0)\) is strictly monotone on each \(I_j(0)\), with the
same orientation as \(u(\cdot,t)\) on \(I_j(t)\), and
\[
X_j(t,y)\to X_j(0,y)\qquad(t\to0),\qquad 0<y<y_0,
\]
where \(X_j(0,\cdot)\) is the inverse of \(u(\cdot,0)|_{I_j(0)}\).
\end{lemma}

\begin{proof}
\emph{Step 0.} Let \(\mathcal S_0\) be the set of \(t\in(0,T]\) with
\(\Omega_0(t)=\mathbb T\), and let \(m\) be the mean value of
\(u_0\). If \(t\in\mathcal S_0\), then \(u(\cdot,t)\equiv m\) by
Lemma~\ref{lem:zones-fixed} and the conservation of mass. Since \(u\)
is uniformly continuous on \(\mathbb T\times[0,T]\), \(\mathcal S_0\) is open
and closed in \((0,T]\). If \(\mathcal S_0=(0,T]\), then \(u_0\equiv m\in
(0,y_0)\) and \(\Omega_0(0)=\mathbb T\), which is excluded. Hence
\(\mathcal S_0=\emptyset\), and Lemma~\ref{lem:zones-fixed} applies at every
\(t\in(0,T]\).

\emph{Step 1: two times.} Let \(s,t\in(0,T]\) with
\(\eta:=\|u(t)-u(s)\|_{L^\infty}\le y_0/16\). For a contact zone \(I\) of
\(u(\cdot,s)\) let
\[
S_I:=\{x\in I:\ 2\eta<u(x,s)<y_0-2\eta\},
\]
an interval by Lemma~\ref{lem:zones-fixed}. On \(S_I\) one has
\(\eta<u(\cdot,t)<y_0-\eta\), hence \(S_I\) lies in one contact zone
\(\varphi(I)\) of \(u(\cdot,t)\). At the endpoints of \(S_I\) one has
\(u(\cdot,t)\le3\eta\) and \(u(\cdot,t)\ge y_0-3\eta\), respectively, so
\(u(\cdot,t)\) takes the value \(y_0/2\) on \(S_I\), and \(u(\cdot,s)\)
and \(u(\cdot,t)\) have the same orientation on \(S_I\). If
\(\varphi(I)=\varphi(I')\) for \(I\neq I'\), then the strictly monotone
function \(u(\cdot,t)|_{\varphi(I)}\) takes the value \(y_0/2\) on the
disjoint sets \(S_I\) and \(S_{I'}\), which is impossible. Hence
\(\varphi\) is injective. Exchanging \(s\) and \(t\), we see that
\(u(\cdot,s)\) and \(u(\cdot,t)\) have the same number of contact zones
and \(\varphi\) is a bijection.

Let \(u_x>0\) on \(I\). By Lemma~\ref{lem:profile}, the left endpoint of
\(S_I\) lies in \((a_I,a_I+C\eta^{1-b}]\), and it lies in
the closure of \(\varphi(I)\); hence
\(a_{\varphi(I)}\le a_I+C\eta^{1-b}\). If
\(a_{\varphi(I)}<a_I\), then \(a_I\in\varphi(I)\), and
Lemma~\ref{lem:profile} for \(u(\cdot,t)\) gives
\(C^{-1}(a_I-a_{\varphi(I)})^{1/(1-b)}\le u(a_I,t)\le
u(a_I,s)+\eta=\eta\). Thus
\[
|a_{\varphi(I)}-a_I|\le C\eta^{1-b}.
\]
In the same way, by the last inequality of Lemma~\ref{lem:profile}, the
other endpoints differ by at most \(C\eta\).

\emph{Step 2: \(t\in(0,T]\).} Since \(u\) is uniformly continuous on
\(\mathbb T\times[0,T]\), there is \(h_0>0\) such that
\(\|u(t)-u(s)\|_{L^\infty}\le y_0/16\) for \(|s-t|\le h_0\). For such
\(s,t\in(0,T]\) let \(\varphi_{s,t}\) be the bijection of Step~1 from
the contact zones of \(u(\cdot,s)\) onto those of \(u(\cdot,t)\). For a
contact zone \(I\) of \(u(\cdot,s)\) choose \(x_I\in I\) with
\(u(x_I,s)=y_0/2\). Since \(2\eta\le y_0/8\), we have \(x_I\in S_I\),
hence \(\varphi_{s,t}(I)\) is the contact zone of \(u(\cdot,t)\) which
contains \(x_I\). Let now \(s,t,t'\in(0,T]\) lie in an interval of length
\(h_0\). Then \(|u(x_I,t)-y_0/2|\le y_0/16\), so that \(x_I\) lies in the
set \(S_{\varphi_{s,t}(I)}\) defined at the time \(t\) with
\(\eta=\|u(t')-u(t)\|_{L^\infty}\le y_0/16\), and
\(\varphi_{t,t'}(\varphi_{s,t}(I))\) is the contact zone of
\(u(\cdot,t')\) which contains \(x_I\), that is, \(\varphi_{s,t'}(I)\).
Thus the bijections \(\varphi\) compose on every interval of length
\(h_0\). A labelling of the contact zones at one time of such an
interval therefore determines a labelling on the whole interval which
is preserved by all \(\varphi_{t,t'}\), and on overlapping intervals
these labellings agree. Hence \(N\) is constant on \((0,T]\), the
labelling can be chosen so that every \(\varphi_{s,t}\) with
\(|s-t|\le h_0\) preserves it, and, by Step~1, the endpoints are
continuous on \((0,T]\).

\emph{Step 3: \(t=0\).} By Step~1 and the uniform continuity of \(u\),
the endpoints \(a_j(t)\) and \(z_j(t)\) are Cauchy as \(t\to0\). Let
\(a_j(0)\) and \(z_j(0)\) be their limits, and let \(u_x>0\) on
\(I_j(t)\). If \(a_j(0)<x<x'<z_j(0)\), then \([x,x']\subset I_j(t)\) for
small \(t\), and by Lemma~\ref{lem:profile}
\[
\begin{gathered}
u(x,t)\ge C^{-1}\bigl(x-a_j(t)\bigr)^{1/(1-b)},
\qquad
u(x',t)-u(x,t)\ge C^{-1}u(x,t)\,(x'-x),
\\
y_0-u(x',t)\ge C^{-1}\bigl(z_j(t)-x'\bigr).
\end{gathered}
\]
Letting \(t\to0\), we get \(0<u_0(x)<u_0(x')<y_0\), where
\(u_0=u(\cdot,0)\), and \(u_0(a_j(0))=0\), \(u_0(z_j(0))=y_0\); moreover
\(z_j(0)-a_j(0)\ge y_0^2/H_0^2\) by Lemma~\ref{lem:zones-fixed}. Hence
\((a_j(0),z_j(0))\) is a contact zone of \(u_0\) on which \(u_0\) is
strictly increasing. Conversely, if \(0<u_0(x)<y_0\), then
\(0<u(x,t)<y_0\) for small \(t\), so \(x\) lies in some \(I_j(t)\),
hence in \([a_j(0),z_j(0)]\), and in \((a_j(0),z_j(0))\) since
\(u_0(a_j(0))=0\) and \(u_0(z_j(0))=y_0\). Thus the contact zones of
\(u_0\) are \(I_j(0):=(a_j(0),z_j(0))\), \(j=\overline{1,N}\), and the
endpoints are continuous on \([0,T]\).

Finally, let \(0<y<y_0\) and let \(\bar x\) be a limit point of
\(X_j(t,y)\) as \(t\to0\). Then \(\bar x\in[a_j(0),z_j(0)]\) and
\(u_0(\bar x)=\lim u(X_j(t,y),t)=y\) by the uniform continuity of
\(u\). Hence \(\bar x=X_j(0,y)\).
\end{proof}

\medskip
\noindent\emph{Flatness.} For \(0<n<3\) the waiting time phenomenon is
governed by the size of \(u^n/d^4\) at the contact point. For \(t>0\) and a contact
zone \(I\) of \(u(\cdot,t)\) we set
\begin{equation}\label{eq:Lambda}
\Lambda_I(t):=\sup_{0<y<y_0}y^{n-4}g_I^4(t,y)\in(0,\infty],
\end{equation}
and we write \(\Lambda_j(t):=\Lambda_{I_j(t)}(t)\) for the contact
zones \(I_j(t)\) of Lemma~\ref{lem:zones-time}; for two solutions we
write \(\Lambda^u_j(t)\) and \(\Lambda^v_j(t)\).

\begin{lemma}[Flat contact zones]
\label{lem:flat}
Let \(u\) satisfy the band condition, let \(t\in(0,T]\), and let
\(I=(a_I,z_I)\) be a contact zone of \(u(\cdot,t)\) with \(u_x>0\), on
which \(\beta_-\le\beta\le\beta_+<1\). Then
\(h\) extends continuously to \(a_I\) with \(h(a_I)=0\), and for
\(x\in I\) and \(d:=x-a_I\)
\[
(1-\beta_+)\,d\le h(x)\le(1-\beta_-)\,d,
\qquad
y^{n-4}g^4=\frac{u^n}{h^4}
\quad\text{at }y=u(x,t).
\]
In particular,
\[
(1-\beta_-)^{-4}\sup_I\frac{u^n}{d^4}
\le
\Lambda_I(t)
\le
(1-\beta_+)^{-4}\sup_I\frac{u^n}{d^4},
\]
so that \(\Lambda_I(t)<\infty\) if and only if \(u(x,t)\le Ad^{4/n}\)
on \(I\) for some constant \(A\).
\end{lemma}

\begin{proof}
The limit \(h(a_I)=0\) and the bounds for \(h\) are proved in the
paragraph on self-concordance after \eqref{eq:beta-level}. Since
\(h=y/g\) at the level \(y=u(x,t)\),
\(y^{n-4}g^4=u^{n-4}(u/h)^4=u^n/h^4\).
\end{proof}

A power profile \(u=Ad^a\) satisfies \(u\le Ad^{4/n}\) if and only if
\(a\ge4/n\). This is the waiting-time threshold: for \(0<n<3\),
initial data which vanish on one side of a point \(x_0\) and satisfy
\(u_0\le A|x-x_0|^{4/n}\) on the other side have a positive waiting
time at \(x_0\) \cite[Sections~4 and~6]{DalPassoGiacomelliGrun2001};
sharp criteria are given in \cite{DeNittiFischer2022}. Contact zones
with this property are called flat in Definition~\ref{def:types}
below. A flat contact zone does not move and stays flat for a short
time (Lemma~\ref{lem:flat-persistence}). For large \(n\) every contact
zone is flat. First, \(u(x,t)\le H_0d^{1/2}\) for every \(t\in[0,T]\) by
the Cauchy--Schwarz inequality, and \(d^{1/2}\le|\mathbb T|^{1/2-4/n}d^{4/n}\)
for \(n\ge8\). Second, if \(\beta\ge-b'\), Lemma~\ref{lem:profile} gives
\(g\le Cy^{-b'}\), hence \(y^{n-4}g^4\le Cy^{n-4-4b'}\), which is bounded
for \(n\ge4(1+b')\), uniformly in \(t\in(0,T]\).

\subsection{Comparison at equal heights and admissible bands}
\label{subsec:coercivity}

Near a contact point we compare two solutions \(u\) and \(v\) at equal
heights. For a contact zone with \(u_x>0\) and the contact point
\(a_j(t)\) let
\begin{equation}\label{eq:U-def}
U_j(t,y):=\int_{a_j(t)}^{X_j(t,y)}u(x,t)\,dx=\int_0^yy'F_j(t,y')\,dy',
\qquad 0<y<y_0,
\end{equation}
be the mass of \(u\) between the contact point and the level \(y\).

For two solutions \(u\) and \(v\) we write, on the \(j\)-th contact
zones,
\begin{equation}\label{eq:differences}
\begin{gathered}
\Delta X_j:=X_{u,j}-X_{v,j},
\qquad
\Delta F_j:=F_{u,j}-F_{v,j}=\partial_y\Delta X_j,
\\
\Delta U_j:=U_{u,j}-U_{v,j},
\qquad
D\Delta U_j=y^2\Delta F_j .
\end{gathered}
\end{equation}
The difference \(\Delta U_j(t,\cdot)\) is a function on the fixed
interval \((0,y_0)\) of heights, wherever the contact points of \(u\)
and \(v\) are. We measure it by a weighted \(L^2\) norm at equal
heights. Fix \(\psi\in C^\infty(\mathbb R)\) with \(0\le\psi\le1\),
\(\psi(r)=1\) for \(r\le1/2\) and \(\psi(r)=0\) for \(r\ge1\), and set
\(\psi_L(y):=\psi(2y/y_0)\) and \(\chi_L:=\psi_L^2\), so that
\(\chi_L=1\) on \((0,y_0/4]\) and \(\chi_L=0\) on \([y_0/2,y_0)\). Every
contact zone \(j\) is given a weight exponent \(m_j\in\mathbb R\), and
\begin{equation}\label{eq:EU-intro}
\E_U(t):=\sum_j\E_{U,j}(t),
\qquad
\E_{U,j}(t):=\frac12\int_0^{y_0}\chi_L(y)\,y^{m_j}|\Delta U_j(t,y)|^2\,dy .
\end{equation}
In this subsection we compute the time derivative of \(\E_U\)
formally and give the condition on a band, the admissibility, under
which it is bounded by \(-c\) times a dissipation; the rigorous
computation is given in Section~\ref{sec:contact}.

\emph{The time derivative.} In the level variables the flux
\(u^nu_{xxx}\) at the level \(y\) equals
\(\mathcal J(g):=y^ng\,(gg_y)_y\), where \(g=u_x\) at this level
(Lemma~\ref{lem:level-equation}). If the flux through the contact point
vanishes, the mass below the level \(y\) changes only by the flux
through this level, and \(\partial_tU=(D-1)\mathcal J(g)\)
(Lemma~\ref{lem:mass-under}). For two solutions we write the difference
of the fluxes along the harmonic path
\[
F_\lambda:=(1-\lambda)F_v+\lambda F_u,
\qquad
g_\lambda:=\frac1{F_\lambda},
\qquad
\beta_\lambda:=D\log g_\lambda,
\qquad \lambda\in[0,1].
\]
For a function \(\beta\) of \(\xi\) let \(\widetilde{\mathcal B}\) be the
operator
\begin{equation}\label{eq:Btilde}
\widetilde{\mathcal B}f:=D^2f+(6\beta-5)Df+\bigl(p(\beta)+4D\beta\bigr)f,
\qquad
p(s):=11s^2-16s+6,
\end{equation}
where \(D\beta\) is the derivative of \(\beta\), and let
\(\widetilde{\mathcal B}_\lambda\) be this operator with \(\beta_\lambda\)
in place of \(\beta\). The difference of the fluxes is the exact
average of linearizations,
\begin{equation}\label{eq:DeltaJ-intro}
\mathcal J(g_u)-\mathcal J(g_v)
=-y^{n-4}\int_0^1g_\lambda^4\,\widetilde{\mathcal B}_\lambda D\Delta U\,d\lambda
\end{equation}
(Subsection~\ref{subsec:mass}); no closeness of the two solutions is
needed, and \(\beta_\lambda\) lies between the local exponents of \(u\)
and \(v\) (Lemma~\ref{lem:harmonic}). For a contact zone \(j\) we set
\begin{equation}\label{eq:mu-lambda}
\mu_\lambda:=y^{m_j+n-3}g_{j,\lambda}^4,
\qquad
\mathbf Y_j:=(\Delta U_j,D\Delta U_j,D^2\Delta U_j),
\qquad 0\le\lambda\le1 .
\end{equation}
With \(f=\Delta U_j\), \(\xi=\log y\) and \(dy=y\,d\xi\), an integration
by parts in \(\xi\) gives, up to terms which contain derivatives of
\(\chi_L\),
\begin{equation}\label{eq:dEU-formal}
\frac{d\E_{U,j}}{dt}
=\int_0^1\!\!\int\chi_L\,\mu_\lambda\,(D+m_j+2)f\cdot\widetilde{\mathcal B}_\lambda Df\,d\xi\,d\lambda .
\end{equation}
The right-hand side contains \(D^3f\), which is not controlled, and the
derivative \(D\beta_\lambda\) of the local exponent, for which the class
contains no bound. Both are removed by integrations by parts.

\emph{The quadratic form.} Fix \(\lambda\) and write \(\beta\), \(\mu\)
and \(m\) for \(\beta_\lambda\), \(\mu_\lambda\) and \(m_j\). The weight
satisfies \(D\mu=\omega\mu\) with
\[
\omega:=D\log\mu=m+n-3+4\beta .
\]
Let \(G:=Df+(m+2)f\). We integrate by parts once the term with
\(D^3f\), and once the term \(4D\beta\cdot G\,Df\), moving the
derivative from \(\beta\) onto \(\mu G\,Df\). This gives
\begin{equation}\label{eq:two-ibp}
\begin{gathered}
\int\mu\,G\cdot\widetilde{\mathcal B}Df\,d\xi=\int\mu\bigl(G\,H-DG\cdot S\bigr)\,d\xi,
\\
S:=D^2f+4\beta Df,
\qquad
H:=(2\beta-5-\omega)D^2f+\bigl(p(\beta)-4\beta\omega\bigr)Df ,
\end{gathered}
\end{equation}
and the right-hand side contains neither \(D^3f\) nor \(D\beta\). The
integrand \(GH-DG\cdot S\) is a quadratic form in
\(\mathbf Y=(f,Df,D^2f)\) whose coefficients are polynomials in
\(\beta\). Finally, for \(\mathbf k=(k_0,k_1,k_2)\in\mathbb R^3\) and
\(K[f]:=k_0f^2+2k_1fDf+k_2(Df)^2\), the integral of the exact derivative
\(D(\mu K[f])=\mu\bigl(\omega K[f]+DK[f]\bigr)\) vanishes, and we add it
to the right-hand side of \eqref{eq:two-ibp}. The three numbers
\(\mathbf k\) remain free, and their choice will make the form negative.
Collecting the terms, the integrand becomes
\(\mu\,\mathbf T_m(\beta;\mathbf k)[\mathbf Y]\), where
\(\mathbf T[\mathbf Y]=\mathbf Y^{\mathsf T}\mathbf T\mathbf Y\) and
\(\mathbf T_m(\beta;\mathbf k)=(t_{ab})_{a,b=0}^2\) is the symmetric
matrix with the entries
\begin{equation}\label{eq:T-matrix}
\begin{aligned}
t_{00}&=\omega k_0,
\qquad
t_{22}=-1,\\
t_{01}&=\tfrac12\Bigl((m+2)\bigl(6-4(m+n+1)\beta-5\beta^2\bigr)+2k_0+2\omega k_1\Bigr),\\
t_{02}&=\tfrac12\bigl(-(m+2)(2\beta+m+n+2)+2k_1\bigr),\\
t_{11}&=6-4(2m+n+3)\beta-5\beta^2+2k_1+\omega k_2,\\
t_{12}&=\tfrac12\bigl(-(6\beta+2m+n+4)+2k_2\bigr).
\end{aligned}
\end{equation}
The entry \(t_{22}=-1\) comes from the term \(-D^2f\cdot D^2f\) in
\(DG\cdot S\). We have proved the following identity; it holds for any
smooth positive \(g\), and it is proved with a cut-off at the contact
point in Lemma~\ref{lem:N-form}.

\begin{lemma}[The identity at equal heights]
\label{lem:identity}
Let \(m\in\mathbb R\), \(\mathbf k\in\mathbb R^3\), let \(g\) be a
smooth positive function on an open interval \(J\) of the variable
\(\xi=\log y\), \(\beta:=D\log g\), \(\mu:=y^{m+n-3}g^4\), and let
\(\widetilde{\mathcal B}\) be the operator \eqref{eq:Btilde}. Then for
every \(f\in C_c^\infty(J)\), with \(\mathbf Y:=(f,Df,D^2f)\),
\[
\int\mu\,(D+m+2)f\cdot\widetilde{\mathcal B}Df\,d\xi
=\int\mu\,\mathbf T_m(\beta;\mathbf k)[\mathbf Y]\,d\xi .
\]
\end{lemma}

By Lemma~\ref{lem:identity}, if \(\mathbf T_m(\beta;\mathbf k)\le-c\mathbf I\)
for every \(\beta\) in a band which contains the local exponents of
both solutions, then the right-hand side of \eqref{eq:dEU-formal} is
bounded by \(-c\) times the dissipation
\begin{equation}\label{eq:DU}
\D_{U,j}:=\int_0^1\!\!\int\chi_L\,\mu_\lambda|\mathbf Y_j|^2\,d\xi\,d\lambda ,
\qquad
\D_U:=\sum_j\D_{U,j},
\end{equation}
whatever the derivatives of the local exponents are. Here and below,
for symmetric matrices we write \(\mathbf A\le\mathbf B\) if
\(\mathbf B-\mathbf A\) is positive semidefinite.

\begin{definition}[Admissible bands]
\label{def:admissible}
Let \(m\in\mathbb R\) and \(-1<\beta_-\le\beta_+<1\). The band
\([\beta_-,\beta_+]\) is called admissible for the weight exponent \(m\) if there
are \(\mathbf k\in\mathbb R^3\) and \(\varepsilon>0\) such that
\[
\mathbf T_m(\beta_-;\mathbf k)\le-\varepsilon\mathbf I
\qquad\text{and}\qquad
\mathbf T_m(\beta_+;\mathbf k)\le-\varepsilon\mathbf I .
\]
\end{definition}

The condition is linear in \(\mathbf k\). Only the two ends of the band
enter it, by the following lemma.

\begin{lemma}[Two ends of a band]
\label{lem:two-ends}
Let \([\beta_-,\beta_+]\) be admissible for the weight exponent \(m\), with
\(\mathbf k\) and \(\varepsilon\) as in Definition~\ref{def:admissible}.
Then there is \(c_1>0\), depending only on \(n\), \(m\), \(\mathbf k\),
\(\varepsilon\) and \(\beta_\pm\), such that
\(\mathbf T_m(\beta;\mathbf k)\le-c_1\mathbf I\) for every
\(\beta\in[\beta_-,\beta_+]\). In particular, every band contained in
\([\beta_-,\beta_+]\) is admissible for the weight exponent \(m\).
\end{lemma}

\begin{proof}
We write \(\mathbf T(\beta)=\mathbf T_m(\beta;\mathbf k)\),
\(\mathbf Y=(Y_0,Y_1,Y_2)\) and \(\mathbf Y'=(Y_0,Y_1)\). Let
\(\mathbf v(\beta):=(t_{02},t_{12})\), and let \(\mathbf B(\beta)\) be
the block of \(\mathbf T(\beta)\) with the indices \(0,1\). Since
\(t_{22}=-1\),
\[
\mathbf T(\beta)[\mathbf Y]
=\mathbf Y'^{\mathsf T}\mathbf A(\beta)\mathbf Y'-\bigl(Y_2-\mathbf v\cdot\mathbf Y'\bigr)^2,
\qquad
\mathbf A:=\mathbf B+\mathbf v\mathbf v^{\mathsf T}.
\]
The entries of \(\mathbf A\) are polynomials of degree at most two in
\(\beta\), and by \eqref{eq:T-matrix} the coefficient \(\mathbf A_2\) of
\(\beta^2\) satisfies
\[
\mathbf A_2[(w_0,w_1)]=\Bigl((m+2)w_0+\tfrac12w_1\Bigr)^2+\tfrac{15}4w_1^2\ge0 .
\]
For
\(\beta=(1-s)\beta_-+s\beta_+\), \(0\le s\le1\),
\[
(1-s)\mathbf A(\beta_-)+s\mathbf A(\beta_+)-\mathbf A(\beta)
=s(1-s)(\beta_+-\beta_-)^2\mathbf A_2\ge0 .
\]
At the ends of the band we take \(Y_2=\mathbf v\cdot\mathbf Y'\), and
obtain
\(\mathbf Y'^{\mathsf T}\mathbf A(\beta_\pm)\mathbf Y'=\mathbf T(\beta_\pm)[\mathbf Y]\le-\varepsilon|\mathbf Y'|^2\).
Hence \(\mathbf A(\beta_\pm)\le-\varepsilon\mathbf I\), and
\(\mathbf A(\beta)\le-\varepsilon\mathbf I\) on the band. Since
\(Y_2^2\le2(Y_2-\mathbf v\cdot\mathbf Y')^2+2|\mathbf v|^2|\mathbf Y'|^2\),
we have
\(|\mathbf Y|^2\le(1+2|\mathbf v|^2)|\mathbf Y'|^2+2(Y_2-\mathbf v\cdot\mathbf Y')^2\),
and hence
\[
\mathbf T(\beta)[\mathbf Y]\le-\varepsilon|\mathbf Y'|^2-\bigl(Y_2-\mathbf v\cdot\mathbf Y'\bigr)^2
\le-c_1|\mathbf Y|^2,
\qquad
c_1:=\frac{\min\{\varepsilon,1\}}{2+2\max_{[\beta_-,\beta_+]}|\mathbf v|^2}.
\qedhere
\]
\end{proof}

Admissible bands are obtained in Appendix~\ref{sec:data} from a frozen
criterion: if the local exponent is a constant \(s\), the form of
Lemma~\ref{lem:identity} has constant coefficients in \(\xi\), and its
negativity is the positivity of the real part of an explicit
polynomial of degree four on a line in the complex plane; then a
narrow band around \(s\) is admissible for a suitable weight exponent
(Lemma~\ref{lem:frozen-to-band}). In this way one obtains, for
instance, admissible bands around the quadratic exponent \(s=1/2\) for
\(0<n<2\) and around the exponent \(s=1-n/3\) of the contacts
\(u\sim d^{3/n}\) for \(3(3-\sqrt3)/4<n<3\) (Theorem~\ref{thm:data-U}),
around \(s=0\) for every
\(0<n<3\) (Corollary~\ref{cor:data-A}), and around \(s=0\) for weights
with \(\kappa>0\) for \(3<n<4\) (Corollary~\ref{cor:zero-U}).

\subsection{Types of contact zones, the class \texorpdfstring{\(\mathcal C\)}{C} and the main result}
\label{subsec:W}

For \(0<y\le y_0\) and a contact zone \(I_j(t)\) we write
\(I_j^y(t):=\{x\in I_j(t):\ u(x,t)<y\}\); these are the contact zones of
\(u(\cdot,t)\) for the level \(y\). Before we define the class, we
explain which conditions on a contact zone are needed for the
comparison at equal heights and where they come from.

\emph{The weight at the contact point.} Two requirements on the weight
\(y^{m_j}\) come from the behaviour of the solutions at the contact
point. If the local exponent is a constant \(s\), then \(g=cy^s\),
\(F\sim y^{-s}\) and \(\Delta U=O(y^{2-s})\), so that the density of
\(\E_{U}\) in \eqref{eq:EU-intro} is \(O(y^{m+4-2s})\), and the density
\(\mu_\lambda|\mathbf Y|^2\) of the dissipation in the variable \(\xi\)
is \(O(y^{m+n+1+2s})\). If the local exponent only lies in a band
\([\underline\beta_j,\overline\beta_j]\), the worst exponents are
\(m+4-2\overline\beta_j\) and
\[
\kappa_j:=m_j+n+1+3\underline\beta_j-\overline\beta_j
\]
(Lemma~\ref{lem:window-U}). The first one has to be larger than \(-1\),
so that \(\E_U\) is finite and continuous in time; the second one has
to be positive, so that the terms on the layer of a cut-off at the
contact point, which appear in the integrations by parts behind
\eqref{eq:dEU-formal}, vanish when the cut-off is removed. These are
the windows (U1) below. The second requirement, (U2), is the
admissibility of the band; it makes the dissipation coercive.

\emph{A nonzero contact angle.} At a contact point with a nonzero
contact angle \(\theta\) one has \(g(t,0+)=\theta\), and a difference of
the two angles produces a perturbation \(\Delta F\approx\mathrm{const}\)
near the contact point. For \(3<n<4\) there are admissible bands around
zero for weights with \(\kappa_j>0\) (Corollary~\ref{cor:zero-U}); the
dissipation controls such a perturbation, and a nonzero contact angle
is admitted by data of type \(U\), without prescribing the angle. For
\(0<n<3\) the admissible bands around zero of Appendix~\ref{sec:data}
are obtained for the weight exponents \(m_j=-(n+1)-2\sigma_j\) with
\(\sigma_j>0\), for which \(\kappa_j<0\) and the dissipation of such a
perturbation is infinite. Therefore, for \(0<n<3\), the angle is
prescribed and common to the two solutions. Then \(\Delta F\) vanishes
at the contact point, and the energy dissipation forces the local
exponent to tend to zero at a power rate \(y^{\gamma}\), with an
exponent \(\gamma\) given by the band (Lemma~\ref{lem:small-band}).
This gains a factor \(y^{2\gamma}\) in the density of the dissipation,
and the window becomes \(\kappa_j+2\gamma_j>0\), which is (A1) below.
For \(n\ge3\) it is conjectured that a contact point cannot move with a
finite dissipation \cite[Conjecture~3.1 and Theorem~3.2]{KnupferVelazquez2025};
Lemma~\ref{lem:critical-pin} below proves this for a slope bounded
uniformly in time. For \(3<n<4\) the angle is not prescribed, and
for \(n\ge4\) a contact zone with a bounded slope is flat, since
\(u\le Cd\le Cd^{4/n}\).

\emph{Flat contact zones.} At a flat contact zone no band is needed:
there the time derivative of \(\E_U\) with the weight exponent
\(m_*:=3(1+b')\) is bounded by its dissipation and by \(\Lambda\,\E_U\),
for every local exponent with \(-b'\le\beta\le b\)
(Lemmas~\ref{lem:garding} and \ref{lem:mass-inequality}), and
\(\Lambda\) stays bounded for a short time
(Lemma~\ref{lem:flat-persistence}). Data are therefore needed only for
the contact zones which are not flat at some time.

\begin{definition}[Types of contact zones]
\label{def:types}
Let \(I=(a_I,z_I)\) be a contact zone of \(u(\cdot,t)\), \(t\in[0,T]\),
with \(u_x>0\).
\begin{enumerate}[label=(\roman*)]
\item The contact zone is flat at the time \(t\) if
\(u(x,t)\le A(x-a_I)^{4/n}\) on \(I\) for some constant \(A\).
\end{enumerate}
A contact zone \(j\) may be given data of one of the following two
types; the bands, the weight exponents and the numbers \(\sigma_j\)
do not depend on \(t\), and only the angles \(\theta_j\) are functions
of \(t\).
\begin{enumerate}[label=(\roman*),resume]
\item Data of type \(U\) are a band
\([\underline\beta_j,\overline\beta_j]\subset(-1,1)\) and a weight exponent
\(m_j\in\mathbb R\) such that
\begin{enumerate}[label={(U\arabic*)}]
\item \(m_j+n+1+3\underline\beta_j-\overline\beta_j>0\) and
\(m_j+5-2\overline\beta_j>0\);
\item the band \([\underline\beta_j,\overline\beta_j]\) is admissible for
the weight exponent \(m_j\).
\end{enumerate}
\item Data of type \(A\) are a band
\([\underline\beta_j,\overline\beta_j]\subset(-1,1)\) with
\(\underline\beta_j\le0\le\overline\beta_j\), a number \(\sigma_j>0\)
and a function \(\theta_j:(0,T]\to(0,\infty)\), the prescribed contact
angle, such that, with
\[
m_j:=-(n+1)-2\sigma_j,
\qquad
\gamma_j:=\min\Bigl\{1-2\overline\beta_j,\
\frac{3-n-5\overline\beta_j}2\Bigr\},
\]
\begin{enumerate}[label={(A\arabic*)}]
\item \(2\sigma_j+\overline\beta_j-3\underline\beta_j<2\gamma_j\);
\item the band \([\underline\beta_j,\overline\beta_j]\) is admissible for
the weight exponent \(m_j\).
\end{enumerate}
\end{enumerate}
\end{definition}

By Lemma~\ref{lem:flat}, for \(t>0\) a contact zone is flat at the time
\(t\) if and only if \(\Lambda_I(t)<\infty\). Condition (A1) is the
window \(\kappa_j+2\gamma_j>0\). By (A1), \(\gamma_j>0\), so that
\(\overline\beta_j<1/2\), and
\[
2\sigma_j<2\gamma_j-\overline\beta_j+3\underline\beta_j
\le3-n-6\overline\beta_j+3\underline\beta_j .
\]
Hence data of type \(A\) exist only for \(0<n<3\), and
\(m_j+5-2\overline\beta_j=4-n-2\sigma_j-2\overline\beta_j>1+4\overline\beta_j-3\underline\beta_j>0\),
which is the second window of (U1).

\begin{definition}[The class \(\mathcal C\)]
\label{def:class}
Let \(u_0\in H^1(\mathbb T)\) be nonnegative with
\(\Omega_0(0)\neq\mathbb T\), and let \(I_1^0,\dots,I_N^0\), \(N\ge0\),
be the contact zones of \(u_0\). Let \(0\le b<1\) and \(b'\ge0\), and
let each contact zone \(j\) be given data of type \(U\) or of type
\(A\), or no data. A weak solution \(u\) of \eqref{eq:tf} on \([0,T]\)
with initial value \(u_0\) belongs to the class \(\mathcal C\) with
these data if \(\Omega_0(t)=\emptyset\) for every \(t\in[0,T]\) in the
case \(N=0\), and if the following hold in the case \(N\ge1\).
\begin{enumerate}[label=(C\arabic*)]
\item \(u\) satisfies the band condition with \(b\) and \(b'\); the
contact zones \(I_j(t)\) of Lemma~\ref{lem:zones-time} are labelled so
that \(I_j(0)=I_j^0\).
\item A contact zone without data is flat at every time
\(t\in[0,T]\). For every \(t_0\in[0,T)\) and every contact zone \(j\)
with data of type \(A\), or with data of type \(U\) which is not flat
at the time \(t_0\), there are \(\tau\in(0,T-t_0]\) and
\(y_*\in(0,y_0]\) such that
\[
\underline\beta_j\,u_x^2\le uu_{xx}\le\overline\beta_j\,u_x^2
\qquad\text{on }I_j^{y_*}(t)\text{ for a.e.\ }t\in(t_0,t_0+\tau].
\]
\item For every contact zone \(j\) with data of type \(A\),
\(|u_x(x,t)|\to\theta_j(t)\) as \(x\to a_j(t)\), \(x\in I_j(t)\), for
a.e.\ \(t\in(0,T]\). The contact point \(a_j(t)\) is not a touchdown
point for \(t\in(0,T]\) if \(j\) has data of type \(A\) and \(n<1\), or
if \(j\) has data of type \(U\) with \(\underline\beta_j<1-n\) and
\(\underline\beta_j\le(2-n)/3\).
\end{enumerate}
\end{definition}

The data are the numbers \(b\), \(b'\), the bands, the weight exponents and the
angles \(\theta_j\); they are common to all solutions of the class. The
numbers \(\tau\) and \(y_*\) in (C2) belong to the solution and may
depend on \(t_0\). If \(N=0\), then either \(u\equiv0\) or \(u\ge y_0\)
on \(\mathbb T\times[0,T]\). The number of contact zones does not change
in time (Lemma~\ref{lem:zones-time}).

\begin{theorem}[Uniqueness in the class \(\mathcal C\)]
\label{thm:main}
Let \(n>0\), and let \(u,v\in\mathcal C\) be weak solutions of
\eqref{eq:tf} on \([0,T]\) with the same initial value and the same
data. Then \(u=v\) on \(\mathbb T\times[0,T]\).
\end{theorem}

The class becomes larger if the level \(y_0\) is decreased or the
numbers \(b\), \(b'\) are increased, with \(b<1\). Hence two solutions
with different levels and different numbers \(b\), \(b'\) are compared
in the class with the smaller level and the larger numbers. Their bands
may also differ, if a common band, with the same weight exponent, gives
data of the same type and both solutions satisfy (C2) and (C3) with
these data. The last requirement has to be checked: a larger band may
make the condition on touchdown points in (C3) effective, since this
condition depends on \(\underline\beta_j\).

For large \(n\) no data are needed. By the paragraph after
Lemma~\ref{lem:flat}, for \(n\ge\min\{4(1+b'),8\}\) every contact zone
of a solution which satisfies the band condition is flat at every time,
and Theorem~\ref{thm:main} gives the following.

\begin{corollary}[Large mobility exponents]
\label{cor:large-n}
Let \(0\le b<1\), \(b'\ge0\) and \(n\ge\min\{4(1+b'),8\}\), and let
\(u_0\in H^1(\mathbb T)\) be nonnegative with
\(\Omega_0(0)\neq\mathbb T\). Then there is at most one weak solution of
\eqref{eq:tf} on \([0,T]\) with initial value \(u_0\) which satisfies
the band condition with \(b\) and \(b'\).
\end{corollary}

\begin{proof}
Let \(u\) be such a solution. We show that every contact zone of \(u\)
is flat at every time \(t\in[0,T]\); then \(u\) belongs to the class
\(\mathcal C\) in which no contact zone has data, and the claim follows
from Theorem~\ref{thm:main}. If \(n\ge8\), then
\(u\le H_0d^{1/2}\le H_0|\mathbb T|^{1/2-4/n}d^{4/n}\) at every time, by
the paragraph after Lemma~\ref{lem:flat}. Let \(n\ge4(1+b')\). By the
same paragraph, \(\Lambda_j(t)\le C\) for \(t\in(0,T]\), and
Lemma~\ref{lem:flat} gives \(u(x,t)\le C(x-a_j(t))^{4/n}\) on
\(I_j(t)\), with \(C\) independent of \(t\). Let \(x\in I_j(0)\). Then
\(x\in I_j(t)\) for small \(t>0\), and letting \(t\to0\), by
Lemma~\ref{lem:zones-time}, we obtain
\(u_0(x)\le C(x-a_j(0))^{4/n}\). Thus the contact zones of \(u_0\) are
flat as well.
\end{proof}

For instance, for \(n\ge4\) the stationary droplets
\(A(x-x_1)_+(x_2-x)_+\) are flat at every time and belong to the class
\(\mathcal C\) without data (Proposition~\ref{prop:droplets}).

More generally, by Lemma~\ref{lem:profile}, a contact zone is flat at a
time \(t>0\) if \(\beta\ge1-n/4\) on \(I_j^{y_*}(t)\) for some level
\(y_*\); for \(n\ge4\) it is flat if \(u(\cdot,t)\) is Lipschitz
continuous, since then \(u\le Ld\le L|\mathbb T|^{1-4/n}d^{4/n}\). Hence
among the weak solutions which satisfy the band condition, whose
initial contact zones are flat and which have one of these two
properties at every time \(t\in(0,T]\), there is at most one with a
given initial value. The contact points of such a solution do not move,
by Lemma~\ref{lem:flat-persistence}; for \(0<n<3\) they are waiting
contact points, compare \cite{CKT2012}.

\subsection{Remarks on the class and the setting}
\label{subsec:comments}
We comment on the conditions of the class, on condition (C2), and on
other boundary conditions.

\emph{The conditions of the class.}
\begin{enumerate}[label=(\roman*),wide=0pt]
\item Condition (C1) excludes critical points of \(u\) below the level
\(y_0\) (Lemma~\ref{lem:zones-fixed}); it bounds \(\beta\) from above by
a number less than one and from below by any number, and it is required
at every time. The band of (C2) is required only near the contact
point, below a level which may depend on the solution and on the time,
and only on a right neighbourhood of every time for data of type \(A\),
respectively of every time at which the contact zone is not flat for
data of type \(U\).
\item For \(0<n<3\) the angles are a selection: from the same initial
value there are solutions with zero and with nonzero contact angle
\cite[Proposition~3.3]{BertschGiacomelliKarali2005}. The existence of
the limit of \(|u_x|\) at a contact point with data of type \(A\)
follows from the band and the finite dissipation
(Lemma~\ref{lem:small-band}(c)); only its value is prescribed in (C3).
For \(3<n<4\) the angle need not be prescribed
(Corollary~\ref{cor:zero-U}).
\item The conditions on touchdown points in (C3) give the vanishing of
the flux through the contact point (Lemma~\ref{lem:mass}). For data of
type \(U\) they are void for \(n\ge2\), and for data of type \(A\) for
\(n\ge1\). At a nonzero angle and for \(n<1\) the condition is a
selection: a constant flux through a touchdown point with a nonzero
angle has a finite dissipation, since \(\int d^{-n}\,dx\) is finite
near a zero of order one. The threshold \((2-n)/3\) is the exponent of
the contacts with a nonzero flux in the formal classification of King
and Bowen \cite[Section~5]{KingBowen2001}.
\item Let a contact zone have data of type \(U\) with
\(\underline\beta_j>0\). At a time \(t_0\in(0,T)\) at which it is not
flat, the bounds of (C2) hold also at \(t_0\), by continuity, as after
Definition~\ref{def:band}; hence \(g(t_0,y)\le Cy^{\underline\beta_j}\)
near \(y=0\) by Lemma~\ref{lem:profile}, and the contact angle is zero.
At a time at which the contact zone is flat, Lemma~\ref{lem:flat} gives
\(g=u/h\le Cd^{4/n-1}\), and the contact angle is zero if \(n<4\); for
\(n\ge4\) a flat contact zone may have a nonzero angle, as the
stationary droplets show.
\item Values of \(\beta\) outside the band of a contact zone, within
\([-b',b]\), are admitted at all levels at the times at which the
contact zone is flat, and above the level \(y_*\) on the intervals of
(C2).
\end{enumerate}

\emph{When condition (C2) holds.}
\begin{enumerate}[label=(\roman*),wide=0pt]
\item If \(\underline\beta_j\le\beta\le\overline\beta_j\) holds on
\(I_j^{y_*}(t)\) for a fixed level \(y_*\) and a.e.\ \(t\in(0,T]\), then
(C2) holds.
\item For a contact zone with data of type \(U\), flatness on
\([0,T_w)\) and the band below some level on a right neighbourhood of
every \(t_0\ge T_w\) give (C2). These conditions admit that the contact
point waits also after \(T_w\). If the contact point moves on every
interval \((T_w,T_w+\tau)\), then its profile at \(T_w\) is not flat, by
Lemma~\ref{lem:flat-persistence}. For data of type \(A\) the band is
required also at the times at which the contact zone is flat.
\item Under (C1) the mass below the level \(y\) is comparable with
\(y\,(X_j(t,y)-a_j(t))\), so that flatness is a condition on the local
mass near the contact point, as in the criteria for the waiting time of
\cite{DeNittiFischer2022}. These criteria concern solutions with zero
contact angle in the class considered there, and (C1) alone does not
give their assumptions; for instance, for \(2<n<3\) the stationary
droplet has a nonzero angle and a contact point which is not flat and
does not move.
\end{enumerate}

\emph{Neumann and Cauchy problems.}
The periodicity is not essential. Let \(u\) be a weak solution on an
interval \((-a,a)\) with the Neumann conditions
\(u_x=u^nu_{xxx}=0\) at \(x=\pm a\), as in
\cite[Problem~I]{BerettaBertschDalPasso}. The even reflection with
respect to \(x=a\), followed by the periodic extension with period
\(4a\), gives a weak solution on the torus of length \(4a\): the
derivatives \(u_x\) and \(u_{xxx}\) are odd with respect to the
reflection and vanish at a wall at which \(u>0\), and the flux vanishes
at the walls; near a wall at which \(u>0\) the reflected function is a
weak solution of a uniformly parabolic equation, and it is smooth there
by the parabolic regularity theory \cite{Eidelman1969}. Theorem~\ref{thm:main} applies if the reflected function
satisfies (C1)--(C3). A local extremum at a wall with a value in
\((0,y_0)\) becomes a critical point below \(y_0\) after the reflection,
which is excluded by (C1) unless the profile is constant. A contact zone
whose contact point stays at a wall becomes one of the two contact
zones at a touchdown point. At such a point the condition on touchdown
points in (C3) is not needed, since the conclusion of
Lemma~\ref{lem:mass} holds there: by the weak form of the
Neumann problem, the mass \(\int_{\pm a}^{x_1}u\,dx\) between the wall
and a point \(x_1\) of the contact zone changes only by the flux at
\(x_1\), and the rest of the proof of case (b) of Lemma~\ref{lem:mass}
applies. The examples of nonuniqueness of
\cite[Section~5]{BerettaBertschDalPasso} satisfy \(u_x(\pm a,t)=0\) for
a.e.\ \(t\) \cite[Remark~1.1]{BerettaBertschDalPasso}. The comparison
at equal heights in Section~\ref{sec:contact} is local at each contact
point and uses only the levels below \(y_0\); the only global parts of
the proof are the \(L^2\) estimate away from the free boundary in
Section~\ref{sec:bulk} and the bound \(H_0\). For a solution on a
half-line with one free boundary, as in
\cite{GiacomelliKnupferOtto2008,GiacomelliGnannKnupferOtto2014,GnannWisse2025,Knupfer2011,Knupfer2015},
they have to be replaced by localized versions. Similarly, for the
Cauchy problem on \(\mathbb R\) with
solutions whose supports stay in a bounded interval on \([0,T]\), which
is the case under the finite speed of propagation
\cite{Bernis1996,Bernis1996CRAS}, the solutions may be regarded as
periodic with a large period.

\section{Strategy of the proof}
\label{sec:strategy}

Let \(u,v\in\mathcal C\) have the same initial value and the same data,
and let
\begin{equation}\label{eq:Tstar}
T_*:=\sup\bigl\{t\in[0,T]:\ u=v\ \text{on}\ \mathbb T\times[0,t]\bigr\}.
\end{equation}
By continuity \(u=v\) on \(\mathbb T\times[0,T_*]\). We assume that
\(T_*<T\) and show that \(u=v\) on \([0,T_*+\tau]\) for some \(\tau>0\),
which contradicts the definition of \(T_*\). This is done by a
Gr\"onwall inequality for the functional
\begin{equation}\label{eq:Phi}
\Phi:=\E_E+\E_U
\end{equation}
of the difference of the two solutions, which vanishes at \(T_*\). Here
\(\E_U\) is the norm at equal heights \eqref{eq:EU-intro} near the
contact points, and \(\E_E\) is a localized \(L^2\) norm of \(u-v\)
away from them, defined in \eqref{eq:EE}. The class is chosen so that
the time derivative of each part is bounded by its dissipation and by
\(\Phi\). We describe the steps.

\emph{The contact zones after the time \(T_*\)}
(Section~\ref{sec:proof}). At the time \(T_*\) the two solutions have
the same contact zones and the same profile \(u_*\). For each contact
zone the common profile decides how it is treated after \(T_*\). If the
contact zone is flat at \(T_*\), both solutions stay flat on a short
time interval, with a bounded \(\Lambda\), and their contact points do
not move (Lemma~\ref{lem:flat-persistence}). Otherwise the contact zone
has data, and condition (C2) gives, for both solutions, the admissible
band of the contact zone below a common level on a short time
interval.

\emph{The \(L^2\) norm at equal points} (Section~\ref{sec:bulk}). The
norm \(\E_E\) is half the integral of \((u-v)^2\) with a cut-off
\(\chi_E\) which vanishes on \(\{\min(u,v)\le y_1\}\) and equals one on
\(\{\min(u,v)\ge2y_1\}\). In this region the mobility is bounded from
below, and
\[
\frac{d\E_E}{dt}+\frac12\D_E\le C\Theta^2\E_E+C\Theta\,\mathcal H_{\mathcal T},
\]
where \(\D_E\) is the dissipation, \(\Theta\ge1\) bounds the \(L^2\) norms
of the third derivatives of the two solutions on
\(\{u>y_1/2\}\) and \(\{v>y_1/2\}\) and is square integrable in time by
the finite dissipation, and
\(\mathcal H_{\mathcal T}=\|u-v\|^2_{H^1(\mathcal T(t))}\) is the
squared \(H^1\) norm of the difference on the transition layer
\(\mathcal T(t)=\{y_1<\min(u,v)<2y_1\}\). The term
\(\mathcal H_{\mathcal T}\) is the only one which is not controlled by
\(\E_E\). For strictly positive solutions one can take
\(2y_1<\min(u,v)\), so that \(\mathcal H_{\mathcal T}=0\); this is the
classical argument.

\emph{The weighted norm at equal heights} (Section~\ref{sec:contact}).
On each contact zone we use the functional \(\E_{U,j}\) of
\eqref{eq:EU-intro}. Its time derivative is computed as in
Subsection~\ref{subsec:coercivity}, but with a cut-off which vanishes
near the contact point: all integrations by parts of
Lemma~\ref{lem:identity} are carried out with this cut-off, and the
cut-off is removed only at the end. The terms on the layer of the
cut-off contain neither the derivative of the local exponent nor third
derivatives of \(\Delta U\), and they tend to zero by the windows (U1)
and (A1); no bound for the derivative of the local exponent near the
contact point is needed. On an admissible band the form of
Lemma~\ref{lem:identity} is negative definite
(Lemma~\ref{lem:two-ends}). On a flat contact zone the same form is
bounded by \(-c|\mathbf Y|^2+CY_0^2\) for every \(\beta\in[-b',b]\)
(Lemma~\ref{lem:garding}), which gives the G\aa rding inequality
\(\frac{d}{dt}\E_{U,j}\le-c\D_{U,j}+C\Lambda\E_{U,j}+\dots\) without any
band. At the fixed heights of the cut-off \(\chi_L\) the solutions are
bounded away from zero, and the terms on the layer of \(\chi_L\) are
bounded by the dissipation and by the \(H^1\) norm of the difference at
these heights, since \(\chi_L\) is the square of a smooth function.

\emph{The matching} (Section~\ref{sec:matching}). At the heights between \(y_1\) and \(4y_1\) both
functionals see the difference of the two solutions, at equal points
and at equal heights, and the two descriptions are comparable there
(Lemma~\ref{lem:comparison}). This gives
\(\mathcal H_{\mathcal T}\le C\E_E+C\nu\D_U+C\nu^{-1}\E_U\) for every
\(0<\nu\le1\) (Lemma~\ref{lem:gamma}).

\emph{Conclusion} (Section~\ref{sec:proof}). With \(\nu\) proportional to \(1/\Theta\) we obtain
\[
\Phi(t_2)-\Phi(t_1)\le C\int_{t_1}^{t_2}\bigl(\Theta^2+a_P\bigr)\Phi\,dt
\qquad\text{for }T_*<t_1<t_2\le T_*+\tau,
\]
where \(a_P\) is the sum of \(\Lambda^u_j+\Lambda^v_j\) over the
contact zones which are flat at \(T_*\). The coefficient is integrable,
and since \(\Phi(t)\to0\) as \(t\downarrow T_*\), we get \(\Phi=0\),
hence \(u=v\) on \([T_*,T_*+\tau]\).

Section~\ref{sec:single} is used everywhere.
Sections~\ref{sec:bulk} and \ref{sec:contact} are independent of each
other, apart from the auxiliary level \(y_1\), and
Section~\ref{sec:matching} combines them.


\section{One solution near its contact points}
\label{sec:single}

In this section \(u\) is one weak solution which satisfies the band
condition, and \(\Omega_0(0)\neq\mathbb T\). We show that it is smooth on
\(\{u>0\}\), write the equation in the level variables, show that at a
nonzero contact angle the local exponent
tends to zero at a power rate, and prove the conservation of mass near
a contact point; the latter gives the evolution of the mass below a
level, on which the comparison at equal heights is based. Finally we
show that flat contact zones do not move and stay flat for a short
time. All constants denoted by \(C\) and \(c\) depend only on \(n\),
\(y_0\), \(|\mathbb T|\), \(H_0\), the numbers \(b\), \(b'\) and the
constants in the assumptions of the lemmas; they do not depend on \(t\). When two
solutions \(u,v\) are considered in the following sections, \(H_0\)
denotes the larger of the two constants \eqref{eq:H0} for \(u\) and
\(v\), so that \(u,v\le CH_0\).

\subsection{The equation in level variables}

\begin{lemma}[Level equation]
\label{lem:level-equation}
Let \(u\) satisfy the band condition. Then \(u\in C^\infty(P)\). On every contact zone
the functions \(X\), \(g\), \(F\) are smooth in
\((t,y)\in(0,T]\times(0,y_0)\), and
\begin{equation}\label{eq:level-eq}
\partial_tX=\partial_y\mathcal J(g),
\qquad
\partial_tF=\partial_y^2\mathcal J(g),
\qquad
\mathcal J(g):=y^ng\,(gg_y)_y .
\end{equation}
Moreover, \(\mathcal J(g)(t,y)=J(u)\bigl(X(t,y),t\bigr)\).
\end{lemma}

\begin{proof}
By Definition~\ref{def:weak}(a),(b), \(u\) is a classical solution of
\eqref{eq:tf} on \(P\). Since \(u>0\) on \(P\), the equation can be
written there in the nondivergence form
\[
u_t+u^nu_{xxxx}+nu^{n-1}u_xu_{xxx}=0 .
\]
Let \(K\subset P\) be a compact cylinder. On \(K\) we have \(u\ge m>0\),
and \(u_t\), \(u_x\), \(u_{xx}\) are bounded. The coefficient
\(nu^{n-1}u_x\) is H\"older continuous on \(K\): in \(x\) since \(u_{xx}\)
is bounded, and in \(t\) since, with the difference quotient
\(\delta_hu(x,t):=(u(x+h,t)-u(x,t))/h\),
\[
|u_x(x,t+k)-u_x(x,t)|
\le|\delta_hu(x,t+k)-\delta_hu(x,t)|+Ch
\le C\frac{|k|}h+Ch\le C|k|^{1/2}
\]
for \(h=|k|^{1/2}\). Hence the equation is uniformly parabolic on \(K\)
with H\"older continuous coefficients, and the interior Schauder
estimates for parabolic equations of higher order \cite{Eidelman1969}
and the usual bootstrap argument give \(u\in C^\infty(P)\).

On a contact zone \(u_x\neq0\) for \(t>0\) by Lemma~\ref{lem:zones-fixed},
so \(X\) is smooth by the implicit function theorem. Differentiating
\(u(X(t,y),t)=y\) in \(t\) gives \(u_xX_t+u_t=0\). Since
\(u_t=-\partial_xJ(u)\) and \(\partial_y=F\partial_x\),
\[
X_t=\frac{\partial_xJ(u)}{u_x}=\partial_y\bigl[J(u)(X(t,y),t)\bigr].
\]
In the level variables \(u=y\), \(u_x=g\), \(u_{xx}=gg_y\), and
\(u_{xxx}=g\,(gg_y)_y\). Hence
\[
J(u)=u^nu_{xxx}=y^ng\,(gg_y)_y=\mathcal J(g).
\]
Differentiation in \(y\) gives the equation for \(F=\partial_yX\).
\end{proof}

The position of the contact point does not appear in
\eqref{eq:level-eq}. This is the main reason for using the level
variables near the contact points.

On a contact zone the band condition and Lemma~\ref{lem:profile}
bound the solution at fixed heights: for \(0<y_*\le y_0/2\), the
functions \(g\) and \(1/g\) are bounded by a constant \(C(y_*)\) at the
levels \(y\in[y_*,7y_0/8]\), and so is
\(|u_{xx}|=|\beta|g^2/y\) at \(x=X(t,y)\), by \eqref{eq:beta-level}.


\subsection{Contact zones with a band around zero}

At a contact zone with a nonzero contact angle the class prescribes a
band which contains \(0\). The following lemma shows that the energy
dissipation then forces \(\beta\) to tend to zero at a power rate; it
uses only the band, at one time. We set
\[
Q_j(t):=\int_{I_j(t)}u^nu_{xxx}^2\,dx ,
\]
so that \(Q_j\in L^1(0,T)\) by Definition~\ref{def:weak}(d).

\begin{lemma}[A band around zero at a contact point]
\label{lem:small-band}
Let \(u\) satisfy the band condition, let \(\Omega_0(0)\neq\mathbb T\),
and let \(-1<\beta_-\le0\le\beta_+<1/2\) with
\[
\gamma_b:=\min\Bigl\{1-2\beta_+,\ \frac{3-n-5\beta_+}2\Bigr\}>0 ,
\]
and \(0<\gamma<\gamma_b\). Let \(t\in(0,T]\) with \(Q_j(t)<\infty\), and
assume that \(u_x>0\) and \(\beta_-\le\beta\le\beta_+\) on \(I_j(t)\).
Write \(Q:=Q_j(t)\). Then:
\begin{enumerate}[label=(\alph*)]
\item \(\displaystyle\int_0^{y_0}\mathcal J^2(g)\,y^{-n-\beta_-}\,dy\le CQ\);
\item \(|\beta(t,y)|\le C_1(1+Q^{1/2})y^{\gamma}\) for \(0<y<y_0\);
\item the limit \(g(t,0+)\in(0,\infty)\) exists, and, with
\[
y_Q:=\min\Bigl\{\frac{y_0}2,\ \Bigl(\frac{\gamma}{4C_1(1+Q^{1/2})}\Bigr)^{1/\gamma}\Bigr\},
\]
for \(0<y\le y_Q\)
\[
e^{-1/4}\le\frac{g(t,y)}{g(t,0+)}\le e^{1/4},
\qquad
|F(t,y)-F(t,0+)|\le C(1+Q^{1/2})\,y^{\gamma}F(t,y);
\]
\item \(\sup_{0<y<y_0}g(t,y)\le C(1+Q)^{-\beta_-/(2\gamma)}\).
\end{enumerate}
The constants depend only on \(n\), \(\beta_\pm\), \(\gamma\), \(y_0\),
\(H_0\) and \(|\mathbb T|\).
\end{lemma}

\begin{proof}
The proof of Lemma~\ref{lem:profile} uses only the bounds for \(\beta\)
on the contact zone at the time \(t\), and with the band
\([\beta_-,\beta_+]\) it gives
\begin{equation}\label{eq:sb-profile}
C^{-1}\Bigl(\frac y{y_0}\Bigr)^{\beta_+}\le g(t,y)\le
C\Bigl(\frac y{y_0}\Bigr)^{\beta_-},
\qquad 0<y<y_0 ,
\end{equation}
with a constant which depends only on \(\beta_\pm\), \(y_0\), \(H_0\)
and \(|\mathbb T|\).

(a) By Lemma~\ref{lem:level-equation}, \(\mathcal J(g)=J(u)\) at the
level \(y\), and \(dx=F\,dy\) on the zone. Since
\(u^nu_{xxx}^2=J^2(u)u^{-n}\) and \(F\ge C^{-1}(y/y_0)^{-\beta_-}\), we
get \(\int_0^{y_0}\mathcal J^2y^{-n-\beta_-}\,dy\le CQ\).

(b) Let \(w:=(g^2)_y=2gg_y\). Since
\(\mathcal J(g)=y^ng\,(gg_y)_y=\frac12y^ngw_y\) and \(dx=F\,dy=dy/g\) on
the zone,
\[
4Q=4\int_0^{y_0}\mathcal J^2(g)\,y^{-n}F\,dy=\int_0^{y_0}y^ng\,w_y^2\,dy .
\]
At the level \(y_0/2\), \(|w|=4|\beta|g^2/y_0\le C\). For
\(0<y<y_0/2\) the Cauchy--Schwarz inequality and \eqref{eq:sb-profile} give
\[
|w(y)|\le C+2Q^{1/2}\Bigl(\int_y^{y_0/2}\frac{ds}{s^ng(s)}\Bigr)^{1/2}
\le C+CQ^{1/2}\Bigl(\int_y^{y_0/2}s^{-n-\beta_+}\,ds\Bigr)^{1/2}.
\]
The last integral is bounded if \(n+\beta_+<1\), equals
\(\log(y_0/(2y))\) if \(n+\beta_+=1\), and is bounded by
\(Cy^{1-n-\beta_+}\) if \(n+\beta_+>1\). Since \(\beta=yw/(2g^2)\) and
\(g^{-2}\le Cy^{-2\beta_+}\),
\[
|\beta|\le Cy^{1-2\beta_+}\Bigl(1+Q^{1/2}\bigl(1+|\log y|+y^{(1-n-\beta_+)/2}\bigr)\Bigr)
\le C_1(1+Q^{1/2})y^{\gamma}
\]
for \(0<y<y_0/2\), since \(1-2\beta_+\ge\gamma_b>\gamma\) and
\(1-2\beta_++(1-n-\beta_+)/2=(3-n-5\beta_+)/2\ge\gamma_b\); for
\(y_0/2\le y<y_0\) the bound holds since \(|\beta|<1\).

(c) By (b), \(\int_0^{y}|\beta|\,ds/s<\infty\), so that \(\log g\) has a
finite limit as \(y\to0\). For \(0<y\le y_Q\),
\[
\bigl|\log g(t,y)-\log g(t,0+)\bigr|\le\int_0^{y}|\beta(t,s)|\,\frac{ds}s
\le\frac{C_1(1+Q^{1/2})y_Q^{\gamma}}{\gamma}\le\frac14 ,
\]
and, in the same way, \(F(t,s)\le e^{1/2}F(t,y)\) for \(0<s\le y\le y_Q\).
Since \(DF=-\beta F\),
\[
|F(t,y)-F(t,0+)|\le\int_0^y|\beta(t,s)|F(t,s)\,\frac{ds}s
\le e^{1/2}F(t,y)\,C_1(1+Q^{1/2})\frac{y^{\gamma}}{\gamma}.
\]

(d) By (c) and \eqref{eq:sb-profile}, \(g(t,y)\le e^{1/2}g(t,y_Q)\le
Cy_Q^{\beta_-}\) for \(0<y\le y_Q\), and \(g(t,y)\le Cy^{\beta_-}\le
Cy_Q^{\beta_-}\) for \(y_Q\le y<y_0\), since \(\beta_-\le0\). Finally
\(y_Q^{-1}\le C(1+Q^{1/2})^{1/\gamma}\), so that
\(y_Q^{\beta_-}\le C(1+Q)^{-\beta_-/(2\gamma)}\).
\end{proof}

Thus at a time at which the dissipation on a contact zone is finite, a
local exponent in a band around zero with \(\gamma_b>0\) forces a
nonzero contact angle. In (c) the relative error of \(F\) is
controlled, and the constant in the comparison of \(g\) with its limit
does not depend on \(Q\); only the level \(y_Q\) does.

\subsection{Conservation of mass and flat contact zones}
\label{subsec:mass-cons}

For a contact zone with \(u_x>0\) let
\[
M(t,y):=\int_0^yX(t,y')\,dy',
\qquad 0<y<y_0,\quad t\in(0,T].
\]
Since \(X(t,\cdot)\) is increasing and \(X(t,y)\to a(t)\) as \(y\to0\),
where \(a(t)\) is the contact point, the substitution \(x=X(t,y')\)
and an integration by parts give
\begin{equation}\label{eq:M-mass}
M(t,y)=yX(t,y)-\int_{a(t)}^{X(t,y)}u(x,t)\,dx .
\end{equation}
Thus \(M\) is determined by the mass of \(u\) between the contact point
and the level \(y\).

\begin{lemma}[Mass identity]
\label{lem:mass}
Let \(u\) satisfy the band condition, fix a contact zone \(j\), and let
\(0<t_1<t_2\le T\). Assume that one of the following holds:
\begin{enumerate}[label=(\alph*)]
\item there is a number \(\beta_*\) with \(n-2+3\beta_*>0\) such that
\(\beta\ge\beta_*\) on \(I_j(t)\) for \(t\in[t_1,t_2]\);
\item \(a_j(t)\) is not a touchdown point for \(t\in[t_1,t_2]\);
\item \(\displaystyle\sup_{0<y<y_0}y^{n-1}\int_{t_1}^{t_2}g_j(t,y)\,dt<\infty\).
\end{enumerate}
Then, for \(0<y<y_0\),
\[
M(t_2,y)-M(t_1,y)=\int_{t_1}^{t_2}\mathcal J(g)(t,y)\,dt .
\]
\end{lemma}

The identity says that the mass between the contact point and the level
\(y\) changes only by the flux through this level, that is, the flux
through the contact point vanishes, in the integrated form. In case (a)
the averages of the flux over the levels in \((h,2h)\) tend to zero as
\(h\to0\); in case (b) the contact point is an endpoint of the support;
case (c) uses the dissipation. Case (c) holds in the following
situations.
\begin{itemize}
\item At a flat contact zone with \(\int_{t_1}^{t_2}\Lambda_j^{1/4}(t)\,dt<\infty\),
since \(y^{n-1}g_j\le\Lambda_j^{1/4}(t)\,y^{3n/4}\).
\item If \(\beta\ge\beta_*\) on \(I_j(t)\) for \(t\in[t_1,t_2]\) with
\(n+\beta_*\ge1\): integration of \(D\log g=\beta\) and
Lemma~\ref{lem:profile} at the level \(y_0/2\) give
\(g_j(t,y)\le Cy^{\beta_*}\), hence \(y^{n-1}g_j\le Cy^{n-1+\beta_*}\le C\).
\item If \(n\ge1\), \(\beta_-\le\beta\le\beta_+\) on \(I_j(t)\) with
\(\beta_-\le0\le\beta_+\), and \(-\beta_-\le2\gamma\) for some
\(0<\gamma<\gamma_b\), with \(\gamma_b\) as in
Lemma~\ref{lem:small-band}: then Lemma~\ref{lem:small-band}(d) gives
\(\sup_{0<y<y_0}g_j(t,y)\le C(1+Q_j(t))\) for a.e.\ \(t\), and
\(Q_j\in L^1(0,T)\).
\end{itemize}
For \(n\ge1/2\) the second situation is more general than case (a),
since then \(1-n\le(2-n)/3\); case (a) is needed only for \(n<1/2\).

\begin{proof}
We assume \(u_x>0\) on the zone and drop the index \(j\).

\emph{The case (a).} Fix \(\rho\in C_c^\infty((1,2))\) with
\(\rho\ge0\) and \(\int\rho\,dr=1\), and for
\(\alpha\in C_c^\infty((1,2))\) and \(h>0\) let
\(\alpha_h(r):=h^{-1}\alpha(r/h)\). Let \(0<h<y_0/4\). On \([h,4h]\) the
band condition gives \(C^{-1}g(t,h)\le g(t,r)\le Cg(t,h)\) and
\(|\partial_rg|=|\beta|g/r\le Cg(t,h)/h\). At the level \(r\) we have
\(\mathcal J(g)=r^nu_{xxx}=r^ng\,\partial_r(g\,\partial_rg)\), and an
integration by parts gives
\begin{equation}\label{eq:J-flat}
\Bigl|\int\alpha_h(r)\,\mathcal J(g)(t,r)\,dr\Bigr|
=\Bigl|\int\partial_r\bigl(\alpha_hr^ng\bigr)\,g\,\partial_rg\,dr\Bigr|
\le C_\alpha h^{n-2}g^3(t,h) ,
\end{equation}
where \(C_\alpha\) depends only on \(\alpha\), \(n\), \(b\) and \(b'\).
Integration of \(D\log g=\beta\ge\beta_*\) and Lemma~\ref{lem:profile}
at the level \(y_0/2\) give \(g(t,h)\le Ch^{\beta_*}\), hence the
right-hand side of \eqref{eq:J-flat} is at most \(Ch^{n-2+3\beta_*}\),
and \(\int\rho_h(r)\mathcal J(g)(\cdot,r)\,dr\to0\) in
\(L^1(t_1,t_2)\) as \(h\to0\). For \(2h<y\),
Lemma~\ref{lem:level-equation} gives
\(\frac d{dt}\int_r^yX(t,y')\,dy'=\mathcal J(g)(t,y)-\mathcal J(g)(t,r)\)
for \(h<r<2h\); we integrate against \(\rho_h(r)\,dr\) and in time. The
function \(\int\rho_h(r)\int_r^yX(t,y')\,dy'\,dr\) differs from
\(M(t,y)\) by at most \(\int\rho_h(r)\int_0^r|X(t,y')|\,dy'\,dr\le
2h\sup|X|\), where the supremum is taken over the levels below \(2h\).
Letting \(h\to0\) we obtain the claim.

\emph{The case (b).} It is enough to prove the
identity on \([s_1,s_2]\) for all \(s_1<s_2\) in a neighbourhood of
every \(t_0\in[t_1,t_2]\). Since \(a(t_0)\) is not a touchdown point and
the contact zones are finitely many intervals with continuous
endpoints, there are \(r_0>0\) and a neighbourhood of \(t_0\) such that
for \(t\) in this neighbourhood \(u(\cdot,t)=0\) on
\([a(t_0)-3r_0,a(t)]\). Let \(y<y'<y_0\) and \(x_1:=X(t_0,y')\). Making
the neighbourhood smaller, we may assume that \(x_1\in I(t)\) and
\(u(x_1,t)>y\), so that \(X(t,y)<x_1\). For small \(\delta>0\) let
\(\psi_\delta\) be the piecewise linear function which equals \(1\) on
\([a(t_0)-2r_0,x_1]\), vanishes outside
\([a(t_0)-3r_0,x_1+\delta]\), and is linear in between. By
Definition~\ref{def:weak}(b) with the test function
\(\psi_\delta(x)\mathbf 1_{[s_1,s_2]}(t)\),
\[
\int_{\mathbb T}\psi_\delta\bigl(u(s_2)-u(s_1)\bigr)\,dx
=
\int_{s_1}^{s_2}\!\!\int_{\mathbb T}J(u)\,\psi_\delta'\,dx\,dt
=
-\frac1\delta\int_{s_1}^{s_2}\!\!\int_{x_1}^{x_1+\delta}J(u)\,dx\,dt,
\]
since \(J(u)=0\) on \(\{u=0\}\). The function \(J(u)\) is continuous near
\(\{x_1\}\times[s_1,s_2]\subset P\). Letting \(\delta\to0\) we get
\[
A(s_2)-A(s_1)=-\int_{s_1}^{s_2}J(u)(x_1,t)\,dt,
\qquad
A(t):=\int_{a(t)}^{x_1}u(x,t)\,dx .
\]
On the other hand, the function
\(A_y(t):=\int_{X(t,y)}^{x_1}u(x,t)\,dx\) is smooth, and by
\(u_t=-\partial_xJ(u)\) and Lemma~\ref{lem:level-equation},
\[
\frac{dA_y}{dt}=-y\,\partial_tX(t,y)-J(u)(x_1,t)+\mathcal J(g)(t,y).
\]
By \eqref{eq:M-mass}, \(M(t,y)=yX(t,y)-A(t)+A_y(t)\). Hence
\[
M(s_2,y)-M(s_1,y)
=
y\,X(t,y)\Big|_{s_1}^{s_2}+\int_{s_1}^{s_2}J(u)(x_1,t)\,dt
+\int_{s_1}^{s_2}\frac{dA_y}{dt}\,dt
=
\int_{s_1}^{s_2}\mathcal J(g)(t,y)\,dt .
\]

\emph{The case (c).} Let
\(\tilde\varphi(s):=\int_{t_1}^{t_2}\mathcal J^2(g)(t,s)F(t,s)\,dt\).
Since \(u^nu_{xxx}^2=J^2(u)u^{-n}\) and \(dx=F\,dy\) on the zone,
\[
\int_0^{y_0}\tilde\varphi(s)\,s^{-n}\,ds=\int_{t_1}^{t_2}Q_j\,dt<\infty .
\]
Hence \(\int_0^{y_0}s^{1-n}\tilde\varphi(s)\,ds/s<\infty\), and there
are \(s_k\to0\) with \(s_k^{1-n}\tilde\varphi(s_k)\to0\). Since
\(F=1/g\), the Cauchy--Schwarz inequality gives
\[
\int_{t_1}^{t_2}|\mathcal J(g)(t,s_k)|\,dt
\le\bigl(s_k^{1-n}\tilde\varphi(s_k)\bigr)^{1/2}
\Bigl(s_k^{n-1}\int_{t_1}^{t_2}g(t,s_k)\,dt\Bigr)^{1/2}\to0 .
\]
For \(s_k<y\), Lemma~\ref{lem:level-equation} gives
\(\frac d{dt}\int_{s_k}^yX(t,y')\,dy'=\mathcal J(g)(t,y)-\mathcal J(g)(t,s_k)\),
and \(\int_0^{s_k}|X(t,y')|\,dy'\le s_k\sup|X|\). Integrating in time and
letting \(k\to\infty\) we obtain the claim.
\end{proof}

For a contact zone with \(u_x>0\) let \(U\) be the mass
\eqref{eq:U-def} of \(u\) between the contact point and the level
\(y\). By \eqref{eq:M-mass}, \(U=yX-M\).

\begin{lemma}[Mass under a level]
\label{lem:mass-under}
Let \(u\) satisfy the band condition, fix a contact zone \(j\), and let
\(0<t_1<t_2\le T\). Assume that the identity of Lemma~\ref{lem:mass}
holds for all \(t_1\le t_1'<t_2'\le t_2\); this is the case under each of
the assumptions (a)--(c) of Lemma~\ref{lem:mass}. Then \(U\) is continuously
differentiable in \(t\) on \([t_1,t_2]\times(0,y_0)\), and
\[
\partial_tU=(D-1)\mathcal J(g)=y\,\partial_y\mathcal J(g)-\mathcal J(g).
\]
\end{lemma}

\begin{proof}
By Lemma~\ref{lem:level-equation}, \(\mathcal J(g)\) is continuous on
\((0,T]\times(0,y_0)\), so the identity of Lemma~\ref{lem:mass} on all
subintervals gives \(\partial_tM=\mathcal J(g)\) on
\([t_1,t_2]\times(0,y_0)\). Moreover \(\partial_tX=\partial_y\mathcal
J(g)\) by \eqref{eq:level-eq}, and \(U=yX-M\).
\end{proof}

\begin{lemma}[Flat contact zones do not move]
\label{lem:flat-fixed}
Let \(u\) satisfy the band condition, fix a contact zone \(j\), and let
\(0<s<t\le T\) with
\[
\int_s^t\Lambda_j^{3/4}(\tau)\,d\tau<\infty .
\]
Then \(a_j(t)=a_j(s)\).
\end{lemma}

\begin{proof}
We drop the index \(j\) and assume \(u_x>0\) on the zone; with
\(\rho\) of the proof of Lemma~\ref{lem:mass}, let
\(L_h(\tau):=\int\rho_h(y)X(\tau,y)\,dy\) for \(0<h<y_0/4\). Since
\(X(\tau,y)\to a(\tau)\) as \(y\to0\), \(L_h(\tau)\to a(\tau)\) as
\(h\to0\). By Lemma~\ref{lem:level-equation},
\(\partial_\tau X=\partial_y\mathcal J(g)\), so that
\(L_h'(\tau)=-\int\partial_y\rho_h\,\mathcal J(g)\,dy\), and
\(\partial_y\rho_h=h^{-1}(\rho')_h\). By \eqref{eq:J-flat} with
\(\alpha=\rho'\), and since
\(g^3(\tau,h)=(h^{n-4}g^4(\tau,h))^{3/4}h^{3-3n/4}\le\Lambda_j^{3/4}(\tau)h^{3-3n/4}\),
\begin{equation}\label{eq:L-h}
|L_h'(\tau)|\le Ch^{n-3}g^3(\tau,h)\le Ch^{n/4}\Lambda_j^{3/4}(\tau).
\end{equation}
Integrating over \([s,t]\) and letting \(h\to0\) we obtain \(a(t)=a(s)\).
\end{proof}

\begin{lemma}[Pinning by the dissipation]
\label{lem:critical-pin}
Let \(u\) satisfy the band condition, fix a contact zone \(j\), and let
\(0<s<t\le T\). If for some level \(y_*\in(0,y_0)\)
\[
C_*:=\sup_{0<y<y_*}y^{n-3}\int_s^tg(\tau,y)\,d\tau<\infty ,
\]
then \(a_j(t)=a_j(s)\). In particular, for \(n\ge3\) a contact point at
which \(|u_x|\) is bounded on \(\{0<u<y_*\}\), uniformly on
\([s,t]\), does not move on \([s,t]\).
\end{lemma}

\begin{proof}
We use the notation of the proof of Lemma~\ref{lem:flat-fixed} and let
\(0<h<y_*/4\). For \(s\le s'<t'\le t\), since
\(|\partial_y\rho_h|\le Ch^{-2}\) and \(\partial_y\rho_h\) vanishes
outside \((h,2h)\), the Cauchy--Schwarz inequality gives
\[
|L_h(t')-L_h(s')|^2
\le\int_s^t\!\!\int_h^{2h}\frac{\mathcal J^2(g)}{y^ng}\,dy\,d\tau
\cdot Ch^{-4}\int_h^{2h}y^3\Bigl(y^{n-3}\int_s^tg\,d\tau\Bigr)dy .
\]
Since \(\mathcal J(g)\) is the flux \(J(u)\) at the height \(y\) and
\(dx=dy/g\) on the contact zone, the first factor is the dissipation of
Definition~\ref{def:weak}(d) over the part of the contact zone where
\(h<u<2h\), and it tends to zero as \(h\to0\). The second factor is at
most \(C\,C_*\). Letting \(h\to0\) we obtain \(a(t')=a(s')\). If
\(|u_x|\le C_0\) below the level \(y_*\) on \([s,t]\), then
\(C_*\le C_0(t-s)y_*^{n-3}\) for \(n\ge3\).
\end{proof}

\begin{lemma}[Persistence of flatness]
\label{lem:flat-persistence}
Let \(u\) satisfy the band condition, let \(\Omega_0(0)\neq\mathbb T\),
fix a contact zone \(j\), and let \(0\le s<T\). If the contact zone is
flat at the time \(s\) (Definition~\ref{def:types}(i)), then there are \(\tau>0\) and \(\Lambda_*\) such
that \(\Lambda_j(t)\le\Lambda_*\) for \(t\in(s,s+\tau]\), and
\(a_j\) is constant on \([s,s+\tau]\).
\end{lemma}

\begin{proof}
We assume \(u_x>0\) on the zone and drop the index \(j\) except in \(\Lambda_j\). For
\(0<h<y_0/8\) let \(S_h:=L_{2h}-L_h\), with \(L_h\) of the proof of
Lemma~\ref{lem:flat-fixed}, so that
\(S_h(t)=\int\rho(r)\bigl(X(t,2hr)-X(t,hr)\bigr)\,dr\). By
Lemma~\ref{lem:profile} with \(\beta_-=-b'\) and \(\beta_+=b\), \(g(t,\cdot)\) is
comparable with \(g(t,h)\) on \([h,4h]\), so that \(S_h(t)\) is
comparable with \(h/g(t,h)\) for \(t>0\), and by \eqref{eq:L-h},
\(|S_h'(t)|\le Ch^{n-3}g^3(t,h)\). Hence \(|(S_h^4)'|\le Ch^n\) on
\((0,T]\), with \(C\) independent of \(h\) and \(t\). By
Lemma~\ref{lem:zones-time}, \(S_h\) is continuous on \([0,T]\).

We show that \(S_h^4(s)\ge c_sh^n\) with \(c_s>0\) independent of
\(h\). By \eqref{eq:dist} with \(\beta_+=b\),
\(X(t,2y)-X(t,y)\ge(2^{1-b}-1)(X(t,y)-a(t))\) for \(t>0\), and by
Lemma~\ref{lem:zones-time} this holds also at \(t=0\). At the time
\(s\) the zone is flat, \(u(\cdot,s)\le A(x-a(s))^{4/n}\), so that
\(X(s,y)-a(s)\ge(y/A)^{n/4}\). Taking \(y=hr\) and integrating against
\(\rho(r)\,dr\) we obtain \(S_h(s)\ge ch^{n/4}\).

Therefore \(S_h^4(t)\ge c_sh^n/2\) for \(s\le t\le s+c_s/(2C)\),
\(t\le T\). This gives \(g^4(t,h)\le C'h^{4-n}\) for these \(t>0\) and
\(0<h<y_0/8\), and, with Lemma~\ref{lem:profile} at the other levels, a
bound for \(\Lambda_j(t)\) on \((s,s+\tau]\),
\(\tau:=\min\{c_s/(2C),T-s\}\). By Lemma~\ref{lem:flat-fixed}, \(a\) is
constant on \([s',s+\tau]\) for every \(s'\in(s,s+\tau)\), and by
continuity on \([s,s+\tau]\).
\end{proof}

\section{The \texorpdfstring{\(L^2\)}{L2} estimate away from the free boundary}
\label{sec:bulk}

Throughout this section \(u\) and \(v\) are weak solutions of
\eqref{eq:tf} on \([0,T]\) with the same initial value, which satisfy
the band condition, and
\(\Omega_0(0)\neq\mathbb T\). We write
\[
W:=u-v .
\]
We fix an auxiliary level
\[
0<y_1\le\frac{y_0}{16},
\qquad
\eta_0:=\frac{y_1}{16},
\qquad
\eta(t):=\|u(\cdot,t)-v(\cdot,t)\|_{L^\infty(\mathbb T)} .
\]
All constants \(C\) depend only on the quantities listed at the
beginning of Section~\ref{sec:single} and on \(y_1\). We estimate the
\(L^2\) norm of \(W\) on \(\{\min(u,v)\ge y_1\}\). There the mobility is bounded from below, and the only
difficulty is that the coefficients contain the third derivatives of
the solutions, which are controlled only in \(L^2\), in space and time,
by the energy dissipation (Lemma~\ref{lem:interior}). The result is
Lemma~\ref{lem:bulk}: the time derivative of the localized \(L^2\) norm
\(\E_E\) is controlled by its dissipation, by \(\E_E\) itself, and by
the squared \(H^1\) norm \(\mathcal H_{\mathcal T}\) of \(W\) on the
transition layer \(\{y_1<\min(u,v)<2y_1\}\).


\subsection{Interior bounds}

\begin{lemma}[Interior bounds]
\label{lem:interior}
Let
\[
\Theta(t):=1
+\|u_{xxx}(t)\|_{L^2(\{u(\cdot,t)>y_1/2\})}
+\|v_{xxx}(t)\|_{L^2(\{v(\cdot,t)>y_1/2\})}.
\]
Then \(\Theta\in L^2(0,T)\), and for a.e.\ \(t\), on the set
\(\{u(\cdot,t)\ge y_1\}\),
\[
|u_x|^2+|u_{xx}|\le C\Theta(t),
\qquad
|u_x|^4+|u_{xx}|^2\le C\Theta^2(t),
\]
and the same holds for \(v\) on \(\{v(\cdot,t)\ge y_1\}\).
\end{lemma}

\begin{proof}
By Definition~\ref{def:weak}(d),
\[
\Bigl(\frac{y_1}2\Bigr)^n\int_0^T\!\!\int_{\{u>y_1/2\}}u_{xxx}^2\,dx\,dt
\le
\iint_{\{u>0\}}u^nu_{xxx}^2\,dx\,dt<\infty,
\]
hence \(\Theta\in L^2(0,T)\). Next, \(\|u_x(t)\|_{L^2}\le H_0\) for every
\(t\), so
\[
|u(x,t)-u(x',t)|\le H_0|x-x'|^{1/2}.
\]
Let \(r:=\min\{(y_1/(2H_0))^2,|\mathbb T|/4\}\). If \(u(x,t)\ge y_1\), then
\(u>y_1/2\) on \(I:=(x-r,x+r)\). The Gagliardo--Nirenberg inequalities \cite{Nirenberg1959} on
the interval \(I\), applied to \(G=u_x\),
\[
\|G\|_{L^\infty(I)}
\le C\bigl(\|G\|_{L^2(I)}^{3/4}\|G_{xx}\|_{L^2(I)}^{1/4}+\|G\|_{L^2(I)}\bigr),
\]
\[
\|G_x\|_{L^\infty(I)}
\le C\bigl(\|G\|_{L^2(I)}^{1/4}\|G_{xx}\|_{L^2(I)}^{3/4}+\|G\|_{L^2(I)}\bigr),
\]
with \(C\) depending on \(r\), give
\(|u_x(x)|\le C\Theta^{1/4}\) and \(|u_{xx}(x)|\le C\Theta^{3/4}\).
Since \(\Theta\ge1\), the claim follows. The same proof works with
\(y_1\) replaced by any positive level.
\end{proof}

\subsection{The localized \texorpdfstring{\(L^2\)}{L2} identity}

Fix \(\phi\in C^\infty(\mathbb R)\) with \(0\le\phi\le1\),
\(\phi(r)=0\) for \(r\le1\) and \(\phi(r)=1\) for \(r\ge2\). Set
\begin{equation}\label{eq:EE}
\chi_E(x,t):=\phi\!\left(\frac{u(x,t)}{y_1}\right)
\phi\!\left(\frac{v(x,t)}{y_1}\right),
\qquad
\E_E(t):=\frac12\int_{\mathbb T}\chi_E\,W^2\,dx .
\end{equation}
Let \(t\in(0,T]\). The function \(\phi(u/y_1)\) vanishes on the open set
\(\{u<y_1\}\), and it is smooth in \((x,t)\) on the open set
\(\{u>y_1/2\}\subset P\), since \(u\in C^\infty(P)\) by
Lemma~\ref{lem:level-equation}. These two sets cover
\(\mathbb T\times(0,T]\), hence \(\phi(u/y_1)\in C^\infty(\mathbb T\times
(0,T])\), and the same holds for \(\phi(v/y_1)\) and \(\chi_E\).
Moreover \(0\le\chi_E\le1\),
\[
\{\chi_E>0\}\subset\{\min(u,v)>y_1\},
\qquad
\chi_E=1\ \text{on}\ \{\min(u,v)\ge2y_1\}.
\]
Hence \(0<\chi_E<1\) only on the transition layer
\begin{equation}\label{eq:transition-set}
\mathcal T(t):=\bigl\{x\in\mathbb T:\ y_1<\min(u,v)(x,t)<2y_1\bigr\},
\end{equation}
and \(\partial_x\chi_E\), \(\partial_t\chi_E\) vanish outside
\(\mathcal T(t)\). A function is said to be supported in
\(\mathcal T(t)\) if it vanishes outside \(\mathcal T(t)\); all bounds on
\(\mathcal T(t)\) stated below hold on its closure.
On \(\operatorname{supp}\chi_E\) both solutions are positive, and
\[
J(u)-J(v)=u^nW_{xxx}+(u^n-v^n)v_{xxx}.
\]
We define
\[
\D_E:=\int_{\mathbb T}\chi_E\,u^nW_{xx}^2\,dx,
\qquad
\mathcal Q_E:=\int_{\mathbb T}\chi_E\Bigl[-(u^n)_xW_xW_{xx}+(u^n-v^n)v_{xxx}W_x\Bigr]dx,
\]
and
\[
\mathcal R_E:=
\frac12\int_{\mathbb T}\partial_t\chi_E\,W^2dx
+\int_{\mathbb T}\partial_x\chi_E\,W\bigl(J(u)-J(v)\bigr)dx
-\int_{\mathbb T}\partial_x\chi_E\,u^nW_xW_{xx}\,dx .
\]

\begin{lemma}[Localized \(L^2\) identity]
\label{lem:localized}
The function \(\E_E\) is continuously differentiable on \((0,T]\), and
\[
\frac{d\E_E}{dt}+\D_E=\mathcal Q_E+\mathcal R_E .
\]
\end{lemma}

\begin{proof}
For \(t\ge t_0>0\) the closure of
\(\{(x,t):\chi_E>0,\ t\ge t_0\}\) is a compact subset of
\(\{u\ge y_1,\ v\ge y_1,\ t\ge t_0\}\subset P\), where \(u\) and \(v\)
are smooth. Hence differentiation under the integral is allowed and
the integrations by parts below have no boundary terms. Since
\(W_t=-\partial_x\bigl(J(u)-J(v)\bigr)\),
\[
\frac{d\E_E}{dt}
=
\frac12\int\partial_t\chi_E\,W^2
+\int\partial_x\chi_E\,W\bigl(J(u)-J(v)\bigr)
+\int\chi_EW_x\bigl(u^nW_{xxx}+(u^n-v^n)v_{xxx}\bigr),
\]
and
\[
\int\chi_Eu^nW_xW_{xxx}
=
-\int\chi_Eu^nW_{xx}^2-\int\chi_E(u^n)_xW_xW_{xx}
-\int\partial_x\chi_E\,u^nW_xW_{xx}.
\]
Collecting the terms gives the claim.
\end{proof}

\subsection{The transition layer}
\label{subsec:transition}

\begin{lemma}[Labelling at a fixed time]
\label{lem:labelling}
Let \(t>0\) with \(\eta(t)\le\eta_0\). The contact zones of \(u\) and
\(v\) can be labelled so that, for every \(j\), the contact zones
\(I_j^u(t)\) and \(I_j^v(t)\) have the same orientation and
\[
X_{v,j}(t,y)\in I_j^u(t)
\qquad
\text{for }\eta(t)<y<y_0-\eta(t).
\]
\end{lemma}

\begin{proof}
Step~1 of the proof of Lemma~\ref{lem:zones-time} uses only that two
profiles differ by at most \(\eta\le y_0/16\) in the maximum norm and
are strictly monotone on their contact zones; here
\(\eta\le\eta_0\le y_0/256\). Applied to \(v(\cdot,t)\) and
\(u(\cdot,t)\), it gives a bijection between their contact zones which
preserves the orientation, and the contact zone of \(u\) assigned to the
\(j\)-th contact zone of \(v\) contains the point \(X_{v,j}(t,y_0/2)\).
The set \(\{X_{v,j}(t,y):\eta<y<y_0-\eta\}\) is connected, contains
this point and lies in \(\{0<u(\cdot,t)<y_0\}\); hence it lies in this
contact zone of \(u\).
\end{proof}

The terms \(\mathcal R_E\) contain derivatives of \(\chi_E\) and live on
the transition layer. We set
\begin{equation}\label{eq:HT}
\mathcal H_{\mathcal T}(t):=\|W(t)\|^2_{H^1(\mathcal T(t))}=\int_{\mathcal T(t)}\bigl(W^2+W_x^2\bigr)\,dx ,
\end{equation}
where \(\mathcal T(t)\) is the transition layer \eqref{eq:transition-set}.

\begin{lemma}[Transition terms]
\label{lem:transition}
For a.e.\ \(t\) with \(\eta(t)\le\eta_0\),
\(|\mathcal R_E|\le C\Theta(t)\,\mathcal H_{\mathcal T}\), with a
constant independent of \(t\).
\end{lemma}

\begin{proof}
\emph{Step 1: coefficients on \(\mathcal T\).} Let \(x\) belong to
the closure of \(\mathcal T(t)\). Then \(\min(u,v)(x)\in[y_1,2y_1]\).
Since \(|u-v|\le\eta_0\), the values \(u(x)\) and \(v(x)\) lie in
\([y_1,2y_1+\eta_0]\subset[y_1,y_0/4)\), and \(x\) lies in a contact
zone of \(u\) and in a contact zone of \(v\), at levels in
\([y_1,y_0/4]\). By Lemma~\ref{lem:profile}, \(u_x\) and \(v_x\) are
bounded above and away from zero at \(x\), and
\(u_{xx}=\beta u_x^2/u\), \(v_{xx}=\beta v_x^2/v\) are bounded. Hence the
derivatives of \(\chi_E\) up to order two are bounded on
\(\mathcal T(t)\), and the third derivatives of \(\chi_E\) and \(u^n\)
are bounded by \(C(1+|u_{xxx}|+|v_{xxx}|)\) there.

Let \(J\) be a component of \(\mathcal T(t)\). On \(J\) the functions
\(u\) and \(v\) are strictly monotone, and they increase in the same
direction: the contact zones of \(u\) and \(v\) which contain \(J\) have
the same orientation by Lemma~\ref{lem:labelling}. If \(x<x'\) in
\(J\) and both increase, then \(c(x'-x)\le u(x')-u(x)\le C(x'-x)\), the
same holds for \(v\), and hence for \(\min(u,v)\), since
\(\min\{a',b'\}-\min\{a,b\}\) lies between \(\min\{a'-a,b'-b\}\) and
\(\max\{a'-a,b'-b\}\). Thus \(\min(u,v)\) increases on \(J\) from \(y_1\)
to \(2y_1\), and \(y_1/C\le|J|\le y_1/c\). The Sobolev inequality on
these intervals gives
\(\|W\|^2_{L^\infty(\mathcal T(t))}\le C\mathcal H_{\mathcal T}\). Since
\(\mathcal T(t)\subset\{u>y_1/2\}\cap\{v>y_1/2\}\) and \(\Theta\ge1\),
\[
\int_{\mathcal T(t)}\bigl(1+|u_{xxx}|+|v_{xxx}|\bigr)|W|\bigl(|W|+|W_x|\bigr)\,dx
\le C\Theta\,\|W\|_{L^\infty(\mathcal T(t))}\mathcal H_{\mathcal T}^{1/2}\le C\Theta\,\mathcal H_{\mathcal T} .
\]

\emph{Step 2: the bound for \(\mathcal R_E\).} In the second term of
\(\mathcal R_E\) we have \(J(u)-J(v)=u^nW_{xxx}+(u^n-v^n)v_{xxx}\). We
integrate by parts,
\[
\int\partial_x\chi_E\,u^nWW_{xxx}
=
-\int\partial_x(\partial_x\chi_E\,u^n)\,WW_{xx}
-\int\partial_x\chi_E\,u^nW_xW_{xx},
\]
and then use
\[
\int fWW_{xx}=-\int f_xWW_x-\int fW_x^2,
\qquad
\int fW_xW_{xx}=-\frac12\int f_xW_x^2
\]
for \(f=\partial_x(\partial_x\chi_E\,u^n)\) and
\(f=\partial_x\chi_E\,u^n\), respectively. These functions are
supported in \(\mathcal T(t)\) and contain derivatives of \(u\) and
\(v\) of order at most two, so that they are bounded. The derivative of
the first one contains third derivatives and multiplies \(WW_x\); the
derivative of the second one contains derivatives of order at most two
and multiplies \(W_x^2\). The same applies to the last term of
\(\mathcal R_E\). Since \(|u^n-v^n|\le C|W|\) on \(\mathcal T(t)\), the
term with \((u^n-v^n)v_{xxx}\) is bounded by
\(C\int_{\mathcal T(t)}|v_{xxx}|W^2\).

For the first term of \(\mathcal R_E\),
\(\partial_t\chi_E=\Psi_uu_t+\Psi_vv_t\), where
\[
\Psi_u:=\frac1{y_1}\phi'\!\left(\frac u{y_1}\right)\phi\!\left(\frac v{y_1}\right),
\qquad
\Psi_v:=\frac1{y_1}\phi\!\left(\frac u{y_1}\right)\phi'\!\left(\frac v{y_1}\right),
\]
are supported in \(\mathcal T(t)\). Since \(u_t=-\partial_xJ(u)\),
\[
\frac12\int\Psi_uu_tW^2
=
\frac12\int J(u)\,\partial_x\bigl(\Psi_uW^2\bigr),
\]
where \(\Psi_u\) and \(\partial_x\Psi_u\) are bounded, and
\(|J(u)|\le C|u_{xxx}|\) on \(\mathcal T(t)\). The same holds for the
\(v\)-term. Thus every term of \(\mathcal R_E\) is either of the form
\(\int fW^{(a)}W^{(b)}\) with \(a,b\le1\) and a bounded \(f\) supported
in \(\mathcal T(t)\), or bounded by the left-hand side of the last
inequality of Step~1. This proves the claim.
\end{proof}

\subsection{The bulk estimate}

Set
\[
\mathcal W_1:=\int\chi_EW_x^2\,dx,
\qquad
\mathcal W_2:=\int\chi_EW_{xx}^2\,dx .
\]

\begin{lemma}[Bulk estimate]
\label{lem:bulk}
For a.e.\ \(t\) with \(\eta(t)\le\eta_0\),
\[
\mathcal W_1\le(2\E_E)^{1/2}\mathcal W_2^{1/2}+C\mathcal H_{\mathcal T},
\qquad
\mathcal W_2\le y_1^{-n}\D_E,
\qquad
\mathcal Q_E\le\frac12\D_E+C\Theta^2\E_E+C\Theta\,\mathcal H_{\mathcal T}.
\]
\end{lemma}

\begin{proof}
Integrating by parts,
\[
\mathcal W_1=-\int\chi_EWW_{xx}-\int\partial_x\chi_E\,WW_x
\le(2\E_E)^{1/2}\mathcal W_2^{1/2}+C\mathcal H_{\mathcal T},
\]
since \(|\partial_x\chi_E|\le C\) and \(\partial_x\chi_E\) is supported
in \(\mathcal T(t)\). The second inequality holds since \(u\ge y_1\) on
\(\operatorname{supp}\chi_E\).

On \(\operatorname{supp}\chi_E\) the functions \(u\) and \(v\) take
values in \([y_1,C]\), so that \(|(u^n)_x|\le C|u_x|\le C\Theta^{1/2}\)
and \(|u^n-v^n|\le C|W|\) by Lemma~\ref{lem:interior}, and
\(\|v_{xxx}\|_{L^2(\operatorname{supp}\chi_E)}\le\Theta\). Let
\(\varepsilon>0\). The first term of \(\mathcal Q_E\) is bounded by
\(C\Theta^{1/2}\mathcal W_1^{1/2}\mathcal W_2^{1/2}\le\varepsilon\mathcal W_2+C_\varepsilon\Theta\mathcal W_1\),
and the second one by
\(C\Theta\,\|\chi_E^{1/2}W\|_{L^\infty}\mathcal W_1^{1/2}\). Since
\(\chi_EW^2\) has the mean value \(2\E_E/|\mathbb T|\) and
\(|\partial_x(\chi_EW^2)|\le|\partial_x\chi_E|W^2+2\chi_E|W||W_x|\),
\[
\|\chi_E^{1/2}W\|^2_{L^\infty}
\le C\E_E+C\mathcal H_{\mathcal T}+C\E_E^{1/2}\mathcal W_1^{1/2},
\]
and Young's inequality gives
\(\Theta\|\chi_E^{1/2}W\|_{L^\infty}\mathcal W_1^{1/2}\le C\Theta\bigl(\mathcal W_1+\E_E+\mathcal H_{\mathcal T}\bigr)\).
Finally, by the first inequality,
\(\Theta\mathcal W_1\le\varepsilon\mathcal W_2+C_\varepsilon\Theta^2\E_E+C\Theta\mathcal H_{\mathcal T}\).
Collecting the terms, using \(\Theta\ge1\) and the second inequality
with \(\varepsilon\) small gives the claim.
\end{proof}

For strictly positive solutions we may take \(2y_1<\min(u,v)\); then the
transition layer is empty, \(\mathcal H_{\mathcal T}=0\), and
Lemma~\ref{lem:bulk} with Gr\"onwall's inequality gives the uniqueness.
In general the term \(\mathcal H_{\mathcal T}\) lives at heights between
\(y_1\) and \(2y_1\), where the contact zones are, and it is not
controlled by \(\E_E\). It is controlled in Sections~\ref{sec:contact}
and \ref{sec:matching}, by comparing the two solutions at equal heights.

\section{Two solutions at equal heights}
\label{sec:contact}

In this section \(u\) and \(v\) are weak solutions of \eqref{eq:tf} on
\([0,T]\) with the same initial value, which satisfy the band condition,
and \(\Omega_0(0)\neq\mathbb T\); we compare them near their contact
points at equal heights. The constants are as in
Section~\ref{sec:single}. We compare the contact zones of \(u\) and \(v\)
with the same index; the labelling of Lemma~\ref{lem:zones-time} starts
from the same contact zones of \(u_0\). We first write the difference of
the fluxes along the harmonic path and describe the behaviour of the
differences \eqref{eq:differences} at the contact point. Then we prove
the identity of Lemma~\ref{lem:identity} with a cut-off at the contact
point and remove the cut-off: on admissible bands this gives the
coercivity, and at flat contact zones a G\aa rding inequality.

\subsection{The difference of the fluxes}
\label{subsec:mass}

Let \(F_\lambda\), \(g_\lambda\) and \(\beta_\lambda\) be the functions
of the harmonic path of Subsection~\ref{subsec:coercivity}, for a fixed
contact zone.

\begin{lemma}[Harmonic path]
\label{lem:harmonic}
For \(\lambda\in[0,1]\) the following holds.
\begin{enumerate}[label=(\roman*),leftmargin=*]
\item
\[
\mathcal J(g_u)-\mathcal J(g_v)
=
\int_0^1\mathcal J'(g_\lambda)\bigl[-g_\lambda^2\,\Delta F\bigr]\,d\lambda,
\qquad
\mathcal J'(g)[\varphi]
=
y^n\Bigl[\varphi\,(gg_y)_y+g\,(\varphi g_y+g\varphi_y)_y\Bigr].
\]
\item With \(w_\lambda:=\lambda F_u/F_\lambda\in[0,1]\),
\(\beta_\lambda=w_\lambda\beta_u+(1-w_\lambda)\beta_v\); in particular,
if \(\beta_-\le\beta\le\beta_+\) for \(u\) and for \(v\) at a level
\(y\), then \(\beta_-\le\beta_\lambda\le\beta_+\) at this level for
every \(\lambda\).
\item
\[
\int_0^1g_\lambda^4\,d\lambda=\frac{g_ug_v\,(g_u^2+g_ug_v+g_v^2)}3 .
\]
\end{enumerate}
\end{lemma}

\begin{proof}
(i) Since \(\partial_\lambda g_\lambda=-g_\lambda^2(F_u-F_v)\), the
formula is the fundamental theorem of calculus for
\(\lambda\mapsto\mathcal J(g_\lambda)\). The expression for
\(\mathcal J'\) is the derivative of \(g\mapsto y^ng(gg_y)_y\).

(ii) We have \(\beta_\lambda=-D\log F_\lambda\) and
\(DF_u=-\beta_uF_u\), \(DF_v=-\beta_vF_v\). Hence
\[
\beta_\lambda
=
\frac{\lambda\beta_uF_u+(1-\lambda)\beta_vF_v}{F_\lambda}
=
w_\lambda\beta_u+(1-w_\lambda)\beta_v .
\]

(iii) With \(A=F_v\) and \(B=F_u\), for \(A\neq B\),
\[
\int_0^1\frac{d\lambda}{(A+\lambda(B-A))^4}
=\frac{A^{-3}-B^{-3}}{3(B-A)}
=\frac{A^2+AB+B^2}{3A^3B^3},
\]
and both sides equal \(A^{-4}\) for \(A=B\). This is the claim in terms
of \(g_u=1/B\) and \(g_v=1/A\).
\end{proof}

For a smooth positive function \(g\) of \(y\) with \(\beta=D\log g\) let
\[
\mathcal B_gf:=D^2f+(6\beta-1)Df+\bigl(11\beta^2-4\beta+4D\beta\bigr)f .
\]
Then
\begin{equation}\label{eq:J-lin}
\mathcal J'(g)\bigl[-g^2f\bigr]=-y^{n-2}g^4\,\mathcal B_gf .
\end{equation}
Indeed, \(gg_y=\frac12y^{-1}D(g^2)\) and
\((gg_y)_y=\frac12y^{-2}(D^2-D)(g^2)\), so that
\(\mathcal J(g)=\frac12y^{n-2}g\,(D^2-D)(g^2)\) and
\[
\mathcal J'(g)[\varphi]
=\frac12y^{n-2}\Bigl[\varphi\,(D^2-D)(g^2)+2g\,(D^2-D)(g\varphi)\Bigr].
\]
Since \(D(g^k)=k\beta g^k\) and \(D^2(g^k)=(k^2\beta^2+kD\beta)g^k\),
\((D^2-D)(g^2)=(4\beta^2+2D\beta-2\beta)g^2\), and, since
\(D(g^3f)=g^3(D+3\beta)f\),
\((D^2-D)(g^3f)=g^3\bigl[D^2f+(6\beta-1)Df+(9\beta^2+3D\beta-3\beta)f\bigr]\).
With \(\varphi=-g^2f\) this gives \eqref{eq:J-lin}. By
Lemma~\ref{lem:harmonic}(i) and \eqref{eq:J-lin}, the difference
\(\Delta\mathcal J:=\mathcal J(g_u)-\mathcal J(g_v)\) is given by
\eqref{eq:DeltaJ-intro}: by \eqref{eq:differences},
\(\Delta F=y^{-2}D\Delta U\), and since \(D(y^{-2}f)=y^{-2}(D-2)f\) for
every \(f\), \(\mathcal B_g(y^{-2}D\Delta U)=y^{-2}\widetilde{\mathcal B}D\Delta U\),
with the operator \(\widetilde{\mathcal B}\) of \eqref{eq:Btilde}. If
Lemma~\ref{lem:mass-under} applies to \(u\) and to \(v\) on an interval
\([t_1,t_2]\subset(0,T]\), then
\begin{equation}\label{eq:U-evolution}
\partial_t\Delta U=(D-1)\Delta\mathcal J
\qquad\text{on }[t_1,t_2]\times(0,y_0).
\end{equation}

We use the norm \(\E_{U,j}\), the weights \(\mu_\lambda\), the vector
\(\mathbf Y_j\) and the dissipation \(\D_{U,j}\) of
\eqref{eq:EU-intro}, \eqref{eq:mu-lambda} and \eqref{eq:DU}, and the
squared \(H^1\) norm of the difference at the heights of the cut-off
\(\chi_L\),
\begin{equation}\label{eq:HU}
\mathcal H_{U,j}:=\int_{y_0/4}^{y_0/2}
\bigl(|\Delta U_j|^2+|\Delta F_j|^2\bigr)\,dy .
\end{equation}

\begin{lemma}[Behaviour at the contact point]
\label{lem:window-U}
Let \(t\in(0,T]\), fix a contact zone \(j\) with the weight exponent \(m\), and let
\(\beta_-\le\beta_+<1\) be such that \(\beta_-\le\beta\le\beta_+\) on
the \(j\)-th contact zones of \(u(\cdot,t)\) and of \(v(\cdot,t)\). Write
\(\mathbf Y=\mathbf Y_j\) and
\[
\kappa:=m+n+1+3\beta_--\beta_+ .
\]
Then for \(0<y<y_0\)
\[
|\mathbf Y|\le Cy^2(F_u+F_v),
\qquad
y^m|\Delta U|^2\le Cy^{m+4-2\beta_+},
\qquad
\int_0^1\mu_\lambda\,d\lambda\,|\mathbf Y|^2\le Cy^{\kappa}.
\]
If moreover \(\beta_-\le0\le\beta_+\), \(\gamma_b>0\) with \(\gamma_b\)
as in Lemma~\ref{lem:small-band}, \(0<\gamma<\gamma_b\),
\(Q:=Q^u_j(t)+Q^v_j(t)<\infty\) and \(g_{u,j}(t,0+)=g_{v,j}(t,0+)\), then
\[
\int_0^1\mu_\lambda\,d\lambda\,|\mathbf Y|^2\le C(1+Q)\,y^{\kappa+2\gamma},
\qquad 0<y<y_0 .
\]
The constants depend only on \(n\), \(m\), \(\beta_\pm\), \(\gamma\),
\(b\), \(b'\), \(y_0\), \(H_0\) and \(|\mathbb T|\).
\end{lemma}

\begin{proof}
We have \(D\Delta U=y^2\Delta F\) and
\(D^2\Delta U=y^2(2\Delta F+D\Delta F)\), with
\(D\Delta F=-\beta_uF_u+\beta_vF_v\). By Lemma~\ref{lem:profile},
\(F(t,y')\le(y/y')^{\beta_+}F(t,y)\) for \(y'\le y\), for both solutions,
hence
\[
|\Delta U(y)|\le\int_0^yy'\bigl(F_u+F_v\bigr)(y')\,dy'
\le\frac{y^2}{2-\beta_+}\bigl(F_u+F_v\bigr)(y).
\]
This gives the first bound, and \(F_u+F_v\le Cy^{-\beta_+}\), by
Lemma~\ref{lem:profile}, gives the second one. By
Lemma~\ref{lem:harmonic}(iii), with \(g_{\max}:=\max\{g_u,g_v\}\) and
\(g_{\min}:=\min\{g_u,g_v\}\),
\[
\int_0^1g_\lambda^4\,d\lambda\,(F_u+F_v)^2
=\frac{(g_u+g_v)^2(g_u^2+g_ug_v+g_v^2)}{3g_ug_v}
\le\frac{4g_{\max}^3}{g_{\min}}\le Cy^{3\beta_--\beta_+},
\]
by Lemma~\ref{lem:profile}. Since \(\mu_\lambda=y^{m+n-3}g_\lambda^4\),
this gives the third bound.

Under the additional assumptions, Lemma~\ref{lem:small-band}(c) holds
for \(u\) and for \(v\) on \((0,y_Q]\), since \(y_Q\) decreases with
\(Q\), and the two limits \(g(t,0+)\) coincide. Hence
\(|\Delta F|\le C(1+Q^{1/2})y^\gamma(F_u+F_v)\) for \(0<y\le y_Q\), and,
as above,
\(|\Delta U(y)|\le C(1+Q^{1/2})y^{2+\gamma}(F_u+F_v)(y)\). By
Lemma~\ref{lem:small-band}(b),
\(|D\Delta F|\le C(1+Q^{1/2})y^\gamma(F_u+F_v)\). Thus
\(|\mathbf Y|\le C(1+Q^{1/2})y^{2+\gamma}(F_u+F_v)\) for
\(0<y\le y_Q\). For \(y_Q<y<y_0\) the definition of \(y_Q\) gives
\((1+Q^{1/2})y^\gamma\ge\min\{(y_0/2)^\gamma,\gamma/(4C_1)\}\), and the
first bound of the lemma gives the same estimate at these levels.
\end{proof}

\subsection{Proof of the identity and the inequality at equal heights}
\label{subsec:coercive}

We now prove Lemma~\ref{lem:identity}, in a form with a cut-off \(r\)
which vanishes near the contact point. The terms which contain
derivatives of \(r\) contain neither \(D\beta\) nor \(D^3f\). This form
is what is needed to remove the cut-off at the end, under the windows
of the weight.

\begin{lemma}[The identity with a cut-off]
\label{lem:N-form}
Let \(m\in\mathbb R\), \(\mathbf k\in\mathbb R^3\), let \(g\) be a
smooth positive function on an open interval \(J\) of the variable
\(\xi=\log y\), \(\beta:=D\log g\), \(\mu:=y^{m+n-3}g^4\), let
\(\widetilde{\mathcal B}\) be the operator \eqref{eq:Btilde}, let \(f\)
be smooth on \(J\), \(\mathbf Y=(f,Df,D^2f)\), and let
\(r\in C_c^\infty(J)\). Then
\begin{equation}\label{eq:N-identity}
\begin{aligned}
\int\mu\bigl(r(D+m+2)f+Dr\,f\bigr)\,\widetilde{\mathcal B}Df\,d\xi
&=\int r\mu\,\mathbf T_m(\beta;\mathbf k)[\mathbf Y]\,d\xi\\
&\quad+\int\mu\bigl(Dr\,\mathbf P_1(\beta)[\mathbf Y]+D^2r\,\mathbf P_2(\beta)[\mathbf Y]\bigr)\,d\xi ,
\end{aligned}
\end{equation}
where \(\mathbf P_1(\beta)\) and \(\mathbf P_2(\beta)\) are quadratic
forms in \(\mathbf Y\) without the term \((D^2f)^2\), whose
coefficients are polynomials in \(\beta\) which depend only on \(n\),
\(m\) and \(\mathbf k\); moreover \(\mathbf P_2[\mathbf Y]=-fD^2f-4\beta fDf\).
\end{lemma}

If \(f\) has compact support in \(J\) and \(r=1\) on the support of
\(f\), the terms with \(Dr\) and \(D^2r\) vanish, and
\eqref{eq:N-identity} is Lemma~\ref{lem:identity}.

\begin{proof}
Let \(G:=Df+(m+2)f\), \(A:=rG+Dr\,f\), and let \(S\) and \(H\) be as in
\eqref{eq:two-ibp}. We integrate by parts, as in \eqref{eq:two-ibp}, once
the term with \(D^3f\) and once the term \(4D\beta\cdot A\,Df\); since
\(r\) has compact support in \(J\), no boundary terms appear, and
\[
\int\mu A\,\widetilde{\mathcal B}Df\,d\xi=\int\mu\bigl(AH-DA\cdot S\bigr)\,d\xi,
\qquad
DA=r\,DG+Dr\,(G+Df)+D^2r\,f .
\]
The coefficient of \(r\) in \(AH-DA\cdot S\) is \(GH-DG\cdot S\), the
coefficient of \(Dr\) is \(fH-(G+Df)S\), and the coefficient of
\(D^2r\) is \(-fS\). Let \(K[f]=k_0f^2+2k_1fDf+k_2(Df)^2\). Since
\(r\) has compact support,
\[
0=\int D\bigl(r\mu K[f]\bigr)\,d\xi
=\int r\mu\bigl(\omega K[f]+DK[f]\bigr)\,d\xi+\int Dr\,\mu K[f]\,d\xi .
\]
We add this to the right-hand side. As in Subsection~\ref{subsec:coercivity},
\(GH-DG\cdot S+\omega K[f]+DK[f]=\mathbf T_m(\beta;\mathbf k)[\mathbf Y]\),
and we obtain \eqref{eq:N-identity} with
\[
\mathbf P_1[\mathbf Y]:=fH-(G+Df)S+K[f],
\qquad
\mathbf P_2[\mathbf Y]:=-fS=-fD^2f-4\beta fDf .
\]
Both forms are at most linear in \(D^2f\).
\end{proof}

At a flat contact zone no band is available, but the form is bounded
by \(-c|\mathbf Y|^2+CY_0^2\) for every bounded local exponent, if the
free parameters are chosen suitably.

\begin{lemma}[A G\aa rding form]
\label{lem:garding}
For every \(m\in\mathbb R\) and \(B\ge1\) there are
\(\mathbf k\in\mathbb R^3\), \(c>0\) and \(C_0\), depending only on
\(n\), \(m\) and \(B\), such that
\[
\mathbf T_m(\beta;\mathbf k)[\mathbf Y]\le-c|\mathbf Y|^2+C_0Y_0^2
\qquad\text{for every }\beta\in[-B,B]\text{ and }\mathbf Y\in\mathbb R^3 .
\]
\end{lemma}

\begin{proof}
Let \(\mathbf k=(0,k_1,0)\) with \(k_1<0\). By \eqref{eq:T-matrix},
\(t_{11}=6-4(2m+n+3)\beta-5\beta^2+2k_1\),
\(t_{12}=-\frac12(6\beta+2m+n+4)\), \(t_{22}=-1\), and
\[
t_{11}Y_1^2+2t_{12}Y_1Y_2-Y_2^2
=-\bigl(Y_2-t_{12}Y_1\bigr)^2+\bigl(t_{11}+t_{12}^2\bigr)Y_1^2 .
\]
We choose \(k_1\) such that \(t_{11}+t_{12}^2\le-2\) for
\(\beta\in[-B,B]\). Since
\(Y_1^2+Y_2^2\le(1+2t_{12}^2)Y_1^2+2(Y_2-t_{12}Y_1)^2\), the right-hand
side is at most \(-c'(Y_1^2+Y_2^2)\) with
\(c':=1/(2+2\max_{[-B,B]}t_{12}^2)\). The entries \(t_{00}\),
\(t_{01}\), \(t_{02}\) are bounded on \([-B,B]\), and
\(2|t_{01}Y_0Y_1|+2|t_{02}Y_0Y_2|\le\frac{c'}2(Y_1^2+Y_2^2)+C Y_0^2\).
Hence the claim holds with \(c=c'/2\).
\end{proof}

The next lemma is the estimate for the time derivative of
\(\E_{U,j}\). It is proved with the cut-off \(r=\psi_\varepsilon\chi_L\),
which vanishes near the contact point, and the cut-off is removed at
the end: the terms on its layer near the contact point tend to zero by
the windows of the weight, and the terms on the layer of \(\chi_L\), at
fixed heights, are absorbed by the dissipation up to \(\mathcal H_{U,j}\).

\begin{lemma}[The inequality at equal heights]
\label{lem:mass-inequality}
Let \(0<t_1<t_2\le T\), fix a contact zone \(j\) with the weight exponent \(m\),
and assume that Lemma~\ref{lem:mass-under} applies to \(u\) and to \(v\)
on \([t_1,t_2]\). Let \(\beta_-\le\beta_+<1\) with
\(m+5-2\beta_+>0\) be such that \(\beta_-\le\beta\le\beta_+\) on the
\(j\)-th contact zones of \(u(\cdot,t)\) and of \(v(\cdot,t)\) for
\(t\in[t_1,t_2]\), and assume that one of the following holds:
\begin{enumerate}[label=(\alph*)]
\item \(\kappa=m+n+1+3\beta_--\beta_+>0\);
\item \(\beta_-\le0\le\beta_+\), \(m=-(n+1)-2\sigma\) with \(\sigma>0\) and
\(2\sigma+\beta_+-3\beta_-<2\gamma_b\), with \(\gamma_b\) as in
Lemma~\ref{lem:small-band}, \(g_{u,j}(t,0+)=g_{v,j}(t,0+)\) for
a.e.\ \(t\in[t_1,t_2]\), and \(C_0=0\) below.
\end{enumerate}
Let \(\mathbf k\in\mathbb R^3\), \(c>0\) and \(C_0\ge0\) be such that
\(\mathbf T_m(\beta;\mathbf k)\le-c\mathbf I+C_0\mathbf E_{00}\) for
\(\beta\in[\beta_-,\beta_+]\), where \(\mathbf E_{00}\) is the matrix
with the only nonzero entry \(1\) at the position \((0,0)\). Then
\(\E_{U,j}\) is continuous on \([t_1,t_2]\), \(\D_{U,j}\in L^1(t_1,t_2)\),
and
\[
\E_{U,j}(t_2)-\E_{U,j}(t_1)
\le\int_{t_1}^{t_2}\Bigl(-\frac c2\D_{U,j}
+C_0\int_0^1\!\!\int\chi_L\mu_\lambda|\Delta U_j|^2\,d\xi\,d\lambda
+C\mathcal H_{U,j}\Bigr)\,dt ,
\]
with \(\mathcal H_{U,j}\) as in \eqref{eq:HU}, where \(C\) does not
depend on \(t_1\), \(t_2\).
\end{lemma}

\begin{proof}
Write \(f=\Delta U_j\) and \(\mathbf Y=\mathbf Y_j\).

\emph{Step 1: continuity.} For every \(y\in(0,y_0)\) the function
\(t\mapsto f(t,y)=\int_0^yy'\Delta F(t,y')\,dy'\) is continuous on
\([t_1,t_2]\), by Lemma~\ref{lem:level-equation} and dominated
convergence, since \(|\Delta F|\le C(F_u+F_v)\le Cy'^{-\beta_+}\). By
Lemma~\ref{lem:window-U}, \(y^m|f|^2\le Cy^{m+4-2\beta_+}\), which is
integrable on \((0,y_0)\), and dominated convergence gives the
continuity of \(\E_{U,j}\).

\emph{Step 2: the identity with a cut-off.} Let \(0<\varepsilon<y_0/4\),
\(\psi_\varepsilon(y):=1-\psi(y/\varepsilon)\) with \(\psi\) as in the
definition of \(\chi_L\), and \(r:=\psi_\varepsilon\chi_L\), as a
function of \(\xi\); then \(r\) has compact support in
\((\log(\varepsilon/2),\log(y_0/2))\), \(Dr=D\psi_\varepsilon\) on
\([\varepsilon/2,\varepsilon]\), \(Dr=D\chi_L\) on \([y_0/4,y_0/2]\), and
\(Dr=0\) elsewhere, and the same holds for \(D^2r\). Moreover
\(|D^a\psi_\varepsilon|\le C\) for \(a\le2\), with \(C\) independent of
\(\varepsilon\). Let \(\E^\varepsilon(t):=\frac12\int r\,y^m|f|^2\,dy\).
By \eqref{eq:U-evolution}, \(f\) is continuously differentiable in \(t\)
with derivative \((D-1)\Delta\mathcal J\), which is continuous in
\((t,y)\), and since \(dy=y\,d\xi\),
\[
\begin{aligned}
\frac{d\E^\varepsilon}{dt}
&=\int ry^{m+1}f\,(D-1)\Delta\mathcal J\,d\xi
=-\int(D+1)\bigl(ry^{m+1}f\bigr)\,\Delta\mathcal J\,d\xi\\
&=\int_0^1\!\!\int\mu_\lambda\bigl(r(D+m+2)f+Dr\,f\bigr)\widetilde{\mathcal B}_\lambda Df\,d\xi\,d\lambda ,
\end{aligned}
\]
by \eqref{eq:DeltaJ-intro}. By Lemma~\ref{lem:harmonic}(ii),
\(\beta_-\le\beta_\lambda\le\beta_+\). Lemma~\ref{lem:N-form} with
\(g=g_\lambda\) gives
\[
\frac{d\E^\varepsilon}{dt}
=\int_0^1\!\!\int r\mu_\lambda\,\mathbf T_m(\beta_\lambda;\mathbf k)[\mathbf Y]
+L^\varepsilon+L^\chi ,
\]
where \(L^\varepsilon\) and \(L^\chi\) are the contributions of the last
integral in \eqref{eq:N-identity} from \([\varepsilon/2,\varepsilon]\)
and from \([y_0/4,y_0/2]\).

\emph{Step 3: the layer of \(\chi_L\).} On \([y_0/4,y_0/2]\) we have
\(r=\chi_L=\psi_L^2\), the weights \(\mu_\lambda\) are bounded above and
below, \(|\omega|\le C\), and the coefficients of \(\mathbf P_a\) are
bounded. Since \(Df=y^2\Delta F_j\), the \(L^2\) norms of \(f\) and
\(Df\) on this range of \(\xi\) are bounded by
\(C\mathcal H_{U,j}^{1/2}\). We have \(D\chi_L=2\psi_LD\psi_L\) and
\(D^2\chi_L=2\psi_LD^2\psi_L+2(D\psi_L)^2\). The terms of \(L^\chi\)
without \(D^2f\) are bounded by \(C\mathcal H_{U,j}\). Every term with
\(D^2f\) which contains the factor \(\psi_L\) is bounded, for every
\(\delta>0\), by
\[
C\int_0^1\!\!\int\psi_L\mu_\lambda\bigl(|f|+|Df|\bigr)|D^2f|
\le\delta\int_0^1\!\!\int\chi_L\mu_\lambda|D^2f|^2+C_\delta\mathcal H_{U,j}.
\]
The only remaining term is \(-2\int_0^1\int(D\psi_L)^2\mu_\lambda fD^2f\),
from \(\mathbf P_2\), and an integration by parts gives
\[
-2\int(D\psi_L)^2\mu_\lambda fD^2f
=2\int\Bigl(D\bigl((D\psi_L)^2\bigr)f+(D\psi_L)^2\omega f+(D\psi_L)^2Df\Bigr)\mu_\lambda Df ,
\]
which is bounded by \(C\mathcal H_{U,j}\). Hence, with
\(\delta=c/2\),
\(|L^\chi|\le\frac c2\int_0^1\int r\mu_\lambda|\mathbf Y|^2+C\mathcal H_{U,j}\).

\emph{Step 4: the layer at the contact point.} Since
\(\beta_-\le\beta_\lambda\le\beta_+\), the coefficients of
\(\mathbf P_a(\beta_\lambda)\) are bounded, and
\(|L^\varepsilon|\le
C\int_0^1\int_{\log(\varepsilon/2)}^{\log\varepsilon}\mu_\lambda|\mathbf Y|^2\,d\xi\,d\lambda=:C\ell_\varepsilon(t)\).
In case (a), Lemma~\ref{lem:window-U} gives
\(\ell_\varepsilon\le C\varepsilon^{\kappa}\), uniformly in \(t\). In
case (b), we fix \(\gamma\in(0,\gamma_b)\) with
\(2\sigma+\beta_+-3\beta_-<2\gamma\), so that \(\kappa=-2\sigma+3\beta_--\beta_+\)
satisfies \(\kappa+2\gamma>0\). By the all-level estimate in
Lemma~\ref{lem:window-U},
\[
\int_{t_1}^{t_2}\ell_\varepsilon(t)\,dt
\le C\varepsilon^{\kappa+2\gamma}
\int_{t_1}^{t_2}(1+Q^u_j+Q^v_j)\,dt\longrightarrow0 .
\]

\emph{Step 5: the limit.} By assumption,
\(r\mu_\lambda\mathbf T_m(\beta_\lambda;\mathbf k)[\mathbf Y]\le-cr\mu_\lambda|\mathbf Y|^2+C_0r\mu_\lambda f^2\).
Integrating Step~2 over \([t_1,t_2]\), using Step~3 and \(0\le r\le\chi_L\),
we obtain
\[
\E^\varepsilon(t_2)-\E^\varepsilon(t_1)
+\frac c2\int_{t_1}^{t_2}\!\!\int_0^1\!\!\int r\mu_\lambda|\mathbf Y|^2
\le\int_{t_1}^{t_2}\Bigl(C_0\int_0^1\!\!\int\chi_L\mu_\lambda f^2+C\mathcal H_{U,j}+C\ell_\varepsilon\Bigr)\,dt .
\]
The right-hand side is finite: in case (a),
\(\int_0^1\mu_\lambda\,d\lambda\,f^2\le Cy^{\kappa}\) by
Lemma~\ref{lem:window-U}, which is integrable in \(\xi\) on
\(\operatorname{supp}\chi_L\), uniformly in \(t\); in case (b),
\(C_0=0\); moreover \(\mathcal H_{U,j}\) is bounded. Let
\(\varepsilon\to0\). Then \(\E^\varepsilon(t)\to\E_{U,j}(t)\) for every
\(t\) by dominated convergence, and the integral of \(\ell_\varepsilon\)
tends to zero by Step~4. Since \(r\to\chi_L\) pointwise and the
integrand on the left-hand side is nonnegative, Fatou's lemma bounds
the integral of \(\D_{U,j}\) over \([t_1,t_2]\) by the lower limit of
the integrals with \(r\). This gives \(\D_{U,j}\in L^1(t_1,t_2)\) and the
inequality of the lemma.
\end{proof}

On an admissible band, Lemma~\ref{lem:two-ends} gives the assumption
with \(C_0=0\). At a flat contact zone we use case (a) with the weight exponent
\(m_*=3(1+b')\), the band \([-b',b]\), for which
\(\kappa=4+n-b>0\) and \(m_*+5-2b>0\), and Lemma~\ref{lem:garding} with
\(B=\max\{1,b'\}\); then the term with \(C_0\) is bounded by
\(\E_{U,j}\) and \(\Lambda\), since
\[
\int_0^1\mu_\lambda\,d\lambda\le y^{m+1}y^{n-4}\max\{g_u^4,g_v^4\}
\le\bigl(\Lambda^u_j(t)+\Lambda^v_j(t)\bigr)y^{m+1},
\]
and hence
\[
\int_0^1\!\!\int\chi_L\mu_\lambda|\Delta U_j|^2\,d\xi\,d\lambda
\le2\bigl(\Lambda^u_j+\Lambda^v_j\bigr)\E_{U,j} .
\]

\section{Matching the two estimates}
\label{sec:matching}

In this section \(u\) and \(v\) are as in Section~\ref{sec:contact}, and
we use the notation of Sections~\ref{sec:bulk} and \ref{sec:contact}. At
the heights between \(y_1/8\) and \(3y_0/4\) both solutions are bounded
away from zero, and the differences at equal points and at equal heights
are comparable there. This gives the bounds for the transition term
\(\mathcal H_{\mathcal T}\) of Section~\ref{sec:bulk} and for the term
\(\mathcal H_{U,j}\) of Section~\ref{sec:contact}.

\begin{lemma}[Comparison at fixed levels]
\label{lem:comparison}
Let \(t>0\) with \(\eta(t)\le\eta_0\), let the contact zones of \(u\) and
\(v\) be labelled as in Lemma~\ref{lem:labelling}, let
\(y_1/8\le y\le3y_0/4\) and \(x=X_v(t,y)\), so that \(y=v(x,t)\). Then
\[
C^{-1}|\Delta X(y)|\le|W(x)|\le C|\Delta X(y)|,
\]
\[
|\Delta F(y)|\le C\bigl(|W_x(x)|+|W(x)|\bigr),
\qquad
|W_x(x)|\le C\bigl(|\Delta F(y)|+|\Delta X(y)|\bigr).
\]
\end{lemma}

\begin{proof}
We have
\[
W(x)=u\bigl(X_v(y)\bigr)-u\bigl(X_u(y)\bigr)=-u_x(x')\,\Delta X(y)
\]
for some \(x'\) between \(X_u(y)\) and \(X_v(y)\). By
Lemma~\ref{lem:labelling}, \(x'\) lies in the contact zone of \(u\) at a
level in \([y-\eta,y+\eta]\subset[y_1/16,7y_0/8]\). By
Lemma~\ref{lem:profile}, \(c\le u_x(x')\le C\). This gives the first two
inequalities. Next,
\[
g_u(y)-g_v(y)=W_x(x)+\bigl[u_x(X_u(y))-u_x(X_v(y))\bigr],
\]
and the bracket is bounded by \(C|\Delta X(y)|\), since
\(|u_{xx}|=|\beta|u_x^2/u\) is bounded at the levels in
\([y_1/16,7y_0/8]\) by Lemma~\ref{lem:profile}. Since
\(\Delta F=-(g_u-g_v)/(g_ug_v)\) and \(c\le g_u,g_v\le C\) at this level,
the bounds for \(\Delta F\) and \(W_x\) follow.
\end{proof}

\begin{lemma}[The transition term]
\label{lem:gamma}
For a.e.\ \(t\) with \(\eta(t)\le\eta_0\) and every \(0<\nu\le1\),
\[
\mathcal H_{\mathcal T}\le C\E_E+C\sum_j\bigl(\nu\D_{U,j}+\nu^{-1}\E_{U,j}\bigr),
\]
with \(\mathcal H_{\mathcal T}\) as in \eqref{eq:HT} and a constant independent of
\(t\) and \(\nu\).
\end{lemma}

\begin{proof}
Let \(x\in\mathcal T(t)\) and
\(y=v(x)\in(y_1,2y_1+\eta_0)\). By Lemma~\ref{lem:comparison},
\[
|W(x)|^2+|W_x(x)|^2\le C\bigl(|\Delta X(y)|^2+|\Delta F(y)|^2\bigr).
\]
Since \(dx=F_v\,dy\) and \(F_v\le C\) at these levels,
\[
\mathcal H_{\mathcal T}\le C\int_{y_1}^{3y_1}\bigl(|\Delta X|^2+|\Delta F|^2\bigr)dy .
\]
For \(y_1\le y\le3y_1\le y_*\le4y_1\),
\[
|\Delta X(y)|\le|\Delta X(y_*)|+\int_{y_1}^{4y_1}|\Delta F|\,dy',
\]
and averaging in \(y_*\in[3y_1,4y_1]\) gives
\[
|\Delta X(y)|^2
\le
\frac2{y_1}\int_{3y_1}^{4y_1}|\Delta X|^2dy_*
+8y_1\int_{y_1}^{4y_1}|\Delta F|^2dy' .
\]
For \(y_*\in[3y_1,4y_1]\) and \(x_*=X_v(y_*)\) one has
\(v(x_*)=y_*\ge2y_1\) and \(u(x_*)\ge y_*-\eta_0\ge2y_1\), so
\(\chi_E(x_*)=1\). By Lemma~\ref{lem:comparison},
\(|\Delta X(y_*)|\le C|W(x_*)|\), and since
\(dy_*=v_x\,dx_*\) with \(v_x\le C\),
\[
\int_{3y_1}^{4y_1}|\Delta X|^2dy_*\le C\int\chi_EW^2dx=C\E_E .
\]
Finally, \(4y_1\le y_0/4\). Fix \(j\), let \(f:=\Delta U_j\) and let
\(I:=[\log(y_1/2),\log(4y_1)]\), so that \(2\le|I|\le4\). Since
\(\Delta F=y^{-2}D\Delta U\), the interpolation inequality
\(\|Df\|^2_{L^2(I)}\le\nu\|D^2f\|^2_{L^2(I)}+C\nu^{-1}\|f\|^2_{L^2(I)}\),
\(0<\nu\le1\), on an interval of length between \(2\) and \(4\)
\cite{Nirenberg1959} gives
\[
\int_{y_1}^{4y_1}|\Delta F_j|^2\,dy\le C\|Df\|^2_{L^2(I)}
\le C\nu\|D^2f\|^2_{L^2(I)}+C\nu^{-1}\|f\|^2_{L^2(I)} .
\]
On \(I\) we have \(\chi_L=1\), and \(\mu_\lambda=y^{m_j+n-3}g_\lambda^4\ge c\)
and \(y^{m_j+1}\ge c\) by Lemma~\ref{lem:profile}; hence
\(\|D^2f\|^2_{L^2(I)}\le C\D_{U,j}\) and
\(\|f\|^2_{L^2(I)}\le C\E_{U,j}\). Summing over the contact zones gives
the claim.
\end{proof}

\begin{lemma}[Coupling terms]
\label{lem:AL}
For a.e.\ \(t\) with \(\eta(t)\le\eta_0\) and every contact zone \(j\),
\[
\int_{y_0/4}^{y_0/2}|\Delta F_j|^2\,dy\le C\bigl(\E_E+\mathcal W_1\bigr),
\qquad
\mathcal H_{U,j}\le C\bigl(\E_{U,j}+\E_E+\mathcal W_1\bigr).
\]
\end{lemma}

\begin{proof}
Let \(y\in[3y_1,y_0/2]\) and \(x=X_v(t,y)\). Then \(v(x)\ge3y_1\) and
\(u(x)\ge3y_1-\eta_0\ge2y_1\), so \(\chi_E(x)=1\), and
Lemma~\ref{lem:comparison} gives
\(|\Delta F_j(y)|\le C(|W(x)|+|W_x(x)|)\). Since \(dy=v_x\,dx\) with
\(v_x\le C\),
\[
\int_{3y_1}^{y_0/2}|\Delta F_j|^2\,dy\le C\bigl(\E_E+\mathcal W_1\bigr).
\]
This gives the first claim. It remains to estimate \(\Delta U_j\) on
\([y_0/4,y_0/2]\). For
\(y\in[y_0/4,y_0/2]\) and \(y'\in[3y_1,4y_1]\),
\[
\Delta U_j(y)=\Delta U_j(y')+\int_{y'}^yy''\,\Delta F_j(y'')\,dy'' ,
\]
hence
\(|\Delta U_j(y)|^2\le2|\Delta U_j(y')|^2+y_0^3\int_{3y_1}^{y_0/2}|\Delta F_j|^2\),
and averaging in \(y'\) gives
\[
|\Delta U_j(y)|^2
\le
\frac2{y_1}\int_{3y_1}^{4y_1}|\Delta U_j|^2\,dy'
+y_0^3\int_{3y_1}^{y_0/2}|\Delta F_j|^2\,dy' .
\]
Since \(4y_1\le y_0/4\), one has \(\chi_L=1\) and \(y^{m_j}\ge c\) on
\([3y_1,4y_1]\), so the first integral is bounded by \(C\E_{U,j}\), and
the second one is bounded by \(C(\E_E+\mathcal W_1)\).
\end{proof}

\section{Proof of Theorem~\ref{thm:main}}
\label{sec:proof}

In this section we combine the estimates of
Sections~\ref{sec:bulk}, \ref{sec:contact} and \ref{sec:matching} for the
functional \(\Phi\) of \eqref{eq:Phi}, following the strategy of
Section~\ref{sec:strategy}. Let \(u,v\in\mathcal C\) have the same
initial value \(u_0\) and the same data.

\emph{Step 1: continuity.} By Definition~\ref{def:weak}(a), \(u\) and
\(v\) are uniformly continuous on \(\mathbb T\times[0,T]\). Hence
\(\eta(t)=\|u(t)-v(t)\|_{L^\infty}\) is continuous on \([0,T]\).

\emph{Step 2: the first time of separation and the contact zones.}
Let \(T_*\) be the time \eqref{eq:Tstar}, so that
\(u=v\) on \(\mathbb T\times[0,T_*]\) by continuity, and let
\(u_*:=u(\cdot,T_*)\). We assume that \(T_*<T\) and show that \(u=v\) on
\(\mathbb T\times[0,T_*+\tau]\) for some \(\tau>0\), which contradicts
the definition of \(T_*\). If
\(N=0\), then \(\Omega_0(t)=\emptyset\) for every \(t\), so that
\(u(\cdot,t)\) is either identically zero or at least \(y_0\), since it
is continuous on \(\mathbb T\); by the conservation of mass,
\(u\equiv v\equiv0\) if \(u_0\equiv0\), and otherwise \(u,v\ge y_0\);
then, with \(\hat y:=y_0\), \(y_1:=\hat y/16\) and \(\eta_0:=y_1/16\),
the transition layer is empty, \(\mathcal H_{\mathcal T}=0\), and Steps~3--5 below apply
with \(\Phi=\E_E\). Let \(N\ge1\). The contact zones of \(u\) and \(v\)
are labelled as in (C1), starting from the same contact zones of
\(u_0\). Since \(u=v\) on \([0,T_*]\) and the labelling of
Lemma~\ref{lem:zones-time} is determined by the continuity of the
endpoints, \(I_j^u(t)=I_j^v(t)\) for \(t\le T_*\). By continuity, as
after Definition~\ref{def:band}, the bounds for \(\beta\) in (C2) hold
for every \(t\) of the intervals \((t_0,t_0+\tau]\).

(a) \emph{Flat and not flat contact zones.} Fix a contact zone \(j\).
We call it flat if \(I_j(T_*)\) is flat for \(u_*\); by (C2) this is the
case for every contact zone without data. For a flat contact
zone, Lemma~\ref{lem:flat-persistence}, applied to \(u\) and to \(v\) at
the time \(s=T_*\), gives \(\tau_j>0\) such that \(\Lambda^u_j\) and
\(\Lambda^v_j\) are bounded on \((T_*,T_*+\tau_j]\); we set
\(y_{*,j}:=y_0\). For a contact zone which is not flat, condition (C2) with \(t_0=T_*\),
applied to \(u\) and to \(v\), gives \(\tau_u,y_u\) and
\(\tau_v,y_v\), and with \(\tau_j:=\min\{\tau_u,\tau_v\}\) and
\(y_{*,j}:=\min\{y_u,y_v\}\) both solutions satisfy
\[
\underline\beta_j\le\beta\le\overline\beta_j
\qquad\text{on }I_j^{y_{*,j}}(t),\quad t\in(T_*,T_*+\tau_j].
\]
Whether the zone is flat is the same for \(u\) and \(v\), since it is
decided by the common profile \(u_*\).

(b) \emph{Levels and weights.} Let
\[
\hat y:=\min\{y_{*,1},\dots,y_{*,N}\},
\qquad
y_1:=\frac{\hat y}{16},
\qquad
\eta_0:=\frac{y_1}{16},
\]
and let \(\tau_2\) be the minimum of \(\tau_j\) over the contact zones.
We use the results of Sections~\ref{sec:single}--\ref{sec:matching} for
the level \(\hat y\) in place of \(y_0\). The contact zones of
\(u(\cdot,t)\) for this level are the sets \(I_j^{\hat y}(t)\), with the
same contact points and the same labelling, and the same holds for
\(v\). A contact zone which is not flat is given its weight exponent \(m_j\) of
the data and the band \([\beta_{-,j},\beta_{+,j}]:=[\underline\beta_j,\overline\beta_j]\);
on \(I_j^{\hat y}(t)\), \(t\in(T_*,T_*+\tau_2]\), the local exponents of
both solutions lie in this band, which is admissible for \(m_j\) by (U2),
respectively (A2). A flat contact zone is given the weight exponent
\(m_j:=m_*=3(1+b')\) and the band
\([\beta_{-,j},\beta_{+,j}]:=[-b',b]\).

(c) \emph{The flux.} Let \([t_1,t_2]\subset(T_*,T_*+\tau_2]\). We show
that one of the cases of Lemma~\ref{lem:mass} holds for \(u\) and for
\(v\) on \([t_1,t_2]\), on every contact zone for the level \(\hat y\).
For a flat contact zone, case (c) applies, since \(\Lambda^u_j\) and
\(\Lambda^v_j\) are bounded on \([t_1,t_2]\) (see the paragraph after
Lemma~\ref{lem:mass}). Let the zone have data of type \(U\) and be not
flat. If \(\underline\beta_j>(2-n)/3\), case (a) applies with
\(\beta_*=\underline\beta_j\). If \(\underline\beta_j\ge1-n\), case (c)
applies, by the second situation after Lemma~\ref{lem:mass} with
\(\beta_*=\underline\beta_j\). Otherwise \(\underline\beta_j\le(2-n)/3\)
and \(\underline\beta_j<1-n\), so that \(a_j(t)\) is not a touchdown
point by (C3), and case (b) applies. Let the zone have data of type
\(A\). If \(n<1\), case (b) applies by (C3). If \(n\ge1\), case (c)
applies by the third situation after Lemma~\ref{lem:mass}: by (A1) we
may fix \(\gamma\in(0,\gamma_j)\) with
\(2\sigma_j+\overline\beta_j-3\underline\beta_j<2\gamma\), so that
\(-\underline\beta_j<2\gamma\). Hence Lemma~\ref{lem:mass-under}
applies to \(u\) and to \(v\) on \([t_1,t_2]\).

(d) \emph{The labelling.} By Step~1 there is
\(\tau\in(0,\min\{\tau_2,T-T_*\}]\) such that \(\eta(t)\le\eta_0\) on
\([T_*,T_*+\tau]\) and
\[
X_{v,j}(t,\hat y/2)\in I_j^u(t)
\qquad\text{for every }j\text{ and }t\in[T_*,T_*+\tau],
\]
where \(I_j^u(t)\) are the contact zones for the level \(\hat y\).
Indeed, the endpoints of \(I_j^u(t)\) are continuous in \(t\) by
Lemma~\ref{lem:zones-time}, and \(X_{v,j}(t,\hat y/2)\) is continuous in
\(t\in[T_*,T]\), by Lemma~\ref{lem:level-equation} for \(t>0\) and by
Lemma~\ref{lem:zones-time} at \(t=0\); at \(t=T_*\) it lies in
\(I_j^v(T_*)=I_j^u(T_*)\). In the proof of
Lemma~\ref{lem:labelling}, the set \(S_j\) contains
\(X_{v,j}(t,\hat y/2)\). Hence the labelling of
Lemma~\ref{lem:labelling} is the labelling of (C1) for every
\(t\in[T_*,T_*+\tau]\).

\emph{Step 3: the integral inequality.} We use the functional \(\Phi\)
of \eqref{eq:Phi}, where \(\E_{U,j}\) in \eqref{eq:EU-intro} is defined
with the weight exponent \(m_j\) of Step~2(b), and we set
\[
a_P(t):=\sum_{j\ \mathrm{flat}}\bigl(\Lambda^u_j(t)+\Lambda^v_j(t)\bigr),
\]
where the sum is over the contact zones which are flat at \(T_*\);
\(\Theta\) is the function of
Lemma~\ref{lem:interior}. Then \(\Theta\in L^2(0,T)\) by
Lemma~\ref{lem:interior}, \(\Theta\ge1\), and \(a_P\) is bounded on
\((T_*,T_*+\tau]\). Let \(T_*<t_1<t_2\le T_*+\tau\).

\emph{(3a) The bulk.} By Lemmas~\ref{lem:localized}, \ref{lem:bulk} and
\ref{lem:transition}, for a.e.\ \(t\in(t_1,t_2)\),
\[
\frac{d\E_E}{dt}\le-\frac12\D_E+C\Theta^2\E_E+C\Theta\,\mathcal H_{\mathcal T},
\qquad
\mathcal W_1\le(2\E_E)^{1/2}\mathcal W_2^{1/2}+C\mathcal H_{\mathcal T},
\qquad
\mathcal W_2\le C_1\D_E .
\]

\emph{(3b) The transition layer.} By Lemma~\ref{lem:gamma}, for a.e.\
\(t\) and every \(0<\nu\le1\),
\(\mathcal H_{\mathcal T}\le C_3\E_E+C_3\sum_j(\nu\D_{U,j}+\nu^{-1}\E_{U,j})\).

\emph{(3c) The contact zones.} For every \(j\),
Lemma~\ref{lem:mass-inequality} applies on \([t_1,t_2]\) by Step~2(b),
(c). For a contact zone with data of type \(U\) which is not flat we use case (a)
with \(\kappa>0\) by (U1), and \(C_0=0\) by (U2) and
Lemma~\ref{lem:two-ends}; for a contact zone with data of type \(A\)
case (b) by (A1), (C3) and Lemma~\ref{lem:two-ends}, where
\(m_j+5-2\overline\beta_j>0\) was shown after
Definition~\ref{def:types};
for a flat contact zone case (a) with \(m_j=m_*\) and \([-b',b]\), and
Lemma~\ref{lem:garding} with \(B=\max\{1,b'\}\), as in the paragraph after
Lemma~\ref{lem:mass-inequality}. Let \(c_*>0\) be the smallest of the
numbers \(c/2\) of these lemmas, and let \(\D_U\) be as in
\eqref{eq:DU}. By the
paragraph after Lemma~\ref{lem:mass-inequality},
\[
\E_U(t_2)-\E_U(t_1)\le\int_{t_1}^{t_2}\Bigl(-c_*\D_U+C\,a_P\,\E_U
+C\sum_j\mathcal H_{U,j}\Bigr)\,dt ,
\]
and by Lemma~\ref{lem:AL},
\(\mathcal H_{U,j}\le C(\E_{U,j}+\E_E+\mathcal W_1)\).

\emph{(3d) The assembly.} By (3a), for \(\nu_0>0\),
\[
C\mathcal W_1
\le C(2\E_E)^{1/2}\mathcal W_2^{1/2}+C\mathcal H_{\mathcal T}
\le\nu_0C_1\D_E+C_{\nu_0}\E_E+C\mathcal H_{\mathcal T} .
\]
We fix \(\nu_0\) with \(\nu_0C_1\le1/4\). Then the terms at
\(\mathcal H_{\mathcal T}\) in (3a) and (3c) add up to at most
\(C_2\Theta\mathcal H_{\mathcal T}\), since \(\Theta\ge1\). By (3b) with
\(\nu:=\min\{1,c_*/(2C_2C_3\Theta)\}\),
\[
C_2\Theta\,\mathcal H_{\mathcal T}\le C_2C_3\Theta\,\E_E+\frac{c_*}2\D_U+C_2C_3\Theta\,\nu^{-1}\E_U ,
\]
and \(\Theta\nu^{-1}\le C\Theta^2\). Integrating (3a) over
\([t_1,t_2]\), adding (3c) and using these bounds pointwise in \(t\)
under the integral, we obtain
\[
\Phi(t_2)-\Phi(t_1)
+\int_{t_1}^{t_2}\Bigl(\frac14\D_E+\frac{c_*}2\D_U\Bigr)dt
\le C\int_{t_1}^{t_2}\bigl(\Theta^2+a_P\bigr)\Phi\,dt ,
\]
with \(\Theta^2+a_P\in L^1(T_*,T_*+\tau)\).

\emph{Step 4: Gr\"onwall.} The function \(\Phi\) is continuous on
\((T_*,T_*+\tau]\): \(\E_E\) is continuously differentiable on \((0,T]\)
by Lemma~\ref{lem:localized}, and \(\E_{U,j}\) is continuous by
Lemma~\ref{lem:mass-inequality}. We show that \(\Phi(t)\to0\) as
\(t\downarrow T_*\). First,
\(\E_E(t)\le\frac12\|u(t)-v(t)\|_{L^2}^2\to0\). Next, by
\eqref{eq:M-mass} and \(U=yX-M\), \(M=\int_0^yX\,dy'\),
\[
\Delta U_j(t,y)=y\,\Delta X_j(t,y)-\int_0^y\Delta X_j(t,y')\,dy' .
\]
For every \(y\in(0,\hat y)\), \(X_{u,j}(t,y)\) and \(X_{v,j}(t,y)\) tend
to the same limit as \(t\downarrow T_*\): by
Lemma~\ref{lem:level-equation} if \(T_*>0\), since \(u=v\) at \(T_*\),
and by Lemma~\ref{lem:zones-time} if \(T_*=0\). Since \(X\) is
bounded, dominated convergence gives \(\Delta U_j(t,y)\to0\) for every
\(y\). Moreover \(y^{m_j}|\Delta U_j|^2\le Cy^{m_j+4-2\beta_{+,j}}\) on
\((T_*,T_*+\tau]\) by Lemma~\ref{lem:window-U}, which is integrable on
\((0,\hat y)\), since \(m_j+5-2\beta_{+,j}>0\) in all three cases of
Step~3(3c); dominated convergence gives \(\E_{U,j}(t)\to0\).

Let \(t_1\in(T_*,T_*+\tau)\). By Step~3 and Gr\"onwall's inequality in
integral form for the continuous function \(\Phi\),
\[
\Phi(t)\le\Phi(t_1)\exp\Bigl(C\int_{t_1}^t\bigl(\Theta^2+a_P\bigr)\,ds\Bigr),
\qquad t_1\le t\le T_*+\tau .
\]
Letting \(t_1\downarrow T_*\), we obtain \(\Phi\equiv0\) on
\((T_*,T_*+\tau]\).

\emph{Step 5: conclusion.} Let \(t\in(T_*,T_*+\tau]\). Since
\(\E_E(t)=0\), \(W=0\), that is \(u=v\), on
\(\{\chi_E(\cdot,t)>0\}\supset\{\min(u,v)(\cdot,t)\ge2y_1\}\). Since
\(\E_U(t)=0\), we have \(\Delta U_j(t,\cdot)=0\), hence
\(\Delta F_j=y^{-2}D\Delta U_j=0\), on \((0,\hat y/4]\) for every \(j\),
and \(\Delta X_j(t,\cdot)\) is constant on \((0,\hat y/4]\). At the level
\(y=3y_1\) the point \(x=X_{v,j}(t,3y_1)\) satisfies
\(u(x)\ge3y_1-\eta_0\ge2y_1\), hence \(u(x)=v(x)=3y_1\) and
\(X_{u,j}(t,3y_1)=x\). Thus \(\Delta X_j(t,\cdot)=0\) on
\((0,\hat y/4]\), that is, \(u=v\) on \(\{0<v(\cdot,t)\le\hat y/4\}\). If
\(v(x,t)=0\) and \(u(x,t)>0\), then \(u(x,t)\le\eta_0\), so
\(x=X_{u,j}(t,y)\) for some \(j\) and \(y\in(0,\eta_0]\), and
\(v(x,t)=v(X_{v,j}(t,y),t)=y>0\), a contradiction. Finally, if
\(v(x,t)>\hat y/4\), then \(\min(u,v)(x,t)\ge\hat y/4-\eta_0>2y_1\), and
\(u=v\) at \(x\) by the first assertion of this step. Hence \(u=v\) on
\(\mathbb T\times[0,T_*+\tau]\), which contradicts the definition of
\(T_*\). Therefore \(T_*=T\), and Theorem~\ref{thm:main} is proved.

The coefficient \(\Theta^2+a_P\) of the Gr\"onwall
inequality is integrable by the energy dissipation and by the
persistence of flatness; no bound for the derivatives of the local
exponent and no regularity of the initial value enter the proof.

\begin{remark}[One solution waits, the other one moves]
\label{rem:no-mixed}
The comparison in Steps~2--5 excludes the following scenario: two
solutions of the class coincide up to a time \(T_*\), and after \(T_*\)
the contact point of one of them waits while the contact point of the
other one moves. The type of a contact zone on a right neighbourhood of
\(T_*\) is determined by the data and by the common profile \(u_*\): if
\(u_*\) is flat on the zone, then both solutions have a bounded
\(\Lambda\) on a right neighbourhood of \(T_*\), and both contact points
do not move (Lemma~\ref{lem:flat-persistence}); if it is not flat, then
(C2) gives both solutions the same band, and the equality of the
motions of the two contact points follows from Steps~3--5. The argument
is local in time: it uses
the class only on a right neighbourhood of \(T_*\).
\end{remark}

\section{Examples and open problems}
\label{sec:open}

\subsection{Examples}
\label{subsec:examples}

\emph{Strictly positive solutions.} If \(u_0\ge y_0\), the class
requires only that \(u\ge y_0\) on \(\mathbb T\times[0,T]\), and
Theorem~\ref{thm:main} is the classical uniqueness of positive
solutions.

\emph{Local solutions with a fixed contact point.} For \(n>0\) and
\(C>0\) the function
\begin{equation}\label{eq:waiting}
u_{\mathrm w}(x,t)=\left[\frac{n^4(x-x_0)_+^4}{n^4C+8n(2-n)(16-n^2)\,t}\right]^{1/n}
\end{equation}
solves \eqref{eq:tf} near \(x_0\): the ansatz
\(u=a(t)(x-x_0)_+^{4/n}\) gives \(a'=-k_na^{n+1}\) with
\(k_n=8(2-n)(16-n^2)/n^4\). It has \(\beta\equiv1-n/4\) and
\(y^{n-4}g^4=256/(n^4C+8n(2-n)(16-n^2)t)\) at every level, so that a
contact zone with this profile is flat as long as the denominator is
positive; its energy is finite for \(0<n<8\). The band condition
holds with \(b\ge1-n/4\) if \(n\le4\), and with \(b'\ge n/4-1\) if
\(n>4\).

For \(0<n<3\) the growth \(u\le Ad^{4/n}\) is the condition under which
a contact point waits \cite{DalPassoGiacomelliGrun2001,DeNittiFischer2022},
and \(u_{\mathrm w}\) describes a waiting contact point; for \(2<n<3\)
it is the solution of \cite{CKT2012}. For \(3\le n<8\) it is a local
solution with a fixed contact point and a flat contact zone. A contact
zone which is flat at every time needs no data in the class; in
particular, the waiting touchdown points of \cite{CKT2012},
\(7/4<n<4\), are flat touchdown points. A contact point which waits up
to a time \(T_w\) and then starts to move is admitted if the contact
zone is flat on \([0,T_w)\) and if the band of the zone holds below
some level on a right neighbourhood of every \(t_0\ge T_w\)
(Section~\ref{subsec:comments}, \emph{When condition (C2) holds}, (ii)). By Remark~\ref{rem:no-mixed}, two solutions
of the class with the same initial value cannot separate by one of
them waiting and the other one moving.

\emph{Stationary droplets.} Let \(A>0\) and \(x_1<x_2\) with
\(x_2-x_1<|\mathbb T|\), and let \(u(x,t):=A(x-x_1)_+(x_2-x)_+\) on
\(\mathbb T\times[0,T]\). The function \(u\) is Lipschitz continuous,
independent of \(t\), and \(u_{xxx}=0\) on \(\{u>0\}\); hence it is a
weak solution with \(J(u)=0\), and its dissipation vanishes. Near
\(x=x_1\), with \(d:=x-x_1\) and \(\ell:=x_2-x_1\),
\[
\beta=\frac{uu_{xx}}{u_x^2}=-\frac{2d(\ell-d)}{(\ell-2d)^2},
\]
so that \(-8d/\ell\le\beta\le0\) for \(d\le\ell/4\), and similarly near
\(x_2\). For every \(\delta>0\) and every sufficiently small level
\(y_0\), the set \(\{0<u<y_0\}\) consists of two intervals adjacent to
\(x_1\) and \(x_2\), on which \(-\delta\le\beta\le0\); thus (C1) holds
with \(b=0\) and \(b'=\delta\), and the two contact points are not
touchdown points. The contact angles are \(A\ell\). How the droplet
enters the class depends on \(n\).

\begin{proposition}[Stationary droplets]
\label{prop:droplets}
Let \(u\) be the stationary droplet, and let \(y_0\) be sufficiently
small. Then \(u\) belongs to the class \(\mathcal C\) with the following
data for its two contact zones:
\begin{enumerate}[label=(\roman*),leftmargin=*]
\item for \(0<n<3\), the data of type \(A\) of Corollary~\ref{cor:data-A}
with \(\delta=\delta_A\), and the constant angles \(A\ell\);
\item for \(3<n<4\), the data of type \(U\) of Corollary~\ref{cor:zero-U};
\item for \(n\ge4\), no data.
\end{enumerate}
In particular, it is the only weak solution of this class with its
initial value.
\end{proposition}

\begin{proof}
Let \(\delta\) be the half-width of the band of the data in (i) and
(ii), and \(\delta=1\) in (iii), and let \(y_0\) be so small that
\(-\delta\le\beta\le0\) on \(\{0<u<y_0\}\). In (i) and (ii), (C2) holds
with \(y_*=y_0\) for every \(t_0\), and the condition on touchdown
points in (C3) holds, since the contact points are not touchdown
points; in (i), (C3) holds with the angles \(A\ell\). In (iii),
\(u\le A\ell d\le A\ell^{2-4/n}d^{4/n}\) near \(x_1\), and similarly
near \(x_2\), so that both contact zones are flat at every time, and
(C2) holds. The last claim follows from Theorem~\ref{thm:main}.
\end{proof}

For \(n\ge4\), Beretta, Bertsch and Dal Passo showed that the stationary
droplet is the only solution with its initial value which is a limit of
solutions of their approximating problems
\cite[Theorem~5.2]{BerettaBertschDalPasso}; by
Proposition~\ref{prop:droplets} it is unique among all weak solutions
of the class \(\mathcal C\). This does not contradict the
nonuniqueness for \(3\le n<5\) in the same theorem: the droplet has
zeros of order one, so that \(\int u_0^{-\sigma}\,dx=\infty\) for every
\(\sigma>n-3\ge1\). For \(0<n<3\) the same initial value has
also a strong solution with zero contact angle
\cite[Theorem~3.1 and Corollary~3.1]{BerettaBertschDalPasso}; the
uniqueness in Proposition~\ref{prop:droplets} refers to the class with
the prescribed angles \(A\ell\).

For \(n=3\) the stationary droplets do not belong to the class: the
polynomial \(\mathcal P^U_0\) of Appendix~\ref{sec:data} has the
double root \(0\), and the frozen criterion gives no admissible band
around zero (Subsection~\ref{subsec:open}). Under a growth bound near
the contact points, uniqueness holds nevertheless, for every \(n\ge3\).

\begin{proposition}[Stationary droplets for \(n\ge3\)]
\label{prop:critical-drop}
Let \(n\ge3\), let \(u_0:=A(x-x_1)_+(x_2-x)_+\) be a stationary droplet
with \(x_2-x_1<|\mathbb T|\), and let \(u\) be a weak solution of
\eqref{eq:tf} on \([0,T]\) with the initial value \(u_0\) which satisfies
the band condition. Assume that there are \(C_0\) and \(d_*>0\) such
that, for \(0<t\le T\), on each contact zone of \(u(\cdot,t)\)
\begin{equation}\label{eq:critical-growth}
u\le C_0d^{\,p}\quad\text{where }d<d_*,
\qquad p:=\frac5{n+2},
\end{equation}
where \(d\) is the distance to the contact point at the time \(t\). Then
\(u(\cdot,t)=u_0\) for \(t\in[0,T]\).
\end{proposition}

\begin{proof}
By Lemma~\ref{lem:zones-time}, \(u(\cdot,t)\) has two contact zones
for \(t\in(0,T]\), and their contact points are continuous on \([0,T]\)
with the values \(x_1\), \(x_2\) at \(t=0\). On a contact zone, at the
level \(y\), the paragraph on self-concordance gives
\(h=y/g\ge(1-b)d\), and \eqref{eq:critical-growth} gives
\(d\ge(y/C_0)^{1/p}\) for small \(y\); hence
\(y^{n-3}g\le Cy^{n-2-1/p}=Cy^{4(n-3)/5}\) at small levels, uniformly in
\(t\). By Lemma~\ref{lem:critical-pin}, applied on \([s,t]\) for all
\(0<s<t\le T\), the contact points do not move, and
\(\{u(\cdot,t)>0\}=I:=(x_1,x_2)\) for \(t\in[0,T]\). Let \(d\) be the
distance to \(\partial I\). Near \(\partial I\),
\(|u_x|=u/h\le Cd^{\,p-1}\) and \(|u_{xx}|=|\beta|\,u/h^2\le Cd^{\,p-2}\).

For small \(\delta>0\) let \(\chi_\delta\in C_c^\infty(I)\), \(0\le\chi_\delta\le1\),
vanish where \(d\le\delta\), equal one where \(d\ge2\delta\), and satisfy
\(|\partial_x^k\chi_\delta|\le C\delta^{-k}\) for \(k=1,2\), and let
\(E_\delta(t):=\frac12\int\chi_\delta u_x^2\,dx\). On the support of \(\chi_\delta\)
the solution is smooth and positive on \([s,t]\) for \(0<s<t\le T\),
and testing \eqref{eq:tf} with \(-(\chi_\delta u_x)_x\) gives
\[
E_\delta(t)-E_\delta(s)+\int_s^t\!\!\int\chi_\delta u^nu_{xxx}^2\,dx\,d\tau
=-\int_s^t\!\!\int J(u)\bigl(2\chi_\delta'u_{xx}+\chi_\delta''u_x\bigr)\,dx\,d\tau .
\]
First we let \(s\to0\) with \(\delta\) fixed. On a compact subinterval of
\(I\) which contains a neighbourhood of the support of \(\chi_\delta\), the
solution is bounded from below near \(t=0\), so that \(u_{xxx}\) is
square integrable there by Definition~\ref{def:weak}(d); with
\(u_t=-J(u)_x\in L^2(0,T;H^{-1})\), interpolation gives the continuity
of \(u\) in \(H^1\) of this subinterval up to \(t=0\). Hence
\(E_\delta(s)\to E_\delta(u_0):=\frac12\int\chi_\delta u_0'^2\,dx\). On the set
\(S_\delta:=\{\delta<d<2\delta\}\) the factor in brackets is bounded by
\(C\delta^{\,p-3}\), and \(u\le C\delta^{\,p}\). Writing
\(|J(u)|=u^{n/2}\cdot u^{-n/2}|J(u)|\) and using the Cauchy--Schwarz
inequality, we bound the right-hand side on \((0,t)\) by
\[
C\sqrt t\,\delta^{(p(n+2)-5)/2}
\Bigl(\int_0^t\!\!\int_{S_\delta}u^nu_{xxx}^2\,dx\,d\tau\Bigr)^{1/2},
\]
and \(p(n+2)=5\). The last factor tends to zero as \(\delta\to0\) by
Definition~\ref{def:weak}(d). Letting \(\delta\to0\), we obtain for
\(E(t):=\frac12\int_Iu_x^2\,dx\)
\[
E(t)+\int_0^t\!\!\int_Iu^nu_{xxx}^2\,dx\,d\tau=E(u_0),
\qquad 0<t\le T .
\]

Finally, \(u(\cdot,t)\) and \(u_0\) vanish at \(x_1\), \(x_2\), and
\(\int_Iu(\cdot,t)\,dx=\int_Iu_0\,dx\) by the conservation of mass. Since
\(u_0''=-2A\), an integration by parts gives
\(\int_Iu_0'(u-u_0)_x\,dx=2A\int_I(u-u_0)\,dx=0\), and therefore
\(E(t)=E(u_0)+\frac12\int_I|(u-u_0)_x|^2\,dx\). Hence \((u-u_0)_x=0\) on \(I\),
and \(u(\cdot,t)=u_0\).
\end{proof}

Bounded slopes give \(u\le Cd\), hence \eqref{eq:critical-growth},
since \(p\le1\). Moreover, \eqref{eq:dist} with \(\beta_-=-b'\) and
\(z\to y_0\) gives \(u\le Cd^{1/(1+b')}\) for every solution with the band
condition. Hence for \(3<n<8\) and \(b'\le(n-3)/5\) the assumption
\eqref{eq:critical-growth} holds, and the stationary droplet is unique
among the weak solutions with the band condition, also if their slopes
are unbounded at the contact points. For \(n\ge8\),
\(u\le H_0d^{1/2}\) and \(p\le1/2\). For \(n=3\), \(p=1\), and under the
band condition \eqref{eq:critical-growth} is equivalent to bounded
slopes. For \(n\ge4\) the proof is the argument of
\cite[Theorem~5.2]{BerettaBertschDalPasso}, with
Lemma~\ref{lem:critical-pin} in place of the non-expansion of the
support of their approximate solutions.

\emph{Moving contact points for \(n=3\).} A travelling wave
\(u(x-Vt)\) adjoining a dry interval satisfies \(J(u)=Vu\), since
\((J(u)-Vu)_x=0\) across the contact point; hence
\(\int u^nu_{xxx}^2\,dx=V^2\int u^{2-n}\,dx\), and for \(n=3\) this
diverges near a contact point at which \(u\le Cd|\log d|\). This covers
a nonzero contact angle and all travelling waves for \(n=3\) with a
contact point: by the Airy-function solution of \cite{DuffyWilson1997},
the front recedes and \(u\approx d(3|V||\log d|)^{1/3}\)
\cite[(16)]{DuffyWilson1997}, \cite[(11b)]{BoattoKadanoffOlla1993}, so
that there is no travelling wave with compact support and a nonzero
angle \cite[Section~3]{KingTaranets2013}. The same profile describes the
receding contact points of the formal vanishing-slip limit
\cite[(6) and Remark~1.2]{KnupferVelazquez2025}. More generally, if
\(J(u)/u\to V\neq0\) at a contact point at a time \(t\) and
\(u\le Cd|\log d|\) near it, then
\(\int u^3u_{xxx}^2\,dx=\int J^2(u)u^{-3}\,dx=\infty\); by
Definition~\ref{def:weak}(d) this occurs only for a set of times of
measure zero.

\emph{Source-type solutions.} Let \(0<n<3\) and
\(\alpha:=1/(n+4)\). The source-type solution of
\cite{BernisPeletierWilliams1992} with a given mass has the form
\[
u_{\mathrm s}(x,t)=t^{-\alpha}f\bigl(xt^{-\alpha}\bigr),
\]
where \(f\) is even, positive on \((-a,a)\) and zero outside, for some
\(a>0\) \cite[Theorem~1.2]{BernisPeletierWilliams1992}. Since
\(u_t=-\alpha t^{-\alpha-1}(\eta f)'\) and \(u^nu_{xxx}=t^{-1}f^nf'''\),
with \(\eta:=xt^{-\alpha}\), the equation for \(f\) integrates once to
\(f^nf'''=\alpha\eta f\), that is,
\begin{equation}\label{eq:source-ode}
f'''=\alpha\eta f^{1-n}\quad\text{on }(-a,a),
\qquad
J(u_{\mathrm s})=u_{\mathrm s}^n(u_{\mathrm s})_{xxx}=\frac{\alpha xu_{\mathrm s}}t .
\end{equation}
Near the edge \(\eta=a\), with \(d:=a-\eta\), one has \(f\sim c_0d^2\)
for \(0<n<3/2\), \(f\sim c_0d^2(\log(1/d))^{2/3}\) for \(n=3/2\), and
\(f\sim c_0d^{3/n}\) for \(3/2<n<3\), with \(c_0>0\)
\cite[Theorem~1.3]{BernisPeletierWilliams1992}; the contact angle is
zero. For \(n=1\) the profile is explicit,
\(f(\eta)=(a^2-\eta^2)^2/120\) \cite{SmythHill1988}, and
\(\beta=3/4-a^2/(4\eta^2)\uparrow1/2\) at the edge.

\begin{proposition}[Source-type solutions]
\label{prop:source}
Let \(0<n<3\) and \(0<t_0<T\), let \(s:=1/2\) for \(0<n\le3/2\) and
\(s:=1-n/3\) for \(3/2<n<3\), and regard \(u_{\mathrm s}\) on
\([t_0,T]\) as a periodic function with a large period, as in
Section~\ref{subsec:comments}. Then for a sufficiently small level \(y_0\)
the function \(u_{\mathrm s}(\cdot,t_0+\cdot)\) belongs to the class
\(\mathcal C\) on \([0,T-t_0]\), with the data of type \(U\) of
Theorem~\ref{thm:data-U} around \(s\) for both contact zones, with
\(b'=0\), and with \(b=s+\delta\), where \(\delta\) is the half-width of
the band of these data. In particular, it is the only weak solution of
this class with the initial value \(u_{\mathrm s}(\cdot,t_0)\).
\end{proposition}

\begin{proof}
\emph{The profile.} On \((0,a)\) we have \(f'''>0\) by
\eqref{eq:source-ode}, so \(f'\) is convex there. Since \(f'(0)=0\) and
\(f'(\eta)\to0\) as \(\eta\to a\), the zero contact angle, we get
\(f'<0\) on \((0,a)\), and similarly \(f'>0\) on \((-a,0)\). Thus \(f\)
has one critical point, its maximum at \(0\).

\emph{The local exponent at the edge.} The local exponent is invariant
under the scaling, so that the local exponent of \(u_{\mathrm s}(\cdot,t)\)
at the point \(x\) is the local exponent of \(f\) at \(\eta=xt^{-\alpha}\).
Near the edge we regard \(f\) as a function of \(d=a-\eta\) and let
\(p_n:=2\) for \(0<n\le3/2\) and \(p_n:=3/n\) for \(3/2<n<3\), so that
\(s=(p_n-1)/p_n\). The asymptotics of \(f\) at the edge give
\(f(\lambda d)/f(d)\to\lambda^{p_n}\) as \(d\to0\) for every
\(\lambda>0\), also for \(n=3/2\), since the logarithmic factor is
slowly varying. By \eqref{eq:source-ode}, \(\partial_d^3f=-f'''<0\), so
that \(\partial_d^2f\) decreases; since \(\partial_df>0\) and
\(\partial_df\to0\) as \(d\to0\), we have \(\partial_d^2f>0\) near
\(d=0\). Thus \(\partial_df\) increases and \(\partial_d^2f\)
decreases near \(d=0\). For \(\lambda>1\) the slopes of the secants of
\(f\) on \([d/\lambda,d]\) and on \([d,\lambda d]\) bound
\(\partial_df(d)\) from below and from above. Dividing by \(f(d)/d\) and
letting first \(d\to0\) and then \(\lambda\downarrow1\), we obtain
\(d\,\partial_df/f\to p_n\), since
\((1-\lambda^{-p_n})/(1-\lambda^{-1})\to p_n\) and
\((\lambda^{p_n}-1)/(\lambda-1)\to p_n\). Hence
\(\partial_df(\lambda d)/\partial_df(d)\to\lambda^{p_n-1}\) with
\(p_n-1>0\), and the same argument applied to \(\partial_df\), with the
inequalities reversed, gives \(d\,\partial_d^2f/\partial_df\to p_n-1\).
Therefore
\[
\beta=\frac{f\,\partial_d^2f}{(\partial_df)^2}
=\frac{d\,\partial_d^2f/\partial_df}{d\,\partial_df/f}
\longrightarrow\frac{p_n-1}{p_n}=s
\qquad\text{as }d\to0 .
\]

\emph{The class.} Theorem~\ref{thm:data-U} applies, since \(n<2\) for
\(s=1/2\) and \(n>3(3-\sqrt3)/4\) for \(s=1-n/3\). Choose \(d_0>0\) with
\(|\beta-s|\le\delta\) for \(0<d<d_0\), and
\(y_0<t^{-\alpha}f(a-d_0)\) for \(t\in[t_0,T]\). Then, for
\(t\in[t_0,T]\), the set \(\{0<u_{\mathrm s}(\cdot,t)<y_0\}\) consists of
two intervals adjacent to the contact points \(\pm at^\alpha\), on which
\(u_{\mathrm s}\) is strictly monotone and \(s-\delta\le\beta\le s+\delta\).
This gives (C1) with \(b=s+\delta<1\) and \(b'=0\), and (C2) with
\(y_*=y_0\) at every time. The contact points are distinct and are not
touchdown points, so that (C3) holds. Finally, \(u_{\mathrm s}\) is
smooth on \(\{u_{\mathrm s}>0\}\), \((u_{\mathrm s})_x\) is bounded, the
flux \eqref{eq:source-ode} vanishes at the contact points, and the
dissipation density \(J^2u_{\mathrm s}^{-n}=\alpha^2x^2t^{-2}u_{\mathrm s}^{2-n}\)
is integrable, since \(u_{\mathrm s}^{2-n}\) is bounded for \(n\le2\) and
is bounded by \(Cd^{3(2-n)/n}\) with \(3(2-n)/n>-1\) for \(2<n<3\). Hence
\(u_{\mathrm s}\) is a weak solution on \([t_0,T]\), and the last claim
follows from Theorem~\ref{thm:main}.
\end{proof}

\emph{Solutions near stationary and self-similar profiles.} The
solutions constructed in
\cite{GiacomelliKnupferOtto2008,GKO2016Corrigendum,GiacomelliGnannKnupferOtto2014,GnannWisse2025}
with zero contact angle and in \cite{Knupfer2011,Knupfer2015} with a
nonzero contact angle are small perturbations of a profile on a
half-line with the contact \(d^2\), \(d^{3/n}\) or \(d\), respectively,
and they have expansions at the free boundary, together with their
derivatives, of the form of item (ii) after \eqref{eq:beta-level}.
Hence their local exponents lie near \(1/2\), \(1-n/3\) and \(0\), which is
the structure required in (C1)--(C3), with data of type \(U\) around
\(1/2\) or \(1-n/3\) and of type \(A\), respectively; since these
solutions are not bounded, they are not elements of \(\mathcal C\) (see
Section~\ref{subsec:comments}, \emph{Neumann and Cauchy problems}). For droplets near the source-type solution
for \(n=1\) the membership in the class can be checked directly.

\begin{proposition}[Droplets near the source-type solution, \(n=1\)]
\label{prop:gnann}
Let \(n=1\), and let \(\delta>0\) be the half-width of the band of the
data of type \(U\) of Theorem~\ref{thm:data-U} around \(s=1/2\).
\begin{enumerate}[label=(\roman*),leftmargin=*]
\item There is \(\varepsilon>0\) such that for every initial value whose
perturbation \(w_0\) in the sense of \cite[Theorem~2.1]{Gnann2015}
satisfies \(|w_0|_{4,*}\le\varepsilon\), with the norm of
\cite[Definition~1.1]{Gnann2015}, the solution of
\cite[Theorem~2.1]{Gnann2015}, regarded as a periodic function with a
large period, belongs to \(\mathcal C\) on every interval \([0,T]\), with
these data for both contact zones, \(b=1/2+\delta\), \(b'=0\), and a
sufficiently small level \(y_0\).
\item The solutions of \cite[Theorems~1 and~2]{Seis2018} in one space
dimension belong to \(\mathcal C\) on every interval \([t_0,T]\) with
\(t_0>0\), with the same data.
\end{enumerate}
In particular, these solutions are unique among all weak solutions of
the class with the same initial value.
\end{proposition}

\begin{proof}
(i) In \cite{Gnann2015} the solution \(h(t,z)\) is described in the
Lagrangian mass coordinate \(x\in(-1,1)\): with the position \(Z(t,x)\)
of the mass coordinate \(x\) and \(P(x):=(1-x^2)^2\),
\(h(t,Z(t,x))\,\partial_xZ=\frac{15M}{16}P\)
\cite[(1.8)]{Gnann2015}, and \(1/\partial_xZ=G_{\mathrm s}(t)(1+w)\) with
an explicit positive function \(G_{\mathrm s}\) and the perturbation \(w(t,x)\)
\cite[(1.13), (1.17)]{Gnann2015}. Thus
\(h(t,Z(t,x))=c(t)P(1+w)\) with \(c(t):=\frac{15M}{16}G_{\mathrm s}(t)\), and
\(\partial_z=G_{\mathrm s}(1+w)\partial_x\). With
\(A:=\partial_x\bigl(P(1+w)\bigr)\) the local exponent at the level
\(h(t,Z(t,x))\) is
\[
\beta=\frac{P\,\partial_x\bigl((1+w)A\bigr)}{A^2}
=\frac{\varepsilon_1}{1+\varepsilon_1}
+\Bigl(\frac34-\frac1{4x^2}\Bigr)\frac{1+\varepsilon_2}{(1+\varepsilon_1)^2},
\]
where \(\varepsilon_1:=Pw_x/(P_x(1+w))\) and
\(\varepsilon_2:=(2P_xw_x+Pw_{xx})/(P_{xx}(1+w))\); for \(w=0\) this is
the local exponent \(PP_{xx}/P_x^2=3/4-1/(4x^2)\) of the source-type
solution. Near \(x=\pm1\) and for \(|w|\le1/2\) we have
\(|\varepsilon_1|+|\varepsilon_2|\le C\bigl((1-x^2)|w_x|+(1-x^2)^2|w_{xx}|\bigr)\).
By \cite[Lemma~3.4]{Gnann2015}, applied with the parameters
\(k=4-j\) and \(\alpha=j\),
\(\sup_x(1-|x|)^j|\partial_x^jw|\le C|w|_4\) for \(j=1,2,3\). Since
\(|w|_4\le C|w|_{4,*}\) and \(\sup|w|\le C|w|_{4,*}\)
\cite[Lemmas~3.5 and~3.6]{Gnann2015}, and since
\(\sup_{\tau\ge0}|w(\tau)|_{4,*}\le C|w_0|_{4,*}\)
\cite[Theorem~2.1]{Gnann2015}, we get, near \(x=\pm1\) and for all
times, \(|\beta-(3/4-1/(4x^2))|\le C|w_0|_{4,*}\), and \(A\neq0\).
We choose \(\varepsilon\) such that \(C\varepsilon\le\delta/2\), and a level
\(y_0\) so small that \(\{0<h(t,\cdot)<y_0\}\) lies, for \(t\in[0,T]\),
in the region near \(x=\pm1\) where \(1/2-\delta/2\le3/4-1/(4x^2)\);
this is possible since \(c(t)\) is bounded from below on \([0,T]\) and
\(1+w\ge1/2\). Then (C1) holds with \(b=1/2+\delta\) and \(b'=0\), (C2)
holds with \(y_*=y_0\) at every time, and the condition on touchdown
points in (C3) is void for \(n=1\).

The solution is smooth on \(\{h>0\}\) by the parabolic regularity
theory \cite{Eidelman1969}. The bounds above for the weighted
derivatives of \(w\) up to the order three give
\(h_{zzz}=O((1-|x|)^{-1})\) near the free boundary; hence the flux
\(hh_{zzz}=h\,\partial_tZ\) \cite[(1.9)]{Gnann2015} vanishes there,
the dissipation is finite, and the representation
\cite[(1.8)]{Gnann2015} in the mass coordinate gives the weak form of
the equation. Thus it is a weak solution.

(ii) In \cite{Seis2018} the solution is written, in self-similar
variables, as \(u=v^2\) with \(2v=(1+w)^2(1-z^2)\) and \(x=(1+w)z\)
\cite[(5)]{Seis2018}, where \(w\) is small in \(W^{1,\infty}\)
\cite[Theorem~1]{Seis2018}, and smooth up to the boundary of the
support for positive times \cite[Theorem~2 and the paragraph following
it]{Seis2018}; in particular, its derivatives up to the order three are
bounded on \([t_0,T]\). The local exponent is invariant
under the self-similar scaling, and for \(u=v^2\)
\(\beta=\frac12+vv_{xx}/(2v_x^2)\). Near \(z=\pm1\) the function \(v\)
vanishes linearly, \(v_x\) is bounded away from zero and \(v_{xx}\) is
bounded on \([t_0,T]\); hence \(\beta-1/2=O(d)\) uniformly on \([t_0,T]\).
The class conditions follow as in (i). Since \(u_{xxx}\) is bounded on
the support on \([t_0,T]\) and \(u=O(d^2)\), the flux vanishes at the
free boundary and the dissipation is finite; hence \(u\), extended by
zero, is a weak solution.
\end{proof}

\emph{Strong solutions.} For \(0<n<3\), the solutions constructed in
\cite{BerettaBertschDalPasso} from positive approximations of the
initial value, \(u_{0\varepsilon}\ge u_0+\varepsilon^\theta\), are strong:
\(u^{1/p}(\cdot,t)\in C^1\) for a.e.\ \(t\) and every \(p<p_n\), with
\(p_n\) of the proof of Proposition~\ref{prop:source}
\cite[Theorem~3.1]{BerettaBertschDalPasso}, so that \(u\le Cd^{p}\) near
a contact point. Such a one-sided bound does not bound \(\beta\) from
below or from above, while the class requires a two-sided bound for
\(\beta\) near the contact points, together with (C2) and (C3). The
following example shows that not every strong solution belongs to the
class.

\emph{The example of Beretta, Bertsch and Dal Passo.} Let \(u_0\in
H^1((-a,a))\) be nonnegative, \(u_0\not\equiv0\), with
\(u_0(x_0)=0\) for some \(x_0\in[-a,a]\). In
\cite[Theorem~5.1]{BerettaBertschDalPasso} two solutions of the Neumann
problem with this initial value are constructed for \(0<n<3\), both as
limits of positive approximations: a solution which becomes positive
after a finite time, and a solution with a non-expanding support which
vanishes at \(x_0\) for \(t>0\). The first one is a strong solution
\cite[Theorems~3.1 and 4.1]{BerettaBertschDalPasso}; for the second one
\cite[Lemma~5.1]{BerettaBertschDalPasso} the properties of weak
solutions are established. For \(3\le n<5\) and initial values with a zero
\(x_0\in(-a,a)\) and \(\int u_0^{-\sigma}\,dx<\infty\) for some
\(\sigma>n-3\) there are again two such solutions
\cite[Theorems~3.2 and~5.2]{BerettaBertschDalPasso}. For a solution which becomes
positive let \(m(t):=\min_xu(x,t)\). Then \(m\) is continuous,
\(m(0)=0\), and \(m(t_1)>0\) for some \(t_1>0\); hence for every
\(y_0>0\) there is a time \(t\) with \(0<m(t)<y_0\). If \(u(\cdot,t)\) is
not constant, then, after the even reflection of
Section~\ref{subsec:comments}, it has a critical point with a value below
\(y_0\), which is excluded by Lemma~\ref{lem:zones-fixed}; if it is
constant, then \(\Omega_0(t)=\mathbb T\), which is excluded by
Lemma~\ref{lem:zones-time}. Thus the solution which becomes positive
does not belong to the class \(\mathcal C\).

\emph{The lifting of a touchdown point.} For \(2<n<4\), Cuesta,
Kn\"upfer and Vel\'azquez \cite{CuestaKnupferVelazquez2018} showed that
a touchdown point with the profile \(|x|\) may be lifted by a
self-similar solution, and that it may also persist. A lifted solution
has a minimum with a small positive value near the former touchdown
point, which is excluded by (C1), as above. Thus the class can contain
only the solutions which keep the touchdown point.

\subsection{Open problems}
\label{subsec:open}

\emph{Condition \textup{(C2)}.} We do not know whether (C2) follows
from the equation and (C1). Without (C2), flat values of \(\beta\)
could appear near the contact point of one of two solutions
immediately after the time \(T_*\) of separation, on a range of levels
which shrinks to the contact point. The time scale of the equation at
the height \(y\) is \(y^{4-n}/g^4(t,y)\), and a flat core which shrinks
at this rate would give in the Gr\"onwall inequality a coefficient of
the order \((t-T_*)^{-1}\), whose integral diverges. We do not know the
actual rate, nor whether (C1) excludes such a core.

\emph{Touchdown points with a nonzero flux.} For data of type \(U\) with
\(\underline\beta_j<1-n\) and \(\underline\beta_j\le(2-n)/3\), and at a nonzero contact
angle for \(0<n<1\), touchdown points are excluded in (C3). At a
touchdown point at which mass flows from one side to the other, the
conservation of mass and the common position of the contact point
couple the two sides, and sums over the two sides of weighted \(L^2\)
norms with power weights, of the type used in this paper, do not seem
to give a coercive dissipation. We expect that a functional of the
pair of contact zones is needed.

\emph{Changes of the topology.} The number of contact zones is
constant in the class. For the appearance of a zero, by film rupture
or by the formation of a new touchdown point, the data of the new
contact zones would have to be common to the two solutions, while the
time and the place at which a zero appears are not known in advance.
The disappearance of a zero, as when a touchdown point heals or two
droplets merge, needs an additional selection, as the example of
\cite{BerettaBertschDalPasso} shows; moreover, right after the healing
the solution has a thin neck whose minimum tends to zero, where neither
the level variables nor the \(L^2\) norm at equal points control the
difference.

\emph{Angles.} Data of type \(A\) prescribe the angle for a.e.\ time,
and data of type \(U\) with \(\underline\beta_j>0\) give a zero angle
for \(n<4\) (Section~\ref{subsec:comments}, \emph{The conditions of the class}, (iv)). For \(0<n\le3\) a nonzero
angle which is not prescribed is not covered: no band around zero is
admissible for a weight exponent with \(\kappa_j>0\). Indeed, then
\(\sigma_m(0)<0\), at most one root of \(\mathcal P^U_0\) lies to the
left of the line \(\operatorname{Re}z=\sigma_m(0)\), and counting the
arguments of the four factors shows that
\(\operatorname{Re}\mathcal P^U_0\) is not positive on this line; thus
the frozen criterion, which is necessary for admissibility by
Lemma~\ref{lem:frozen-U}, fails at \(0\).

\emph{The case \(n=3\).} For \(n=3\) the polynomial
\(\mathcal P^U_0(z)=(z+2)z^2(z-1)\) has a double root at \(0\), and on
the line \(\operatorname{Re}z=0\) one has
\(\operatorname{Re}\mathcal P^U_0(i\tau)=\tau^4+2\tau^2\), which vanishes
at \(\tau=0\). The coercivity degenerates on the constant mode of
\(\Delta F\), that is, on the difference of the contact angles. If the
angle is prescribed, the dissipation gives no power rate for
\(\beta\to0\): for \(\underline\beta_j\le0\le\overline\beta_j\) and
\(n=3\) the exponent \(\gamma_b\) of Lemma~\ref{lem:small-band} is not
positive, and the window of (A1) closes. We expect that a weight with
a logarithmic correction, \(y^m|\log y|^k\), adapted to the double
root, is needed; it changes the identity of Lemma~\ref{lem:identity}
and the windows. This would cover general angle data for \(n=3\),
and the stationary droplets without the growth bound of
Proposition~\ref{prop:critical-drop}. The rate has to come from the
equation, since the dissipation alone does not give a power rate: for
\(\ell:=\log(1/y)\) and \(g=\theta(1+1/\ell)\), \(\theta>0\), one has
\(D\log g=1/(\ell(\ell+1))\), while \((g^2)_{yy}=O(y^{-2}\ell^{-2})\),
so that the dissipation near the contact point,
\(\frac14\int_0^{y_*}y^3g\,|(g^2)_{yy}|^2\,dy\le C\int_0^{y_*}dy/(y\ell^4)\),
is finite.

The point \((n,s)=(3,0)\) is the end of a curve on which the frozen
criterion degenerates: on the curve \(q_-(s)=q_0(s)\), that is,
\(n=5/2-s+\frac12\sqrt{1+4s-8s^2}\), no line \(\operatorname{Re}z=\sigma<-s\)
has exactly two roots of \(\mathcal P^U_s\) to its left, so that the
assumption \(q_-(s)\neq q_0(s)\) of Theorem~\ref{thm:data-U} cannot be
dropped; in the region \(s<1-n/4\) this curve joins \((3,0)\) to the
boundary \(s=1-n/4\) of the flat region, at the point
\(s=(5-\sqrt3)/11\), \(n=(24+4\sqrt3)/11\): equating the two expressions
for \(n\) gives \(\sqrt{1+4s-8s^2}=3-6s\), that is,
\(11s^2-10s+2=0\), and \(s\le1/2\) selects the smaller root.

\emph{Contacts of infinite order and wider bands.} If
\(u=e^{-1/d}\) near a contact point, then \(\beta=1-2d\to1\), and such
contacts are excluded by the band condition, although \(\Lambda\to0\)
at them, as at a flat contact zone.
The admissibility of a band is a condition of the method, and not a
property of a known example of nonuniqueness. Exponents at which no
band of Appendix~\ref{sec:data} is available, bands wider than the
admissible ones, and contact zones whose local exponent switches between
several bands would require a different functional at equal heights.

\appendix

\section{Admissible bands}
\label{sec:data}

The examples of Section~\ref{sec:open} need admissible bands around
the quadratic exponent \(1/2\), around the exponent \(1-n/3\) of the
contacts \(u\sim d^{3/n}\), and around \(0\). In this appendix we
obtain admissible bands around an exponent \(s\) from a frozen
criterion. The results of this appendix are not used in the proof of
Theorem~\ref{thm:main}.

\subsection{The frozen criterion}
\label{subsec:frozen-criterion}

Freeze the coefficients: \(\beta\equiv s\) and \(D\beta\equiv0\), that
is, \(g=y^s\). Then the form of Lemma~\ref{lem:identity} has constant
coefficients in \(\xi=\log y\), and the weight is
\(\mu=y^{m+n-3}g^4=e^{-2\sigma\xi}\) with \(\sigma:=-(m+n-3+4s)/2\).
The substitution \(f=e^{\sigma\xi}\varphi\) removes the weight, and the
Fourier transform in \(\xi\) turns the form into a polynomial of degree
four. Let
\begin{equation}\label{eq:PU}
\mathcal P^U_s(z):=(z+2)(z+n+4s-3)
\Bigl[(z+3s)^2-(z+3s)+s(2s-1)\Bigr],
\end{equation}
and \(\sigma_m(s):=-(m+n+1+4s)/2\).
The four roots of \(\mathcal P^U_s\) are
\[
-2,
\qquad
q_0(s):=3-n-4s,
\qquad
q_\pm(s):=\frac12-3s\pm\frac12\sqrt{1+4s-8s^2},
\]
and they are real for \((1-\sqrt3)/4\le s\le(1+\sqrt3)/4\). We say that the frozen
criterion holds at \(s\) for the weight exponent \(m\) if
\(\operatorname{Re}\mathcal P^U_s(\sigma_m(s)+i\tau)>0\) for every
\(\tau\in\mathbb R\).

\begin{lemma}[Frozen symbol]
\label{lem:frozen-U}
For \(s,\tau\in\mathbb R\) let \(\sigma:=-(m+n-3+4s)/2=\sigma_m(s)+2\),
\(z:=\sigma+i\tau\) and \(\mathbf Z:=(1,z,z^2)\). Then for every
\(\mathbf k\in\mathbb R^3\)
\[
\overline{\mathbf Z}^{\mathsf T}\,\mathbf T_m(s;\mathbf k)\,\mathbf Z
=
-\operatorname{Re}\mathcal P^U_s\bigl(\sigma_m(s)+i\tau\bigr).
\]
\end{lemma}

\begin{proof}
Let \(g=y^s\), so that \(\mu=e^{-2\sigma\xi}\), and let
\(f:=e^{z\xi}\). Then \(D^jf=z^jf\) and \(\mu|f|^2=1\). We apply the
integrations by parts of the proof of Lemma~\ref{lem:identity}, on an
interval \([0,\Lambda]\), to the real and the imaginary part of \(f\),
and add the results. Every boundary term is a difference of the values
of \(\mu\operatorname{Re}(\overline{D^if}\,D^jf)=\operatorname{Re}(\bar
z^iz^j)\), \(0\le i,j\le2\), at the endpoints, and vanishes. Dividing by
\(\Lambda\) we obtain
\[
\overline{\mathbf Z}^{\mathsf T}\mathbf T_m(s;\mathbf k)\mathbf Z
=\operatorname{Re}\Bigl[\overline{z+m+2}\;z\bigl(z^2+(6s-5)z+11s^2-16s+6\bigr)\Bigr].
\]
Since \(\bar z=2\sigma-z=-(m+n-3+4s)-z\), we have
\(\overline{z+m+2}=-(z+n+4s-5)\), and the term in brackets equals
\((z-2+3s)^2-(z-2+3s)+s(2s-1)\). Hence the right-hand side is
\(-\operatorname{Re}\mathcal P^U_s(z-2)\), and \(z-2=\sigma_m(s)+i\tau\).
\end{proof}

\begin{lemma}[From the frozen criterion to an admissible band]
\label{lem:frozen-to-band}
Let \(m\in\mathbb R\) and \(-1<s_*<1\). If the frozen criterion holds
at \(s_*\) for the weight exponent \(m\), then there is \(\delta>0\) such that
\([s_*-\delta,s_*+\delta]\subset(-1,1)\) is admissible for the weight exponent
\(m\).
\end{lemma}

\begin{proof}
Let \(\omega_*:=m+n-3+4s_*\), \(\sigma_*:=-\omega_*/2\),
\[
\mathbf L_*:=
\begin{pmatrix}
1&0&0\\
\sigma_*&1&0\\
\sigma_*^2&2\sigma_*&1
\end{pmatrix},
\qquad
\mathbf w:=(1,i\tau,-\tau^2),
\]
and \(\mathbf P:=-\mathbf L_*^{\mathsf T}\mathbf T_m(s_*;0)\mathbf L_*\).
Then \(\mathbf L_*\mathbf w^{\mathsf T}=(1,z,z^2)^{\mathsf T}\) with
\(z=\sigma_*+i\tau\), and by Lemma~\ref{lem:frozen-U}
\[
\overline{\mathbf w}^{\mathsf T}\mathbf P\mathbf w
=\operatorname{Re}\mathcal P^U_{s_*}\bigl(\sigma_m(s_*)+i\tau\bigr)
=\tau^4+B_*\tau^2+A_*
\]
with \(A_*=\mathcal P^U_{s_*}(\sigma_m(s_*))\) and
\(B_*=-\frac12(\mathcal P^U_{s_*})''(\sigma_m(s_*))\), by the Taylor
expansion at \(\sigma_m(s_*)\), since \(\mathcal P^U_{s_*}\) is a
monic polynomial of degree four with real coefficients. By assumption
this is positive for every \(\tau\), hence \(A_*>0\) and
\(B_*>-2\sqrt{A_*}\). We fix \(e\) with \(|e|<\sqrt{A_*}\) and
\(B_*+2e>0\); then
\[
\mathbf H:=
\begin{pmatrix}
A_*&0&e\\
0&B_*+2e&0\\
e&0&1
\end{pmatrix}
\]
is positive definite, and
\(\overline{\mathbf w}^{\mathsf T}\mathbf H\mathbf w=\tau^4+B_*\tau^2+A_*\).
For a real symmetric matrix \(\mathbf M=(M_{ab})_{a,b=0}^2\) one has
\(\overline{\mathbf w}^{\mathsf T}\mathbf M\mathbf w=M_{00}+(M_{11}-2M_{02})\tau^2+M_{22}\tau^4\).
Hence \(\mathbf M:=\mathbf P-\mathbf H\) satisfies \(M_{00}=M_{22}=0\) and
\(M_{11}=2M_{02}\), and for every smooth function \(\varphi\), with
\(\boldsymbol\varphi:=(\varphi,D\varphi,D^2\varphi)\),
\[
\boldsymbol\varphi^{\mathsf T}\mathbf M\boldsymbol\varphi
=D\bigl(M_{01}\varphi^2+2M_{02}\varphi D\varphi+M_{12}(D\varphi)^2\bigr).
\]
Let \(f\) be a smooth function, \(\varphi:=e^{-\sigma_*\xi}f\),
\(\mathbf Y:=(f,Df,D^2f)\) and \(\mu_*:=e^{\omega_*\xi}=e^{-2\sigma_*\xi}\).
As in the proof of Lemma~\ref{lem:frozen-U},
\(\mathbf Y=e^{\sigma_*\xi}\mathbf L_*\boldsymbol\varphi\), so that
\(\mu_*\mathbf T_m(s_*;0)[\mathbf Y]=-\boldsymbol\varphi^{\mathsf T}\mathbf P\boldsymbol\varphi\).
Let
\[
K[f]:=M_{01}f^2+2M_{02}f(Df-\sigma_*f)+M_{12}(Df-\sigma_*f)^2
=k_0f^2+2k_1fDf+k_2(Df)^2 ,
\]
so that \(M_{01}\varphi^2+2M_{02}\varphi D\varphi+M_{12}(D\varphi)^2=\mu_*K[f]\).
Since \(D\mu_*=\omega_*\mu_*\), we obtain
\[
\mathbf T_m(s_*;0)[\mathbf Y]+\omega_*K[f]+DK[f]
=-\mathbf H[\mathbf L_*^{-1}\mathbf Y],
\]
where \(DK[f]=2k_0Y_0Y_1+2k_1(Y_1^2+Y_0Y_2)+2k_2Y_1Y_2\). By
\eqref{eq:T-matrix}, the left-hand side is
\(\mathbf T_m(s_*;\mathbf k)[\mathbf Y]\) with
\(\mathbf k=(k_0,k_1,k_2)\). Since the value of \(\mathbf Y\) at a point
is arbitrary, this is an identity of quadratic forms, and
\(\mathbf T_m(s_*;\mathbf k)\le-2c\mathbf I\) for some \(c>0\). The
entries of \(\mathbf T_m(\beta;\mathbf k)\) are polynomials in \(\beta\);
hence there is \(\delta>0\) with \([s_*-\delta,s_*+\delta]\subset(-1,1)\)
and \(\mathbf T_m(\beta;\mathbf k)\le-c\mathbf I\) for
\(|\beta-s_*|\le\delta\).
\end{proof}

The positivity of \(\operatorname{Re}\mathcal P^U_s\) on a line is
checked with the following elementary lemma.

\begin{lemma}[Lines between two roots]
\label{lem:lines}
Let the roots of a monic polynomial \(\mathcal Q\) of degree four be
real, \(r_1\le r_2<r_3\le r_4\), and let \(\sigma\in(r_2,r_3)\) satisfy
\[
\frac{r_1+r_3}2\le\sigma\le\frac{r_2+r_4}2 .
\]
Then, with \(\delta_1=\sigma-r_1\), \(\delta_2=\sigma-r_2\),
\(\delta_3=r_3-\sigma\), \(\delta_4=r_4-\sigma\),
\[
\operatorname{Re}\mathcal Q(\sigma+i\tau)\ge(\tau^2+\delta_1\delta_3)(\tau^2+\delta_2\delta_4)>0
\qquad\text{for every }\tau\in\mathbb R .
\]
\end{lemma}

\begin{proof}
With \(z=\sigma+i\tau\),
\(\mathcal Q(z)=(\delta_1+i\tau)(-\delta_3+i\tau)\cdot(\delta_2+i\tau)(-\delta_4+i\tau)\), and
\[
\begin{aligned}
(\delta_1+i\tau)(-\delta_3+i\tau)&=-(\delta_1\delta_3+\tau^2)+i\tau(\delta_1-\delta_3),\\
(\delta_2+i\tau)(-\delta_4+i\tau)&=-(\delta_2\delta_4+\tau^2)+i\tau(\delta_2-\delta_4).
\end{aligned}
\]
Hence
\(\operatorname{Re}\mathcal Q(z)=(\delta_1\delta_3+\tau^2)(\delta_2\delta_4+\tau^2)-\tau^2(\delta_1-\delta_3)(\delta_2-\delta_4)\),
and \(\delta_1-\delta_3=2\sigma-r_1-r_3\ge0\),
\(\delta_2-\delta_4=2\sigma-r_2-r_4\le0\). Finally
\(\delta_1,\dots,\delta_4>0\).
\end{proof}

\subsection{Bands around an exponent}
\label{subsec:data-U}

\begin{theorem}[Bands around an exponent]
\label{thm:data-U}
Let \(0<n<4\) and \(0<s<\min\{1-n/4,(1+\sqrt3)/4\}\), and assume that
\(q_-(s)\neq q_0(s)\). Then there is \(\sigma<-s\) such that
\(\operatorname{Re}\mathcal P^U_s(\sigma+i\tau)>0\) for every
\(\tau\in\mathbb R\). Let \(m:=-2\sigma-n-1-4s\). For all sufficiently
small \(\delta>0\) the band \([s-\delta,s+\delta]\) is admissible for
the weight exponent \(m\), and (U1) holds with \(\underline\beta_j=s-\delta\)
and \(\overline\beta_j=s+\delta\), so that these numbers and \(m_j=m\)
are data of type \(U\).
\end{theorem}

\begin{proof}
\emph{Step 1: the position of the roots.} Since
\(1+4s-8s^2>0\), the roots are real and \(q_-<q_+\). We have
\(q_-<-s\): if \(s\ge1/4\), this follows from \(\frac12-2s\le0\); if
\(s<1/4\), it is equivalent to \((1-4s)^2<1+4s-8s^2\), that is, to
\(24s^2<12s\). Next, \(q_->-2\) is equivalent to
\(\frac52-3s>\frac12\sqrt{1+4s-8s^2}\), and since \(\frac52-3s>0\), to
\(11s^2-16s+6>0\), which holds for every \(s\). Moreover
\(q_+<2-2s\), since \(\sqrt{1+4s-8s^2}<3+2s\), and \(q_0>-1\), since
\(s<1-n/4\).

\emph{Step 2: the line.} Let \(r_1:=-2\), \(r_2:=\min\{q_-,q_0\}\), and
let \(r_3\le r_4\) be the two remaining roots. By Step~1,
\(r_1<r_2\le q_-<-s\), and since \(q_-\neq q_0\) and \(q_-<q_+\),
\(r_2<r_3\le q_+<2-2s\). Choose
\[
\max\Bigl\{r_2,\frac{r_1+r_3}2\Bigr\}<\sigma<
\min\Bigl\{r_3,-s,\frac{r_2+r_4}2\Bigr\}.
\]
Each lower bound is smaller than each upper bound: \(r_2<r_3\),
\(r_2<-s\) and \(r_2<(r_2+r_4)/2\); \((r_1+r_3)/2<r_3\) and
\((r_1+r_3)/2\le(r_2+r_4)/2\), since \(r_1<r_2\) and \(r_3\le r_4\); and
\((r_1+r_3)/2<-s\), since \(r_3<2-2s\). Lemma~\ref{lem:lines} gives the
frozen criterion on the line \(\operatorname{Re}z=\sigma\).

\emph{Step 3: the band.} With \(m=-2\sigma-n-1-4s\) we have
\(\sigma_m(s)=\sigma\), so that the frozen criterion holds at \(s\) for
the weight exponent \(m\), and Lemma~\ref{lem:frozen-to-band} gives the
admissibility of \([s-\delta,s+\delta]\) for small \(\delta>0\). For \(\delta=0\),
condition (U1) reads \(-2\sigma-2s>0\) and \(4-n-6s-2\sigma>0\). The
first inequality is \(\sigma<-s\), and it implies the second one, since
\(4-n-6s-2\sigma>4-n-4s>0\). Both are strict inequalities, hence they
hold for small \(\delta>0\).
\end{proof}

For the quadratic contacts, \(s=1/2\), the assumptions hold for
\(0<n<2\), and for \(n>1/2\) and small \(\delta\) the condition on
touchdown points in (C3) is void, since \(1/2-\delta\ge1-n\). The roots are
\(-2,-3/2,-1/2,1-n\). For \(n\le3/2\) the line \(\sigma=-1\) satisfies
the assumptions of Lemma~\ref{lem:lines} with
\((r_1,r_2,r_3,r_4)=(-2,-3/2,-1/2,1-n)\), and \(m=-1-n\); for
\(3/2<n<2\) the line \(\sigma=-(1+n)/2\) satisfies them with
\((r_1,r_2,r_3,r_4)=(-2,-3/2,1-n,-1/2)\), and \(m=-2\). For the contacts
\(u\sim d^{3/n}\), \(s=1-n/3\), the assumptions hold for
\(3(3-\sqrt3)/4<n<3\), since then \(1-n/3<(1+\sqrt3)/4\), and
the condition on touchdown points in (C3) is void, since
\(1-n/3-\delta\ge1-n\) for small \(\delta\); one has \(q_0=-s\) and \(q_-<-s\),
so that \(q_-\neq q_0\); for \(n\ge9/4\) the line of Step~2 of the proof lies
slightly to the left of \(-s\), and for \(n<9/4\) at a positive
distance from it. In particular, both contacts admit data of type \(U\) in these
ranges of \(n\).

\subsection{Bands around zero}
\label{subsec:data-A}

\begin{lemma}[Frozen criterion at a nonzero angle]
\label{lem:data-A}
Let \(0<n<3\) and let \(\sigma\) satisfy
\(0<\sigma<\min\{1,3-n\}\) and \(\sigma\le\frac12\max\{1,3-n\}\). Then
\(\operatorname{Re}\mathcal P^U_0(\sigma+i\tau)>0\) for every
\(\tau\in\mathbb R\).
\end{lemma}

\begin{proof}
By \eqref{eq:PU}, \(\mathcal P^U_0(z)=(z+2)(z+n-3)z(z-1)\), with the
roots \(r_1=-2\), \(r_2=0\), \(r_3=\min\{1,3-n\}\) and
\(r_4=\max\{1,3-n\}\). Then \(\sigma\in(r_2,r_3)\),
\((r_1+r_3)/2<0<\sigma\) and \(\sigma\le(r_2+r_4)/2\), and
Lemma~\ref{lem:lines} applies.
\end{proof}

\begin{corollary}[Data of type \(A\)]
\label{cor:data-A}
Let \(0<n<3\), and set
\[
\sigma_A:=\frac14\min\{1,3-n\},
\qquad
m_A:=-2\sigma_A-n-1 .
\]
There is \(\delta_A>0\) such that for every \(0<\delta\le\delta_A\) the
numbers \(\underline\beta_j=-\delta\), \(\overline\beta_j=\delta\) and
\(\sigma_j=\sigma_A\), together with any function \(\theta_j\), are
data of type \(A\).
\end{corollary}

\begin{proof}
We have \(\sigma_{m_A}(0)=-(m_A+n+1)/2=\sigma_A\), and by
Lemma~\ref{lem:data-A} the frozen criterion holds at \(0\) for the
weight exponent \(m_A\). By Lemma~\ref{lem:frozen-to-band} there is
\(\delta_0>0\) such that \([-\delta_0,\delta_0]\) is admissible for \(m_A\), and by
Lemma~\ref{lem:two-ends} so is \([-\delta,\delta]\) for
\(\delta\le\delta_0\). This is (A2). Let
\(\delta_A:=\min\{\delta_0,1/16,(3-n)/24\}\) and \(0<\delta\le\delta_A\).
With \(\underline\beta_j=-\delta\) and \(\overline\beta_j=\delta\) we
have \(2\gamma_j=\min\{2-4\delta,3-n-5\delta\}\) and
\(\overline\beta_j-3\underline\beta_j=4\delta\). Since
\(2\sigma_A\le\frac12\min\{1,3-n\}\le\frac{3-n}2\) and
\(9\delta\le\frac{9}{24}(3-n)<\frac{3-n}2\), we have
\(2\sigma_A+4\delta\le\frac12+\frac14<2-4\delta\) and
\(2\sigma_A+4\delta+5\delta<3-n\), so that
\(2\sigma_A+\overline\beta_j-3\underline\beta_j<2\gamma_j\). This is
(A1).
\end{proof}

For \(3<n<4\) the roots of \(\mathcal P^U_0\) lie in a different order,
and a band around zero gives data of type \(U\); then the contact angle
need not be prescribed.

\begin{corollary}[Data of type \(U\) around zero]
\label{cor:zero-U}
Let \(3<n<4\), \(3-n<\sigma<0\) and \(m:=-2\sigma-n-1\). There is
\(\delta_U>0\) such that for every \(0<\delta\le\delta_U\) the band
\([-\delta,\delta]\) and the weight exponent \(m\) are data of type \(U\). The
condition on touchdown points in (C3) is void for these data.
\end{corollary}

\begin{proof}
The roots of \(\mathcal P^U_0(z)=(z+2)(z+n-3)z(z-1)\) are
\(r_1=-2<r_2=3-n<r_3=0<r_4=1\). We have \(\sigma\in(r_2,r_3)\),
\((r_1+r_3)/2=-1<\sigma\) and \(\sigma<0<(r_2+r_4)/2\), so that
Lemma~\ref{lem:lines} applies, and \(\sigma_m(0)=\sigma\). Hence the
frozen criterion holds at \(0\) for the weight exponent \(m\), and by
Lemmas~\ref{lem:frozen-to-band} and \ref{lem:two-ends} the band
\([-\delta,\delta]\) is admissible for \(m\) for small \(\delta>0\).
Condition (U1) reads \(-2\sigma-4\delta>0\) and
\(4-n-2\sigma-2\delta>0\); both hold for small \(\delta\), since
\(\sigma<0\) and \(n<4\). Finally \(-\delta>-1\ge1-n\), so that the
condition on touchdown points in (C3) is void.
\end{proof}

For \(n\ge4\) a contact zone with a nonzero angle is flat, since
\(u\le Cd\le Cd^{4/n}\) near the contact point, and it needs no data;
therefore Corollary~\ref{cor:zero-U} is stated only for \(3<n<4\).

\section*{Statements and Declarations}

\emph{Competing interests.} The authors have no competing interests to
declare that are relevant to the content of this article.

\emph{Data availability.} Data sharing is not applicable to this
article as no datasets were generated or analysed during the current
study.

\end{document}